\documentclass[11pt,reqno]{amsart}
\usepackage[margin=1.15in,letterpaper]{geometry}
\usepackage[T1]{fontenc}
\usepackage{lmodern,amsmath,amssymb,mathtools,microtype}
\usepackage[
  colorlinks=true,
  allcolors=blue,
  pdfauthor={Dingxuan Tang and Zhiming Li},
  pdftitle={Generic ergodicity of volume-preserving C¹ diffeomorphisms}
]{hyperref}
\newtheorem{theorem}{Theorem}
\newtheorem{lemma}{Lemma}[section]
\newtheorem{proposition}[lemma]{Proposition}
\numberwithin{equation}{section}
\newcommand{\Diff}{\operatorname{Diff}}
\newcommand{\HS}{\mathrm{HS}}
\newcommand{\E}{\mathbb E}
\newcommand{\Prob}{\mathbb P}
\newcommand{\R}{\mathbb R}
\newcommand{\1}{\mathbf 1}
\newcommand{\dd}{\,d}
\newcommand{\cS}{\mathcal S}
\newcommand{\cD}{\mathcal D}
\newcommand{\cB}{\mathcal B}
\newcommand{\tr}{\operatorname{tr}}
\DeclareMathOperator{\diver}{div}
\DeclareMathOperator{\dist}{dist}
\title[Generic ergodicity]{Generic ergodicity of volume-preserving\\ $C^1$ diffeomorphisms}
\author{Dingxuan Tang}
\address{College of Science, Northwest A\&F University, Yangling, Shaanxi 712100, China}
\email{usagi.tang@gmail.com}
\author{Zhiming Li}
\address{School of Mathematics, Northwest University, Xi'an 710127, China}
\email{china-lizhiming@163.com}
\thanks{Corresponding author: Zhiming Li.}
\date{}
\begin{document}
\begin{abstract}
Let $M$ be a closed connected manifold of dimension at least two
and let $\mu$ be a smooth volume on $M$. We prove that the ergodic
diffeomorphisms form a dense $G_\delta$ subset of the space of
$\mu$-preserving $C^1$ diffeomorphisms of $M$ in the $C^1$ topology.
\end{abstract}
\maketitle

\section{Introduction}

Let $M$ be a closed connected smooth manifold of dimension $d\ge2$
and let $\mu$ be a smooth volume measure on $M$, normalized so that
$\mu(M)=1$. We denote by $\Diff^1_\mu(M)$ the space of all $C^1$
diffeomorphisms $f:M\to M$ preserving $\mu$, endowed with the $C^1$
topology. A property is called \emph{generic} if it holds on a
residual subset of this space.

Oxtoby and Ulam \cite{OU} proved that ergodicity is generic among
volume-preserving homeomorphisms in the uniform topology. Using KAM
theory, Herman has constructed nonempty $C^\infty$-open sets of
volume-preserving diffeomorphisms of $M$ for which $\mu$ is not ergodic
(see Yoccoz \cite[Section~4.6]{Y}).

Is ergodicity generic in $\Diff^1_\mu(M)$? This question was
raised by A.~Katok (see \cite[Problems~12.16 and~12.43]{BDV}
and \cite[Problem~2]{BFP}). Bochi and Viana
\cite[Problem~6, p.~1430]{BV} also asked whether, if ergodicity
is not generic, the ergodic decomposition of $\mu$ has only
finitely many components for a generic diffeomorphism.

Bonatti and Crovisier \cite{BC} proved that topological transitivity
is generic among $C^1$ diffeomorphisms preserving a volume form.
By a theorem of Avila, Crovisier and Wilkinson
\cite[Theorem~B]{ACW}, for a generic $f\in\Diff^1_\mu(M)$
one of the following alternatives holds.
\begin{enumerate}
\item[(1)] All the Lyapunov exponents of $f$ vanish at $\mu$-almost every point.
\item[(2)] $f$ is nonuniformly Anosov and ergodic.
\end{enumerate}
This dichotomy was conjectured by Avila and Bochi
\cite[Section~1.4]{AB} and proved for $d=3$ by Rodriguez Hertz
\cite[Theorem~1.1]{RH}. For $d=2$, Bochi \cite[Theorem~A]{B}
showed that a generic $f\in\Diff^1_\mu(M)$ is either Anosov or has
zero Lyapunov exponents almost everywhere. This result had been
announced by Ma\~n\'e \cite[p.~1272]{M}.

In case~(1) the question of ergodicity remained open.
Our main result gives an affirmative answer to Katok's question.

\begin{theorem}\label{main}
The ergodic diffeomorphisms form a dense $G_\delta$ subset of
$\Diff^1_\mu(M)$.
\end{theorem}

In particular, the ergodic decomposition of $\mu$ for a generic
diffeomorphism consists of one component.

\subsection{Reduction to an estimate}
Given $g\in\Diff^1_\mu(M)$, denote by $U_g$ the Koopman operator
on $L^2(\mu)$, $U_g\varphi=\varphi\circ g$, and by $\Pi_g$ the
orthogonal projection onto the subspace of $g$-invariant functions.
All functions are real-valued. The $L^p$ norm and the $L^2$ inner
product are denoted by $\|\cdot\|_p$ and $\langle\cdot,\cdot\rangle$,
respectively.

By the ergodic theorem of von Neumann \cite[Theorem~3.1.7]{VO}, for
every $\varphi\in L^2(\mu)$,
\[
 A_N(g)\varphi=\frac1N\sum_{k=0}^{N-1}U_g^k\varphi
 \longrightarrow \Pi_g\varphi\quad\text{in }L^2(\mu).
\]
Since $U_g^*=U_{g^{-1}}$ fixes every $g$-invariant function,
$U_g^*\Pi_g=\Pi_g$, that is, $\Pi_g U_g=\Pi_g$. Thus for every $N\ge1$,
\[
 \Pi_g A_N(g)=\Pi_g,\qquad
 \|\Pi_g\varphi\|_2=\|\Pi_g A_N(g)\varphi\|_2\le\|A_N(g)\varphi\|_2 .
\]
Together with the convergence above, this implies
\begin{equation}\label{inf}
 \|\Pi_g\varphi\|_2^2=\inf_{N\ge1}\|A_N(g)\varphi\|_2^2 .
\end{equation}
For $\varphi\in C(M)$ each map $g\mapsto A_N(g)\varphi$ is
continuous. It follows from \eqref{inf} that
$g\mapsto\|\Pi_g\varphi\|_2^2$ is upper semicontinuous
(see also \cite[proof of Theorem~B, p.~2890]{AB}).

Choose a countable dense subset $\{\varphi_k:k\ge1\}$ of $C(M)$
\cite[Theorem~A.3.13]{VO}. Since $C(M)$ is dense in $L^2(\mu)$,
the set
\[
 \mathcal F=\left\{\varphi_k-\int\varphi_k\dd\mu:k\ge1\right\}
\]
is dense in $L^2_0(\mu)=\{\varphi\in L^2(\mu):\int\varphi\dd\mu=0\}$.
For $\varphi\in\mathcal F$ and $j\ge1$ consider the open set
\[
 V_{\varphi,j}=\{g\in\Diff^1_\mu(M):\|\Pi_g\varphi\|_2^2<1/j\}.
\]
By \cite[Proposition~4.1.3(v) and p.~217]{VO}, $g$ is ergodic if and
only if $\Pi_g$ vanishes on $L^2_0(\mu)$. Thus the ergodic maps
form the $G_\delta$ set $\bigcap_{\varphi\in\mathcal F}\bigcap_{j\ge1}V_{\varphi,j}$.

By \cite[p.~478]{VE}, $C^1(M,M)$ is completely metrizable and
$\Diff^1(M)$ is open in $C^1(M,M)$. As
$\{g\in C^1(M,M):g_*\mu=\mu\}$ is closed, $\Diff^1_\mu(M)$ is a
Baire space. If the intersection above is not dense, then for some
$\varphi\in\mathcal F$ and $j\ge1$ the open set
$\mathcal U=\Diff^1_\mu(M)\setminus\overline{V_{\varphi,j}}$ is nonempty.

After normalizing $\varphi$ we have
$\int\varphi\dd\mu=0$, $\|\varphi\|_\infty=1$ and, for some $a_0>0$,
\begin{equation}\label{obstacle}
 \|\Pi_g\varphi\|_2^2\ge a_0\quad\text{for every }g\in\mathcal U.
\end{equation}

\subsection{Outline of the proof}
It follows from \eqref{obstacle} that for every $g\in\mathcal U$ and
every $0<\lambda<1$,
\[
 (1-\lambda)\sum_{k=0}^\infty\lambda^k
 \langle U_g^k\varphi,\varphi\rangle
 \ge\|\Pi_g\varphi\|_2^2\ge a_0
\]
(see the proof of Lemma~\ref{positive}). The first step is to obtain
a similar estimate for a Markov chain.

In Section~\ref{construction} we compose a smooth $f\in\mathcal U$
with independent random volume-preserving diffeomorphisms supported
in small balls of different radii. The $C^1$ estimates are uniform
in the radii, so that we can take all the resulting maps $g$ in
$\mathcal U$.

On a smaller ball each perturbation is given in local coordinates by
\[
 h(u)=Ju+\xi,\qquad \det J=1.
\]
Let $\nu$ be the distribution of $J$. We choose $\xi$ independently
of $J$, according to normalized Lebesgue measure on $B(0,\rho)$.
For fixed $J$ the point $h(u)$ is then uniformly distributed in
$B(Ju,\rho)$. We take $\nu$ such that $B(u,\rho/2)\subset B(Ju,\rho)$
for every $J$ in its support. Thus, for $z\in B(u,\rho/2)$, the
conditional distribution of $J$ given $h(u)=z$ is still $\nu$.

Consider the forward orbit of a point under independent perturbations at
a given scale. Let $u_i$ and $z_i=J_i u_i+\xi_i$ be its positions
before and after the local perturbation at time $i$. In
Section~\ref{conditioning} we show that the matrices $J_i$ with
$|z_i-u_i|<\rho/2$ are conditionally independent given the pairs
$(u_i,z_i)$, with conditional distribution $\nu$.

We now choose the perturbation at the smallest scale $v$ independently
at each step, keeping the others fixed. This defines a Markov chain
with transition operator $P$. We start the chain and the
orbit of $g$ with distribution $\mu$ and stop each at the first close
return, when two of its points are at distance at most $Dv$. For large
$D$, different steps before this time use disjoint sets of parameters
at scale $v$. Thus the stopped paths have the same distribution.

Since $|\varphi|\le1$, the correlations at time $k$ for $g$ and
$P$, averaged over the parameters, differ by at most twice the
probability of a close return by time $k$. For short orbits we
estimate this probability in Section~\ref{returns}. For longer
orbits we use an $L^2$ estimate for the density of an iterate of $P$.
By Jensen's inequality we may take the square before integrating
over the intermediate maps. As the first and last transitions are
supported in balls of radius $Cv$, it suffices to consider nearby
points whose images under the same sequence of maps are also close.

If the points remain close, we may again use independent perturbations
at each step on a scale with no close returns along either orbit.
In local coordinates $h(u+a)-h(u)=Ja$. By Lemma~\ref{contraction}
the norm of $b\mapsto\int b\circ J\dd\nu(J)$ on $L^2(\R^d)$ is less
than $1$. Conditional independence allows us to use this estimate
whenever $|z_i-u_i|<\rho/2$ along the first orbit. When the points
first separate we use Lemma~\ref{density}(2) to bound the joint
density of their images.

For $\lambda$ close to $1$ the Abel average of $\varphi$ under $P$
changes little in one step. On the other hand, we need the
probability of a close return by time $k$ to be small even for $k$
comparable to $(1-\lambda)^{-1}$. Taking $\lambda=1-r^3$ for a
suitable intermediate scale $r$, we show in Section~\ref{twopoints}
that the Abel average of these probabilities tends to zero as $r\to0$.
It follows that
\[
 w=(1-\lambda)\sum_{k=0}^\infty\lambda^k P^k\varphi
 \quad\text{satisfies}\quad \E\langle w,\varphi\rangle\ge a_0/2
\]
for all sufficiently small $r$, where $\E$ denotes expectation over
the parameters. We are going to show that $\E\langle w,\varphi\rangle\to0$.

Observe that $\mu P=\mu$ and $w-Pw=r^3(\varphi-Pw)$. Hence
\[
 \int |w(x)-w(y)|^2 P(x,dy)\dd\mu(x)
 =2\langle w,w-Pw\rangle\le4r^3 .
\]
However, $P(x,\cdot)$ is supported in a ball of radius $Cv$, much
smaller than $r$. We therefore average over the perturbation at scale
$r$, taking $u=\E_r w$ and $Q=\E_r P$.

The difficulty is that $w$ and $P$ depend on the same parameters.
In Section~\ref{test} we use the sign of $u(x)-u(y)$ to write the
mean variation of $u$ in one step of $Q$ as the sum of a term
bounded by $2r^{3/2}$ and two terms of the form $2\E\langle w,\psi\rangle$,
where $|\psi|\le1$, $\E_r\psi=0$ and $\psi$ depends locally on the
perturbation at scale $r$.

Since $\|w-Pw\|_2,\|w-P^*w\|_2\le2r^{3/2}$, we may first
average $\psi$ over the endpoints of forward or backward paths
of length $4T$. We take $T$ and $R>r$ as in Section~\ref{scales}
and denote by $\widehat K\psi$ the integral restricted to paths
whose extensions have no close return at scale $R$
(Section~\ref{extended}).
Fix the initial point and the parameters at scales larger than $v$.
Then $(\widehat K\psi)^2$ is the integral of $\psi(x)\psi(y)$ over the
endpoints $x,y$ of two independent paths with the same restriction.

Consider the parameters at scale $r$ on which $\psi(x)$ depends.
If they are used neither to determine the paths nor to evaluate
$\psi(y)$, the integral with respect to them is zero, since
$\E_r\psi=0$. The same argument applies to $\psi(y)$. As we have
excluded close returns at scale $R$, it suffices to consider pairs
for which each endpoint is at distance less than $Cr$ from the
other path.
Using the estimates in Section~\ref{twopoints}, we bound the probability
of such pairs, averaged over the initial point and the parameters,
by $Lr^d$, where $L$ grows more slowly than any positive power of $1/r$.
Thus $\E\|\widehat K\psi\|_2^2\le Lr^d$.
Since $T\le L$ and $R^d\le Cr^{3/2}$, by \eqref{twins} we get
\[
 |\E\langle w,\psi\rangle|
 \le Lr^{3/2}+\big(\E\|\widehat K\psi\|_2^2\big)^{1/2}
 \le L(r^{3/2}+r^{d/2}).
\]

For every $x$ the density of $Q(x,\cdot)$ is bounded below by
$cs^{-d}$ on a ball of radius $s$, with $r/L\le s\le r$.
In Section~\ref{conclusion} we take
$z(x)=\int j(x,y)u(y)\dd\mu(y)$, where $j(x,\cdot)$ is a smooth
probability density supported in this ball, with
$j+s|\nabla_x j|\le Cs^{-d}$. Since $\int\nabla_x j(x,y)\dd\mu(y)=0$,
we have $\nabla z(x)=\int\nabla_x j(x,y)(u(y)-u(x))\dd\mu(y)$.
It follows that $|z|\le1$ and
\[
 \E\big(\|z-u\|_1+s\|\nabla z\|_1\big)
 \le C\E\int |u(x)-u(y)|Q(x,dy)\dd\mu(x)
 \le L(r^{3/2}+r^{d/2}).
\]
For $d\ge3$ this implies $\E\|\nabla z\|_1\to0$ and so, by the
Poincar\'e inequality, $\E\big\|z-\int z\dd\mu\big\|_1\to0$.

For $d=2$ we have $r^{d/2}=r$ and so $\E\|\nabla z\|_1\le Lr/s$,
with $r/s\ge1$. In this case we prove that
$\int(\E z)\diver X\dd\mu\to0$ for every smooth vector field $X$.
Let $F$ be the composition of $f$ with the perturbations at scales
larger than $r$. For a suitable $n$ tending to infinity,
\[
 \E\|z-z\circ F^{\pm n}\|_1\le Lr,\qquad
 \E\int_{\cB}|\nabla z|\dd\mu\longrightarrow0,
\]
where $\cB$ consists of the points where the contraction is weak
or the directions most contracted by $F^n$ and $F^{-n}$ are nearly
parallel. To estimate the integral over $\cB$ we use the conditional
independence of the matrices at scale $R$ (Sections~\ref{surface}
and~\ref{test}).

Using a smooth cutoff, we write $X=X_++X_-+X_0$, with $X_\pm$
tangent to these directions and $|X_0|\le\1_{\cB}|X|$. Hence
$|\E\int z\diver X_0\dd\mu|
\le\|X\|_\infty\E\int_{\cB}|\nabla z|\dd\mu\to0$.
Moreover, by \eqref{limits}
and \eqref{div}, $Lr\|\diver X_\pm\|_\infty\to0$ uniformly in the
parameters. Thus, to prove that $\E\int z\diver X_\pm\dd\mu\to0$,
we may replace $z$ by $z\circ F^{\pm n}$. Using integration by parts, we get
\[
 \int (z\circ F^{\pm n})\diver X_\pm\dd\mu
 =-\int\big\langle\nabla z(F^{\pm n}x),D_xF^{\pm n}X_\pm(x)
 \big\rangle\dd\mu(x).
\]
Since $F$ preserves $\mu$ and $|D_xF^{\pm n}X_\pm(x)|\le C_Xe^{-cn}$
by \eqref{push}, the absolute value of this integral is bounded by
$C_Xe^{-cn}\|\nabla z\|_1$. Its expectation tends to zero, as
$\E\|\nabla z\|_1\le L^2$ and $\log L=o(n)$.

In either case, every weak$^*$ accumulation point of $\E z$ is
constant, since $M$ is connected. As $\int\varphi\dd\mu=0$ and
$\E\|u-z\|_1\to0$, we conclude that
\[
 0<a_0/2\le\E\langle w,\varphi\rangle
 =\E\langle u,\varphi\rangle\longrightarrow0,
\]
which is a contradiction.

\section{Local perturbations}\label{construction}

By Avila's theorem \cite[Theorem~1, p.~6]{Av} and the openness
of $\Diff^1(M)$ in $C^1(M,M)$, we may fix a $C^\infty$
diffeomorphism $f\in\mathcal U$. On a nonorientable manifold the
volume form is understood up to sign, as in \cite{Av}.
If $M$ is orientable, let $\omega$ be a volume form inducing $\mu$.
To approximate orientation-reversing diffeomorphisms, we apply
the theorem to maps from $(M,\omega)$ to $(M,-\omega)$.

Let $g_0$ be any smooth Riemannian metric on $M$ and write
$\mu=\rho_0\operatorname{vol}_{g_0}$. Then the Riemannian metric
$\rho_0^{2/d}g_0$ induces the volume measure $\mu$.
Denote by $\dist$ the distance associated with this metric and by
$B(x,s)$ and $\overline B(x,s)$ the open and closed balls of
radius $s$ about $x$, respectively.
We write $|v|$ for the length of a vector and $\|A\|$ for the norm
of a linear map. In particular, for a bounded operator $T$ on
an $L^2$ space, $\|T\|$ denotes its operator norm.

\subsection{Perturbations at a given scale}\label{charts}
In a neighborhood of each point of $M$ we can choose coordinates
in which $\mu$ is Lebesgue measure. Indeed, consider local coordinates
$x=(x_1,x')$ in a box about the origin and write
$d\mu=\rho(x_1,x')\dd x_1\dd x'$. Taking
\[
 y_1=\int_0^{x_1}\rho(t,x')\dd t,\qquad y'=x',
\]
we obtain $d\mu=dy_1\dd y'$. Since $M$ is compact, we may choose a finite
atlas of such charts $V\to\R^d$, each of which extends
to a neighborhood of $\overline V$ with the same property.

Let $G:M\to M$ be a smooth map. To compare $D_xG$ with the identity
when $Gx$ is close to $x$, we identify $T_xM$ and $T_{Gx}M$ with
$\R^d$ using the same chart. We write $D^2G$ for the covariant
derivative of $DG$. In local coordinates,
\[
 D^2_xG=\partial^2G(x)+\Gamma(Gx)(D_xG,D_xG)-D_xG\,\Gamma(x),
\]
where $\partial^2G$ denotes the second derivative in these coordinates
and $\Gamma$ the Christoffel symbols of the metric
(see \cite[Section~1.2]{H}). In what follows $c$ and $C$ denote
various positive constants.

For $0<s\le s_0$ let $\mathcal C_s\subset M$ be a maximal set such
that $\dist(p,q)\ge s$ for any two distinct $p,q\in\mathcal C_s$.
Since $\mathcal C_s$ is maximal, $M=\bigcup_{p\in\mathcal C_s}B(p,s)$.
For $K>0$ and $x\in M$, the balls $B(p,s/2)$ with
$p\in\mathcal C_s\cap B(x,Ks)$ are pairwise disjoint and contained
in $B(x,(K+1)s)$. Hence
\[
 \#(\mathcal C_s\cap B(x,Ks))
 \le\frac{\mu(B(x,(K+1)s))}{\inf_{p\in M}\mu(B(p,s/2))}
 \le\frac{C'_K s^d}{cs^d}=C_K .
\]

For each $p\in\mathcal C_s$ choose one of the charts $V\to\R^d$
with $p\in V$ and translate the coordinates so that $p$ corresponds
to the origin. Let $D_p=B_{\R^d}(0,Ks)$. We identify $D_p$, $2D_p$ and $3D_p$
with their preimages in $M$.
Since the atlas is finite, we may fix $K$ large enough and then
$s_0$ small enough so that $3D_p$ lies in the image of the extended
chart and $B(p,3s)\subset D_p\subset 3D_p\subset B(p,K's)$
for some $K'$ independent of $p$ and $s$.
If $3D_p\cap3D_q\ne\varnothing$, then $q\in B(p,2K's)$.
It follows that
\[
 \sup_{0<s\le s_0}\max_{p\in\mathcal C_s}
 \#\{q\in\mathcal C_s\setminus\{p\}:3D_p\cap3D_q\ne\varnothing\}
 \le C_{2K'} .
\]
Thus we may partition $\mathcal C_s$ into at most $C_{2K'}+1$
classes so that the balls $3D_p$ in each class are pairwise disjoint.
To see this, proceed by induction on the number of centers. For
each new center $p$, at most $C_{2K'}$ classes contain a center
$q$ such that $3D_p\cap3D_q\ne\varnothing$.

Let $c_0,\delta>0$ be small and fix $p\in\mathcal C_s$.
We construct a volume-preserving diffeomorphism $h_{s,p}$ of $M$
equal to the identity outside $3D_p$. For $z\in D_p$,
\begin{equation}\label{affine}
 h_{s,p}(z)=Jz+\xi,\qquad
 J=\exp(B)O\operatorname{diag}(e^t,e^{-t},1,\ldots,1)O^{-1},
 \quad t=c_0\delta .
\end{equation}
The parameter $\omega_{s,p}=(\xi,O,B)$ belongs to
\[
 \Omega_{s,p}=\{(\xi,O,B):|\xi|<\delta s,\ O\in\mathrm O(d),
             \ \tr B=0,\|B\|\le t/10\}.
\]
The random variables $\xi$, $O$ and $B$ are independent.
We choose $\xi$ according to the normalized Lebesgue measure on
$B_{\R^d}(0,\delta s)$ and $O$ according to the Haar probability measure
on $\mathrm O(d)$.
The density of $B/t$ with respect to Lebesgue measure on the space
of matrices of trace zero is a fixed smooth function supported in
the ball of radius $1/10$ about the origin.
Let $\Prob_{s,p}$ and $\nu$ denote the distributions of $\omega_{s,p}$
and $J$, respectively. For fixed $\delta$, $\nu$ is the same for all
centers.

We shall define $h_{s,p}$ by composing the time-one maps of three
flows. In each case we need a smooth vector field $W$ such that
$W=b$ on $2D_p$, $W=0$ outside $3D_p$ and $\diver W=0$.
Here $b$ is a homogeneous polynomial vector field on $\R^d$ of degree
$k\in\{0,1\}$ with $\diver b=0$. Then $Db(z)z=kb(z)$.
Take a smooth cutoff $\chi_s$ equal to one on $2D_p$ and supported
in $3D_p$, obtained by rescaling a fixed function. Define $W=W(b)$ by
\[
 W_i(z)=\sum_{j=1}^d\partial_j
\left(\chi_s(z)\frac{b_i(z)z_j-b_j(z)z_i}{d+k-1}\right).
\]
Then $\diver W=0$, since the terms corresponding to $(i,j)$ and
$(j,i)$ in $\sum_i\partial_i W_i$ cancel.

For $z\in 2D_p$,
\[
 (d+k-1)W=Db(z)z+(d-1)b(z)-z\diver b(z)=(d+k-1)b(z).
\]
Extend $W$ by zero to $\R^d$. Since $W$ is smooth and compactly
supported, it is globally Lipschitz. By \cite[Corollaries~5.6 and~5.7]{VE},
its flow $(\Phi_W^u)_u$ is complete and each $\Phi_W^u$ is a smooth
diffeomorphism. Moreover, $\diver W=0$ implies $\det D\Phi_W^u=1$
by \cite[Proposition~7.6]{VE}.

We now take
\[
 b^{(1)}(z)=O\operatorname{diag}(t,-t,0,\ldots,0)O^{-1}z,\quad
 b^{(2)}(z)=Bz,\quad b^{(3)}(z)=\xi .
\]
For $j=1,2,3$ define a diffeomorphism $\Phi_j$ of $M$ by
$\Phi_j=\Phi^1_{W(b^{(j)})}$ on $3D_p$ and $\Phi_j=\mathrm{id}$
elsewhere.
As $\|W(b^{(j)})\|_\infty\le C\delta s$, for small $\delta$ the
trajectories starting in $D_p$ remain in $2D_p$ throughout the
three steps. Hence $h_{s,p}=\Phi_3\circ\Phi_2\circ\Phi_1$ is
given by \eqref{affine} on $D_p$.

The parameters at different centers are chosen independently. Let
\[
 (\Omega_s,\Prob_s)=\prod_{p\in\mathcal C_s}(\Omega_{s,p},\Prob_{s,p}),
 \qquad \omega_s=(\omega_{s,p})_{p\in\mathcal C_s}.
\]
We use the Borel $\sigma$-algebras and write
$\E_s\Phi=\int_{\Omega_s}\Phi\dd\Prob_s$.

Order the centers $p_1,\ldots,p_\ell$ so that each class is of
the form $\{p_i,\ldots,p_j\}$ and let
\[
 h_s=h_s(\omega_s)=h_{s,p_\ell}\circ\cdots\circ h_{s,p_1}.
\]

In the coordinates $z=s\zeta$ the equation $\dot z=W(z)$ becomes
$\dot\zeta=\delta Y(\zeta)$, where
\[
 Y(\zeta)=\frac{W(s\zeta)}{\delta s},\qquad
 \Phi_W^u(s\zeta)=s\Phi_Y^{\delta u}(\zeta).
\]
Since $\chi_s(s\zeta)$ is independent of $s$ and $b(s\zeta)/(\delta s)$
is constant or linear with bounded coefficients, $Y$ belongs to
a bounded subset of a fixed finite-dimensional space of smooth
vector fields supported in $B(0,3K)$. By \cite[Theorem~3.14]{VE},
$\Phi_Y^u(\zeta)$ depends smoothly on $u$, $\zeta$ and the
coefficients of $Y$. The closure of the set of coefficients is
compact and $\Phi_Y^u$ is the identity outside $B(0,3K)$. Hence
\[
 \|\Phi_Y^{\pm\delta}-\mathrm{id}\|_{C^2}
 \le\delta\sup_{|u|\le1}\|\partial_u\Phi_Y^u\|_{C^2}\le C\delta .
\]
In the original coordinates $z=s\zeta$,
\[
 \|\partial^j(\Phi_W^{\pm1}-\mathrm{id})\|_\infty
 \le C\delta s^{1-j}\quad\text{for }j=0,1,2 .
\]
The same estimates hold in the other charts, since the changes of
coordinates have uniformly bounded derivatives up to order three.
For $G=\Phi_W^{\pm1}$, $Gx-x=\mathcal O(\delta s)$ and
$D_xG-I=\mathcal O(\delta)$. Hence
\[
 \Gamma(Gx)(D_xG,D_xG)-D_xG\,\Gamma(x)=\mathcal O(\delta).
\]
Since the supports are disjoint in each class and the number of
classes is bounded independently of $s$, we conclude that
\begin{equation}\label{size}
 \dist(h_s^{\pm1}x,x)\le C\delta s,\quad
 \|Dh_s^{\pm1}-I\|_\infty\le C\delta,\quad
 \|D^2h_s^{\pm1}\|_\infty\le C\delta/s .
\end{equation}

Given $x\in M$, let $j=\min\{i:\dist(x,p_i)=\dist(x,\mathcal C_s)\}$
and $p=p_j$. We write
\[
 h_s=\phi_2\circ h_{s,p}\circ\phi_1,\qquad
 \phi_1=h_{s,p_{j-1}}\circ\cdots\circ h_{s,p_1},\quad
 \phi_2=h_{s,p_\ell}\circ\cdots\circ h_{s,p_{j+1}},
\]
where $\phi_1=\mathrm{id}$ if $j=1$ and $\phi_2=\mathrm{id}$
if $j=\ell$.
For $\phi=\phi_1,\phi_2^{-1},h_{s,p}^{-1}$ we have
$\dist(\phi z,z)\le C\delta s$ for every $z\in M$.
In particular, $h_{s,p}^{-1}(B(p,2s))\subset B(p,3s)\subset D_p$.
Since $\dist(x,p)<s$, we have
\[
 \phi_1(\overline B(x,as))\cup\phi_2^{-1}(\overline B(x,as))
 \subset B(p,2s)\subset D_p\cap h_{s,p}(D_p)
\]
for some fixed $a>0$.
Thus \eqref{affine} applies in both directions.
For $y\in\overline B(x,as)$ and $1\le k\le\ell$,
as in the proof of \eqref{size},
\[
 \{h_{s,p_k}\cdots h_{s,p_1}y,\ h_{s,p_k}^{-1}\cdots h_{s,p_\ell}^{-1}y\}
 \subset B(x,(a+C\delta)s).
\]
Choose $C_0>K'+a+C\delta$, independent of $s$ and $\delta$, and let
\begin{equation}\label{centers}
 \mathcal I_s(x)=\mathcal C_s\cap B(x,C_0s).
\end{equation}
For $q\in\mathcal C_s\setminus\mathcal I_s(x)$ the ball $B(q,K's)$
contains $3D_q$ and is disjoint from $B(x,(a+C\delta)s)$. Thus, if $y\in\overline B(x,as)$
and $\phi\in\{h_s,h_s^{-1},\phi_1,\phi_2^{-1}\}$ then both $\phi(y)$ and
$D_y\phi$ depend only on $(\omega_{s,q})_{q\in\mathcal I_s(x)}$.
The center $p$ and the set $\mathcal I_s(x)$ depend measurably on $x$,
since $\mathcal C_s$ is finite and $x\mapsto\dist(x,q)$ is
continuous for every $q\in\mathcal C_s$.
The maps $(\omega_s,x)\mapsto h_s^{\pm1}x$ and their derivatives
with respect to $x$ are also measurable, as the flows depend
smoothly on the parameters.

For a probability measure $\eta$ on $X$, let $\eta^k$ be the product
measure $\eta\times\cdots\times\eta$ on $X^k$.
We denote by $\Prob$ the product measure on the space under
consideration and write $\E\Phi=\int\Phi\dd\Prob$.
For example, on $\Omega_s^k\times M$ we take
$\Prob=\Prob_s^k\times\mu$.

Let $\1_E$ denote the characteristic function of a measurable set $E$.
Unless otherwise stated, densities on $M$ and $M\times M$ are taken
with respect to $\mu$ and $\mu\times\mu$, respectively.

\begin{lemma}\label{density}
If $c_0>0$ is small enough, the following statements hold uniformly
in $x\in M$, $0<s\le s_0$ and $\delta>0$ sufficiently small.
\begin{enumerate}
\item[(1)] The image of $\Prob_s$ under the map
$\omega_s\mapsto h_s(\omega_s)x$ is absolutely continuous with respect to $\mu$,
with density $q_s(x,\cdot)$ satisfying
\[
 c(\delta s)^{-d}\1_{B(x,c\delta s)}(z)
 \le q_s(x,z)\le C(\delta s)^{-d}\1_{B(x,C\delta s)}(z).
\]
\item[(2)] Fix $0<a_1<a_2\le a$. For every $y\in M$ with
$a_1s\le\dist(x,y)\le a_2s$, the image of $\Prob_s$ under the map
$\omega_s\mapsto(h_s(\omega_s)x,h_s(\omega_s)y)$ is absolutely continuous with
respect to $\mu\times\mu$, with density at $(z,w)$ bounded by
\[
 C_{a_1}(\delta s)^{-2d}\1_{B(x,C\delta s)}(z).
\]
\end{enumerate}
\end{lemma}

\begin{proof}
Let $p$ be the center chosen for $x$ and fix the parameters at all
other centers. In local coordinates near $p$ we have, for $\tau=\pm1$,
\[
 u=\begin{cases}
 \phi_1x&\text{if }\tau=1,\\
 \phi_2^{-1}x&\text{if }\tau=-1,
 \end{cases}
 \qquad
 Z_\tau=h_{s,p}^\tau u=
 \begin{cases}
 Ju+\xi&\text{if }\tau=1,\\
 J^{-1}(u-\xi)&\text{if }\tau=-1 .
 \end{cases}
\]
Since $|u|\le Ks$, we may take $c_0$ so small that
$|(J-I)u|\le\delta s/8$.
By \cite[Proposition~7.6]{VE} applied to the linear vector field
$z\mapsto Bz$,
\[
 \det J=\det\exp(B)e^t e^{-t}=e^{\tr B}=1 .
\]
Let $\kappa_d$ denote the volume of the
unit ball in $\R^d$. The densities of $(J,Z_\pm)$ with respect
to the product of $\nu$ and Lebesgue measure on $\R^d$ are
\[
 f_+(J,z)=\frac{\1_{\{|z-Ju|<\delta s\}}}{\kappa_d(\delta s)^d},
 \qquad f_-(J,z)=\frac{\1_{\{|u-Jz|<\delta s\}}}{\kappa_d(\delta s)^d}.
\]
Now $\|J\|\le2$, and hence $|u-Jz|\le\delta s/8+2|u-z|$. In particular,
\begin{equation}\label{conditional}
 f_\pm(J,z)=\frac{1}{\kappa_d(\delta s)^d}
 \quad\text{if }|z-u|<c_\pm\delta s,\qquad c_+=1/2,\quad c_-=1/3 .
\end{equation}

To prove (1), let $v(y)$ be the coordinates of $\phi_2^{-1}y$ for
$y\in\overline B(x,as)$. Since $\phi_2$ preserves $\mu$,
\[
 \Prob_{s,p}\{h_s x\in E\}=\Prob_{s,p}\{\phi_2(Z_+)\in E\}
 =\int_E\int f_+(J,v(y))\dd\nu(J)\dd\mu(y)
\]
for every Borel set $E\subset\overline B(x,as)$. Integrating with
respect to the parameters at the other centers, we get
\[
 q_s(x,y)=\E_s f_+(J,v(y))\le\frac{1}{\kappa_d(\delta s)^d}.
\]
By \eqref{size}, $q_s(x,y)=0$ if $\dist(x,y)>C\delta s$, where
$C\delta<a$ for small $\delta$.

Now take $y\in B(x,c\delta s)$. By \eqref{centers},
$u$ and $v(y)$ depend only on the parameters at the centers in
$\mathcal I_s(x)\setminus\{p\}$. Denote by $\xi_q$ the translation at
$q$ and, for $0<\eta<1$, let
\[
 E_\eta=\bigcap_{q\in\mathcal I_s(x)\setminus\{p\}}
              \{|\xi_q|\le\eta\delta s\}.
\]
By independence, $\Prob_s(E_\eta)=\eta^{d(\#\mathcal I_s(x)-1)}
\ge\eta^{d C'}$, where $\#\mathcal I_s(x)\le C'$.
For $\omega_s\in E_\eta$ the vector fields at
$q\in\mathcal I_s(x)\setminus\{p\}$ have norm at most
$C(\eta+c_0)\delta s$. Hence $|u-v(y)|\le C(c+\eta+c_0)\delta s
<\delta s/2$ if $c,\eta,c_0$ are sufficiently small.
It follows from \eqref{conditional} that
\[
 q_s(x,y)\ge \E_s\big(\1_{E_\eta}f_+(J,v(y))\big)
 =\frac{\Prob_s(E_\eta)}{\kappa_d(\delta s)^d}
 \ge\frac{\eta^{d C'}}{\kappa_d(\delta s)^d}.
\]

For (2), fix again the parameters at all centers other than $p$.
In local coordinates near $p$, let $u=\phi_1x$ and
$v_0=\phi_1y-\phi_1x$. Since $\phi_1^{-1}$ is uniformly Lipschitz,
$|v_0|\ge c a_1s$. By \eqref{affine},
\[
 h_{s,p}(\phi_1x)=Ju+\xi,\qquad h_{s,p}(\phi_1y)=Ju+\xi+Jv_0 .
\]
Given a unit vector $e\in\R^d$, choose an orthonormal basis
$e_1,\ldots,e_d$ with $e_1=e$. For any $v\in\R^d$, write
$v=(v_1,v_2,v')$ in this basis, with $v'\in\R^{d-2}$. The matrix
\[
 Z_v=\begin{pmatrix}
 v_1&0&0\\
 v_2&-v_1&0\\
 v'&0&0
 \end{pmatrix}
 \quad\text{satisfies}\quad Z_v e=v\quad\text{and}\quad\tr Z_v=0.
\]
Thus we may choose linear coordinates $(\zeta,w)$ on the space
of matrices of trace zero with $\zeta=Ze$. For $Z=B/t$ and
$e'\in\mathbb S^{d-1}$ let
\[
 F_{t,e'}(\zeta,w)=\frac{\exp(tZ)e'-e'}t=Ze'+\mathcal O(t)
 \quad\text{in }C^1\text{ on }\{\|Z\|\le1/10\}.
\]
Since $D_\zeta(Ze)=I$, for $e'$ sufficiently close to $e$ and
$t$ sufficiently small,
\[
 \sup_{\|Z\|\le1/10}\|D_\zeta F_{t,e'}(\zeta,w)-I\|
 \le C(|e'-e|+t)\le1/2 .
\]
For each $w$ the set $\{\zeta:\|Z\|\le1/10\}$ is convex. Thus, for
$\zeta,\zeta'$ in this set,
\[
 |F_{t,e'}(\zeta,w)-F_{t,e'}(\zeta',w)|\ge\tfrac12|\zeta-\zeta'|,
 \qquad |\det D_\zeta F_{t,e'}|\ge 2^{-d}.
\]
The density of $(\zeta,w)$ is bounded and has compact support.
For each $w$ we use the change of variables
$\zeta\mapsto F_{t,e'}(\zeta,w)$. By Fubini's theorem, for every
Borel set $E\subset\R^d$,
\begin{equation}\label{expbound}
 \Prob\{\exp(B)e'\in E\}
 \le C\left|\frac{E-e'}{t}\right|=Ct^{-d}|E|,
\end{equation}
where $|E|$ denotes Lebesgue measure. By compactness, $C$ may be
chosen independently of $e'\in\mathbb S^{d-1}$.

Fix $O$ and let $v=O\operatorname{diag}(e^t,e^{-t},1,\ldots,1)O^{-1}v_0$.
Since $|v|\ge e^{-t}|v_0|$, it follows from \eqref{expbound} with
$e'=v/|v|$ and $E/|v|$ in the place of $E$ that
\[
 \Prob\{Jv_0\in E\mid O\}\le C(t|v_0|)^{-d}|E|
 \le C_{a_1}(\delta s)^{-d}|E|.
\]
For any Borel sets $E_1,E_2\subset\R^d$,
\begin{align*}
 \Prob\{Ju+\xi\in E_1,Jv_0\in E_2\}
 &=\int_{\{J:Jv_0\in E_2\}}\int_{E_1} f_+(J,z)\dd z\dd\nu(J)\\
 &\le C(\delta s)^{-d}|E_1|\Prob\{Jv_0\in E_2\}
 \le C_{a_1}(\delta s)^{-2d}|E_1|\,|E_2|.
\end{align*}
Fix $N\ge1$. This inequality extends to finite disjoint unions of
rectangles in $[-N,N]^{2d}$ and, by the monotone class theorem
\cite[Theorem~A.1.18]{VO}, to all Borel subsets of $[-N,N]^{2d}$.
Letting $N\to\infty$, we conclude that the inequality holds for
every Borel subset of $\R^{2d}$.
The map $(z,w)\mapsto(z,z+w)$ has Jacobian one and
$\phi_2\times\phi_2$ preserves $\mu\times\mu$. The constant $C_{a_1}$ is independent of the parameters at the
other centers. Integrating over these parameters and using
\eqref{size}, we get (2).
\end{proof}

\subsection{Conditional distributions along an orbit}\label{conditioning}
Fix $s$, $\tau=\pm1$ and an integer $q\ge1$.
Consider the maps $h_s(\theta_i)^\tau$, $0\le i<q$, where the
$\theta_i$ are independent random variables with distribution $\Prob_s$.
Let $W_0$ be a random variable on a probability space
$(\Omega_0,\Prob_0)$. We endow $\Omega_0\times\Omega_s^q$ with
the product measure $\Prob_0\times\Prob_s^q$ and write
\[
 \omega=(\omega_0,\boldsymbol\theta),\quad
 \boldsymbol\theta=(\theta_0,\ldots,\theta_{q-1}),\quad
 \theta_i=(\theta_{i,a})_{a\in\mathcal C_s}.
\]
In particular, $W_0$ is independent of $\boldsymbol\theta$.

We define the random variables $R_0,\ldots,R_{q-1}$ inductively
as follows.
At time $i$ we apply $h_s(\theta_i)^\tau$ to a point $x_i\in M$
depending measurably on $W_0,R_0,\ldots,R_{i-1}$.
As in Section~\ref{charts}, choose the center $p$ for $x_i$
and write $h_s(\theta_i)=\phi_2\circ h_{s,p}\circ\phi_1$.
Here $\omega_{s,p}=\theta_{i,p}$, and $J_i,\xi_i$ denote the
corresponding matrix and translation vector in \eqref{affine}.
In local coordinates near $p$, let
\[
 u_i=\begin{cases}
 \phi_1 x_i&\text{if }\tau=1,\\
 \phi_2^{-1}x_i&\text{if }\tau=-1,
 \end{cases}
 \qquad z_i=h_{s,p}^\tau(u_i).
\]
Since $\phi_1$ and $\phi_2$ depend only on $p$ and
$(\theta_{i,a})_{a\ne p}$, $u_i$ is measurable with
respect to the $\sigma$-algebra
$\mathcal F_i=\sigma\big(W_0,R_0,\ldots,R_{i-1},p,
(\theta_{i,a})_{a\ne p}\big)$.
Define
\begin{align*}
 A_i&=\{\omega\in\Omega_0\times\Omega_s^q:
        |z_i(\omega)-u_i(\omega)|<c_\tau\delta s\},\\
 R_i(\omega)&=\begin{cases}
 (p,z_i,(\theta_{i,a})_{a\ne p})&\text{if }\omega\in A_i,\\
 (p,z_i,\theta_i)&\text{otherwise},
 \end{cases}
\end{align*}
where $c_+=1/2$ and $c_-=1/3$.
Let $\mathcal J(\omega)=\{0\le i<q:\omega\in A_i\}$ be the set
of \emph{good times}.

The center $p$ at time $i$ depends only on $W_0,\theta_0,\ldots,\theta_{i-1}$.
Thus, by independence of the coordinates, the conditional distribution
of $(J_i,\xi_i)$ given $\mathcal F_i$ is the same as at a fixed center.
By \eqref{conditional}, for $0<z\le1$,
\[
 \Prob(A_i\mid\mathcal F_i)=c_\tau^d\ge p_0=3^{-d},\qquad
 \E(z^{\1_{A_i}}\mid\mathcal F_i)=1-c_\tau^d(1-z).
\]
For $0\le i\le j<q$ the product $\prod_{\ell=i}^{j-1}z^{\1_{A_\ell}}$
is $\mathcal F_j$-measurable. Hence
\[
 \E\prod_{\ell=i}^j z^{\1_{A_\ell}}
 =\big(1-c_\tau^d(1-z)\big)\E\prod_{\ell=i}^{j-1}z^{\1_{A_\ell}}.
\]
It follows that, for all integers $0\le i<j\le q$,
\begin{equation}\label{count}
 \E z^{\#(\mathcal J\cap[i,j))}=\big(1-c_\tau^d(1-z)\big)^{j-i}
 \le \big(1-p_0(1-z)\big)^{j-i}.
\end{equation}

Let $\mathcal G=\sigma(W_0,R_0,\ldots,R_{q-1})$.
Since $R_i$ determines the center $p$, $z_i$ and
$(\theta_{i,a})_{a\ne p}$, $\mathcal G$ contains both
$\mathcal F_i$ and $\sigma(z_i)$. Hence the pairs $(u_i,z_i)$ are $\mathcal G$-measurable, and so are
$\mathcal J$ and the points
\[
 h_s(\theta_i)^\tau x_i=\begin{cases}
 \phi_2 z_i&\text{if }\tau=1,\\
 \phi_1^{-1}z_i&\text{if }\tau=-1,
 \end{cases}
 \qquad 0\le i<q .
\]

For $i\in\mathcal J$ we have
\[
 \xi_i=
 \begin{cases}
 z_i-J_i u_i&\text{if }\tau=1,\\
 u_i-J_i z_i&\text{if }\tau=-1 .
 \end{cases}
\]
By \eqref{conditional}, for every bounded measurable function $\Phi$,
\[
 \E\big(\1_{A_i}\Phi(J_i,z_i)\mid\mathcal F_i\big)
 =\frac{1}{\kappa_d(\delta s)^d}
   \int_{|z-u_i|<c_\tau\delta s}\int\Phi(J,z)\dd\nu(J)\dd z .
\]

We claim that the matrices $J_i$, $i\in\mathcal J$, are conditionally
independent given $\mathcal G$ and have the same conditional
distribution $\nu$.
That is, for any bounded measurable functions $\Phi_0,\ldots,\Phi_{q-1}$,
\begin{equation}\label{factor}
 \E\left(\prod_{i\in\mathcal J}\Phi_i(J_i)\,\middle|\,\mathcal G\right)
 =\prod_{i\in\mathcal J}\int\Phi_i\dd\nu .
\end{equation}
Indeed, fix $\mathcal J_0\subseteq\{0,\ldots,q-1\}$ and let $Y$
be a bounded $\mathcal G$-measurable function. Take $i\in I\subseteq\mathcal J_0$.
Then $\{\mathcal J=\mathcal J_0\}\subseteq A_i$. Fix $W_0$ and
$(\theta_j)_{j\ne i}$. This determines the center $p$ at time $i$.
Fix also $(\theta_{i,a})_{a\ne p}$.
If $|z_i-u_i|<c_\tau\delta s$, then $z_i$ determines $R_i$ and,
by induction, all subsequent centers and $R_{i+1},\ldots,R_{q-1}$.
Thus, for each $z_i$ in this ball,
$Y\1_{\{\mathcal J=\mathcal J_0\}}$ and the $J_j$, $j\ne i$,
do not depend on $J_i$. Changing variables $\xi_i\mapsto z_i$ in the integral with respect to
$\theta_{i,p}$ and using \eqref{conditional}, we find
\[
 \E\left(Y\1_{\{\mathcal J=\mathcal J_0\}}\prod_{j\in I}\Phi_j(J_j)\right)
 =\left(\int\Phi_i\dd\nu\right)
 \E\left(Y\1_{\{\mathcal J=\mathcal J_0\}}
     \prod_{j\in I\setminus\{i\}}\Phi_j(J_j)\right).
\]
By induction on $\# I$,
\[
 \E\left(Y\1_{\{\mathcal J=\mathcal J_0\}}\prod_{j\in I}\Phi_j(J_j)\right)
 =\E\big(Y\1_{\{\mathcal J=\mathcal J_0\}}\big)\prod_{j\in I}\int\Phi_j\dd\nu .
\]
For $I=\mathcal J_0$, $Y\ge0$ and $\Phi_j=\1_{B_j}$ this is an
equality of finite measures on the rectangles
$\prod_{j\in\mathcal J_0}B_j$. It extends to all Borel sets.
Thus the conditional distribution of $(J_j)_{j\in\mathcal J_0}$
given $\mathcal G$ is $\prod_{j\in\mathcal J_0}\nu$ on the set
$\{\mathcal J=\mathcal J_0\}$. Now \eqref{factor} follows by
summing over $\mathcal J_0$.

\subsection{Averages of linear maps}
Let $D:\R^d\to\R^d$ be a linear map with $|\det D|=1$ and
let $\sigma$ denote the normalized volume measure on the unit sphere
$\mathbb S^{d-1}$. Consider the linear operators $U_D$ on $L^2(\R^d)$
and $V_D$ on $L^2(\mathbb S^{d-1},\sigma)$ defined by
\[
 (U_D u)(z)=u(Dz)\quad\text{and}\quad
 (V_D v)(e)=|De|^{-d/2}v(De/|De|).
\]
The map $D$ preserves the Lebesgue measure on $\R^d$.
For $e\in\mathbb S^{d-1}$ the Jacobian of the projective
action of $D$ at $[e]$ is $|\det D|\,|De|^{-d}=|De|^{-d}$
(see~\cite[Section~7.2.1, p.~118]{V}).
Since the projection $e\mapsto[e]$ is a local isometry, the map
$e\mapsto De/|De|$ has the same Jacobian at $e$.
By change of variables, $U_D$ and $V_D$ are isometries.
Observe also that
\[
 U_{D_1D_2}=U_{D_2}U_{D_1},\quad V_{D_1D_2}=V_{D_2}V_{D_1}.
\]

If $D$ is a random matrix with $|\det D|=1$, we write
$[(\E U_D)u](z)=\E[(U_Du)(z)]$ for almost every $z\in\R^d$,
and similarly for $\E V_D$.
By Jensen's inequality and Fubini's theorem,
\[
 \|(\E U_D)u\|_2^2\le\E\|U_Du\|_2^2=\|u\|_2^2,\qquad
 \|(\E V_D)v\|_2^2\le\E\|V_Dv\|_2^2=\|v\|_2^2 .
\]

\begin{lemma}\label{contraction}
There exists $c>0$ such that, for every sufficiently small $\delta>0$,
\[
 \max\{\|\E U_J\|,\|\E V_J\|\}\le1-c\delta^2,
\]
where $J$ is as in \eqref{affine}.
The same holds for $J^{-1}$.
\end{lemma}

\begin{proof}
Let $D=O\operatorname{diag}(e^t,e^{-t},1,\ldots,1)O^{-1}$.
By the independence of $D$ and $B$,
\[
 \E U_J=(\E U_D)(\E U_{\exp(B)}),\qquad
 \E V_J=(\E V_D)(\E V_{\exp(B)}).
\]
Since $U_{\exp(B)}$ and $V_{\exp(B)}$ are isometries,
\[
 \|\E U_J\|\le\|\E U_D\|,\qquad \|\E V_J\|\le\|\E V_D\|.
\]
Let $P$ be the permutation matrix interchanging the first two
coordinates. Haar measure on the compact group $\mathrm O(d)$ is
invariant under right translations \cite[Corollary~6.3.5]{VO}.
Thus $OP$ has the same distribution as $O$. Since
\[
 (OP)\operatorname{diag}(e^t,e^{-t},1,\ldots,1)(OP)^{-1}=D^{-1},
\]
$D$ and $D^{-1}$ have the same distribution. In particular,
\[
 (\E U_D)^*=\E U_{D^{-1}}=\E U_D,\qquad
 (\E V_D)^*=\E V_{D^{-1}}=\E V_D .
\]

For every $e\in\mathbb S^{d-1}$ the distribution of $O^{-1}e$
coincides with $\sigma$, by invariance under $\mathrm O(d)$.
Hence $\rho=\E|De|^{-d/2}$ is independent of $e$. Let
$h(z)=|z|^{-d/2}$ for $z\ne0$. Then
\[
 \E h(Dz)=\rho h(z),\qquad (\E V_D)1=\rho .
\]
Let $(T,H)$ be either $(\E U_D,h)$ or $(\E V_D,1)$.

Take $u$ bounded and, in the Euclidean case, supported in
$\{z:a\le|z|\le b\}$ with $0<a<b$. By the Cauchy--Schwarz
inequality, $|Tu|^2\le (TH)\,T(|u|^2/H)$.
In the Euclidean case $h\notin L^2(\R^d)$. However,
$\|D^{\pm1}\|\le e^t$, so that for
$h_0=h\1_{\{ae^{-t}\le|z|\le be^t\}}$ we have
\[
 h_0=h\quad\text{on }\operatorname{supp}T(|u|^2/h),\qquad
 Th_0=Th\quad\text{on }\{z:a\le|z|\le b\}.
\]
Using $T^*=T$ and $TH=\rho H$ in either case, we get
\[
 \int |Tu|^2\le \rho\int H\,T(|u|^2/H)
 =\rho\int (TH)|u|^2/H=\rho^2\|u\|_2^2 .
\]
Such functions $u$ are dense in $L^2$, so that $\|T\|\le\rho$.

To estimate $1-\rho$, recall that $\E|De|^{-d}$ is also independent
of $e$. The Jacobian of $u\mapsto Du/|Du|$ is $|Du|^{-d}$. Hence
\[
 \E|De|^{-d}=\E\int_{\mathbb S^{d-1}}|Du|^{-d}\dd\sigma(u)=1.
\]
Writing $u=O^{-1}e$, we have
$|De|^{-d/2}=1-(dt/2)(u_1^2-u_2^2)+\mathcal O(t^2)$ uniformly in $u$.
Consequently,
\[
 1-\rho=\tfrac12\E\big(|De|^{-d/2}-1\big)^2
 =\frac{d^2t^2}{8}\int_{\mathbb S^{d-1}}(u_1^2-u_2^2)^2\dd\sigma(u)
    +\mathcal O(t^3).
\]
The integral is positive. As $t=c_0\delta$, we conclude that
$\rho\le1-c\delta^2$ for small $\delta$. The assertion for $J^{-1}$
follows from $U_{J^{-1}}=U_J^*$ and $V_{J^{-1}}=V_J^*$.
\end{proof}

\subsection{The choice of scales}\label{scales}
Let $m\ge1$ be a multiple of $4$. We take
\[
 R=s_0 2^{-3m/4},\quad r=s_0 2^{-m},\quad v=s_0 2^{-5m},
 \qquad T=m^7,\quad n=\lceil\log^4(m+2)\rceil .
\]
We are going to construct $g$ by composing $f$ with the maps $h_s$
of Section~\ref{charts} for $s\in\cS$, where
\[
 \cS=\{s_0 2^{-j}:j=0,\ldots,5m\}\setminus(r,R).
\]
For $s\in\cS$, $s<s_0$, let $s^+=\min\{t\in\cS:t>s\}$. Thus
$r^+=R$ and $s^+=2s$ for $s\ne r,s_0$.

Fix $c_0>0$ as in Lemma~\ref{density} and let $\epsilon>0$ be small.
For $s=s_0 2^{-j}\in\cS$ we take
\[
 \delta=\delta_s=\frac{\epsilon}{(j+2)^2}+\epsilon\1_{\{s=R\}} .
\]
We choose the parameters $\omega_s$ independently and write
\[
 (\Omega,\Prob)=\prod_{t\in\cS}(\Omega_t,\Prob_t),\qquad
 (\widetilde\Omega_s,\widetilde{\Prob}_s)
 =\prod_{\substack{t\in\cS\\t>s}}(\Omega_t,\Prob_t).
\]
Here $\widetilde\Omega_{s_0}$ consists of a single point.

Let $B_{s_0}=f$ and $B_s=h_{s^+}B_{s^+}$ for $s\in\cS\setminus\{s_0\}$.
Thus $B_s x$ is obtained from $fx$ by applying $h_t$ for $t\in\cS$
with $t>s$, in decreasing order of $t$.
In particular, $B_s$ depends only on $(\omega_t)_{t>s}\in\widetilde\Omega_s$.
Let $F=B_r$, $H=h_r$ and $A=h_{2v}h_{4v}\cdots h_{r/2}$.
Then $g$ is given by
\begin{equation}\label{maps}
 g=h_v B_v=h_v A H F,\qquad F=h_R B_R .
\end{equation}

Choose $A_0>1$ such that $cA_0>C$, where $c,C$ are as in
Lemma~\ref{density}(1) and (2), respectively.
Since $\delta_s\le2\epsilon$, we may take $\epsilon$ independent of $m$
so that Lemmas~\ref{density} and~\ref{contraction} hold for
$\delta=\delta_s$ and Lemma~\ref{density} holds also for $\delta=A_0\delta_s$.

By \eqref{size},
\[
 \prod_{s\in\cS}\|Dh_s^{\pm1}\|_\infty
 \le\prod_{s\in\cS}(1+C\delta_s)
 \le\exp\Big(C\sum_{s\in\cS}\delta_s\Big)\le e^{C'\epsilon}.
\]
Fix $\Lambda>1$ such that all partial compositions and their
inverses are $\Lambda$-Lipschitz. By \eqref{size} the
$C^1$ distance from $g$ to $f$ is at most
$C\sum_{s\in\cS}\delta_s\le C'\epsilon$. Thus $g\in\mathcal U$ for
every choice of the parameters if $\epsilon$ is sufficiently small.
By the chain rule, each term in $D^2F^{\pm1}$ contains at most one
second derivative. Since $\sum_{s\ge R}\delta_s/s\le C/R$ and
$\sum_{s\le r}\delta_s s\le Cr$, \eqref{size} implies
\begin{equation}\label{coarse}
 \|D^2F^{\pm1}\|_\infty\le C/R,\qquad
 \sup_{x\in M}\dist(g^{\pm1}x,F^{\pm1}x)\le Cr .
\end{equation}

Fix $s\in\cS$, $\tau=\pm1$ and the parameters $\omega_t$ with $t\ne s$.
For $x\in M$ let
\begin{equation}\label{indices}
 \mathcal I_s^+(x)=\mathcal I_s(B_s x),\quad
 \mathcal I_s^-(x)=\mathcal I_s(x).
\end{equation}
Then both $g^\tau x$ and $D_xg^\tau$ depend only on
$(\omega_{s,p})_{p\in\mathcal I_s^\tau(x)}$.
For $\tau=1$ this is just \eqref{centers}. For $\tau=-1$, by
\eqref{size}, the argument of $h_s^{-1}$ is at distance at most
$C\sum_{t<s}\delta_t t\le Cs$ from $x$. Thus it suffices to
increase $C_0$ in \eqref{centers} once and for all.

From now on the constants $c$ and $C$ are independent of $m$ and of
the parameters $\omega_s$, $s\in\cS$.
We use $L$ to denote any expression of the form
$\exp(C\log^2(m+2))$.
For any fixed $a,b>0$ we have $m^a L^b\le\exp((a+bC)\log^2(m+2))$
and $Lr^a=Ls_0^a 2^{-am}\to0$ as $m\to\infty$.

For the proof of Proposition~\ref{hs} we need
$T\delta_s^2\ge cm^3$, which follows from $T=m^7$ and
$\delta_s\ge\epsilon/(5m+2)^2$. In particular,
$e^{-bT\delta_s^2}=o(v^d)$ for every $b>0$, uniformly in $s\in\cS$.

Let $\lambda=1-r^3$ as in \eqref{abel}. Since $v=s_0^{-4}r^5$,
$R=s_0^{1/4}r^{3/4}$ and $d\ge2$,
\[
 L(1-\lambda)^{-2}v^d(R/r)^d\le CLr^{19d/4-6}\le CLr^{7/2},
 \qquad R^d\le Cr^{3/2}.
\]
These estimates will be used in the proofs of
Lemmas~\ref{positive} and~\ref{difference}, respectively.

Finally, $\log L=o(n)$ and $n=o(\log(R/r))$. Thus, for any $b,C>0$,
\begin{equation}\label{limits}
 \lim_{m\to\infty}L e^{-bn}=0,\qquad
 \lim_{m\to\infty} e^{Cn} r/R=0 .
\end{equation}

\subsection{Replacing parameters by independent copies}\label{resample}
For fixed $B_v$, take $(\omega_v,X_0)$ with distribution
$\Prob_v\times\mu$ and let $X_i=g^iX_0$.
By \eqref{centers} and \eqref{indices}, $X_{i+1}$ depends only on
$X_i$ and the coordinates $\omega_{v,p}$ with
$p\in\mathcal I_v^+(X_i)=\mathcal C_v\cap B(B_v X_i,C_0v)$.
Let $D>0$ be sufficiently large. Denote by $\tau_v$ the smallest
integer $j\ge1$ such that
$\dist(X_i,X_j)\le Dv$ for some $0\le i<j$.
The sets $\mathcal I_v^+(X_i)$, $0\le i<\tau_v$, are pairwise disjoint,
since $\dist(B_vX_i,B_vX_j)>\Lambda^{-1}Dv>2C_0v$ for $0\le i<j<\tau_v$.
In Section~\ref{comparison} we use this fact to show that the
distribution of $(X_0,\ldots,X_{\tau_v})$ does not change if we choose
$\omega_v$ at each step, independently of $X_0$ and of all previous choices.

More generally, let $(\Theta_j,\nu_j)$, $j\in J$, be a finite family
of standard Borel probability spaces.
For $K\subseteq J$ let $\nu_K=\prod_{j\in K}\nu_j$.
Consider $\theta=(\theta_j)_{j\in J}$ with distribution $\nu_J$
on $\Theta=\prod_{j\in J}\Theta_j$ and write
$\theta|_K=(\theta_j)_{j\in K}$.
Let $W_0$ be a random variable with values in $\mathcal W$,
independent of $\theta$.

The pairs $(K,\theta|_K)$, $K\subseteq J$, take values in
\[
 \mathcal X=\bigsqcup_{K\subseteq J}\left(\{K\}\times
                       \prod_{j\in K}\Theta_j\right).
\]
Fix an integer $k\ge1$ and measurable maps
$\alpha_i\colon\mathcal W\times\mathcal X^{i-1}\to\{K:K\subseteq J\}$,
$1\le i\le k$.

Now take $(\theta^{(1)},\ldots,\theta^{(k)})$ with distribution
$\nu_J^k$, independent of $W_0$.
We define $Z=(Z_1,\ldots,Z_k)$ and
$\widetilde Z=(\widetilde Z_1,\ldots,\widetilde Z_k)$
inductively by
\[
\begin{aligned}
 I_i&=\alpha_i(W_0,Z_1,\ldots,Z_{i-1}),\qquad &
 Z_i&=(I_i,\theta|_{I_i}),\\
 \widetilde I_i&=\alpha_i(W_0,\widetilde Z_1,\ldots,\widetilde Z_{i-1}),\qquad &
 \widetilde Z_i&=(\widetilde I_i,\theta^{(i)}|_{\widetilde I_i}).
\end{aligned}
\]

Let $\mathcal A$ be the set of all $((K_i,t_i))_{i=1}^k\in\mathcal X^k$
such that the sets $K_1,\ldots,K_k$ are pairwise disjoint.
For any bounded measurable function $\Phi$ on $\mathcal W\times\mathcal X^k$,
\begin{equation}\label{copies}
 \E[\1_{\mathcal A}(Z)\Phi(W_0,Z)]
 =\E[\1_{\mathcal A}(\widetilde Z)\Phi(W_0,\widetilde Z)] .
\end{equation}
To prove \eqref{copies}, fix $W_0$. For $K_1,\ldots,K_k\subseteq J$ let
\[
 A(K_1,\ldots,K_k)=
 \{\theta\in\Theta:I_i(\theta)=K_i\text{ for every }1\le i\le k\}.
\]
We can determine successively
whether $I_i=K_i$ from the coordinates in $K_1,\ldots,K_{i-1}$
as long as all the preceding equalities hold. Thus
$A(K_1,\ldots,K_k)$ and the restriction of $Z$ to this set are
determined by $(\theta|_{K_i})_{i=1}^k$.
If the $K_i$ are pairwise disjoint, the random vectors
\[
 (\theta|_{K_i})_{i=1}^k
 \quad\text{and}\quad
 (\theta^{(i)}|_{K_i})_{i=1}^k
\]
have the same distribution $\nu_{K_1}\times\cdots\times\nu_{K_k}$.
Hence the two integrals coincide for each such choice of
$K_1,\ldots,K_k$. Summing over these choices and integrating with
respect to the distribution of $W_0$, we get \eqref{copies}.

In the proof of Proposition~\ref{hs} we also replace $\theta$
at a single time.
Fix $1\le i\le k$ and take $\theta'$ with distribution $\nu_J$,
independent of $(W_0,\theta)$.
Define $Z'=(Z'_1,\ldots,Z'_k)$ by
\[
 I'_j=\alpha_j(W_0,Z'_1,\ldots,Z'_{j-1}),\qquad
 Z'_j=\begin{cases}
 (I'_j,\theta'|_{I'_j})&\text{if }j=i,\\
 (I'_j,\theta|_{I'_j})&\text{if }j\ne i.
 \end{cases}
\]
Let $\mathcal A'$ be the set of all $((K_j,t_j))_{j=1}^k\in\mathcal X^k$
with $K_i\cap K_j=\varnothing$ for every $j\ne i$. For $\Phi$ as in~\eqref{copies},
\begin{equation}\label{onecopy}
 \E[\1_{\mathcal A'}(Z)\Phi(W_0,Z)]
 =\E[\1_{\mathcal A'}(Z')\Phi(W_0,Z')] .
\end{equation}
Indeed, if
$K_i\cap\bigcup_{\ell\ne i}K_\ell=\varnothing$, then
$\theta|_{K_i}$ is independent of $(\theta|_{K_\ell})_{\ell\ne i}$.

Finally, let $\mathcal Z=\sigma(W_0,Z)$ and fix $K\subseteq J$.
The sets $I_1,\ldots,I_k$ need not be pairwise disjoint.
The event $E_K=\{K\cap\bigcup_{i=1}^k I_i=\varnothing\}$
belongs to $\mathcal Z$, since $Z_i$ determines $I_i$.
For any $\mathcal Z$-measurable random variable $V$ with values
in $\mathcal V$ and any bounded measurable function $\Phi$ on
$\mathcal V\times\prod_{j\in K}\Theta_j$,
\begin{equation}\label{unobserved}
 \E\big(\Phi(V,\theta|_K)\mid\mathcal Z\big)
 =\int\Phi(V,t)\dd\nu_K(t)
 \quad\text{on }E_K.
\end{equation}
To see this, let $Y$ be a
bounded $\mathcal Z$-measurable function. Fix $W_0$ and write
$A=A(K_1,\ldots,K_k)$, with $K\cap\bigcup_i K_i=\varnothing$.
Then $\1_A$ and the restriction of $Z$ to $A$ depend only on
$\theta|_{J\setminus K}$. By Fubini's theorem,
\[
 \int_A Y\Phi(V,\theta|_K)\dd\nu_J
 =\int_A Y\left(\int\Phi(V,t)\dd\nu_K(t)\right)d\nu_J .
\]
Summing over all such $K_1,\ldots,K_k$ and integrating with respect
to the distribution of $W_0$, we obtain \eqref{unobserved}.

\section{Close returns}\label{returns}

\subsection{The first close return}\label{comparison}
For each $s\in\cS$ we compare the orbit of $g$ with the Markov chain
obtained by keeping $B_s$ fixed and choosing the maps $h_t$ with $t\le s$
independently at each step.
In Lemma~\ref{short} we estimate the probability of a close return
for a larger class of chains.

A Markov kernel $Q$ on $M$ is a family of probability measures
$\{Q(x,\cdot):x\in M\}$ such that $x\mapsto Q(x,E)$ is measurable
for every Borel set $E\subset M$.
For Markov kernels $P,Q$ and any bounded measurable function $u$ we write
\[
 Qu(x)=\int u(y)Q(x,dy),\quad
 (\mu Q)(E)=\int Q(x,E)\dd\mu(x),\quad
 (PQ)(x,E)=\int Q(y,E)P(x,dy).
\]
Thus $(PQ)u=P(Qu)$.
We call $Q$ \emph{bistochastic} if $\mu Q=\mu$.
In this case, $Q(u^2)$ is integrable for $u\in L^2(\mu)$ and,
by Jensen's inequality,
$\|Qu\|_2^2\le\int Q(u^2)\dd\mu=\|u\|_2^2$.

Let $\Sigma$ be a measurable space and, for each $\theta\in\Sigma$ and
$x\in M$, let $K_\theta(x,\cdot)$ be a finite measure on $M$ absolutely
continuous with respect to $\mu$. Assume that
$(\theta,x)\mapsto K_\theta(x,E)$ is measurable for every Borel set $E\subset M$.
For the proof of Proposition~\ref{weighted} we need a density
$p_{K_\theta}(x,\cdot)$ whose value at each $y$ depends only on
$K_\theta(x,\cdot)$.
We take
\[
 p_{K_\theta}(x,y)=
 \begin{cases}
 \displaystyle\lim_{\ell\to\infty}
 \frac{K_\theta(x,B(y,1/\ell))}{\mu(B(y,1/\ell))}
     &\text{if the limit exists and is finite},\\[6pt]
 0   &\text{otherwise}.
 \end{cases}
\]
In the charts of Section~\ref{charts}, for all sufficiently small $\rho>0$,
\[
 B_{\R^d}(y,c\rho)\subset B(y,\rho)\subset B_{\R^d}(y,C\rho).
\]
Fix $\theta,x$ and let $p$ be a density of $K_\theta(x,\cdot)$
with respect to $\mu$ \cite[Theorem~A.2.18]{VO}. Then
\[
 \left|\frac{K_\theta(x,B(y,\rho))}{\mu(B(y,\rho))}-p(y)\right|
 \le \frac C{\rho^d}\int_{B_{\R^d}(y,C\rho)}|p(z)-p(y)|\dd z .
\]
By \cite[Theorem~A.2.15]{VO}, for $\mu$-almost every $y$,
\[
 p_{K_\theta}(x,y)=
 \lim_{\rho\to0}\frac{K_\theta(x,B(y,\rho))}{\mu(B(y,\rho))}=p(y).
\]
This proves that $K_\theta(x,dy)=p_{K_\theta}(x,y)\dd\mu(y)$.

Consider the probability kernel
\[
 \overline K_\theta(x,\cdot)=
 \begin{cases}
 K_\theta(x,\cdot)/K_\theta(x,M)&\text{if }K_\theta(x,M)>0,\\
 \mu&\text{if }K_\theta(x,M)=0 .
 \end{cases}
\]
By \cite[Lemma~1.38(i)]{K}, for every $\rho>0$ the function
\[
 (\theta,x,y)\mapsto
 K_\theta(x,M)\int\1_{\{\dist(y,z)<\rho\}}\overline K_\theta(x,dz)
 =K_\theta(x,B(y,\rho))
\]
is measurable. It follows that $(\theta,x,y)\mapsto p_{K_\theta}(x,y)$
is measurable. Moreover,
\begin{equation}\label{samekernel}
 K_\theta(x,\cdot)=K_{\theta'}(x,\cdot)
 \quad\Longrightarrow\quad p_{K_\theta}(x,y)=p_{K_{\theta'}}(x,y)
 \quad\text{for every }y.
\end{equation}

For $s,u\in\cS$ with $s\le u$, let $H_{s,u}x$ be obtained from $x$
by applying the $h_t$ with $t\in\cS\cap[s,u)$ in decreasing order of $t$.
Thus $H_{s,s}=\mathrm{id}$, $H_{r,R}=H$ and $H_{2v,r}=A$
(see~\eqref{maps}). We have
\[
 h_s B_s=H_{s,u}h_u B_u,\qquad g=H_{v,s}h_s B_s .
\]

Unless otherwise stated, we choose the initial point $X_0$
according to the distribution $\mu$, independently of all the parameters.
Let $s\in\cS$ and let $(Q_i)_{i\ge1}$ be a sequence of bistochastic
kernels that do not depend on $(\omega_t)_{t\in\cS}$.
For fixed $B_s$, consider the Markov chain $(X_i)_{i\ge0}$ with
transition probabilities
\begin{equation}\label{transition}
 P_i(x,E)=\E_s Q_i(h_s B_s x,E),\qquad i\ge1 .
\end{equation}
We have $\mu P_i=\mu Q_i=\mu$, since $h_s B_s$ preserves $\mu$.
If $Q_i(z,E)=\Prob\{H_{v,s}z\in E\}$ for all $i$, then
\[
 P_i(x,E)=\E_s\int\1_E(H_{v,s}h_sB_s x)\prod_{t<s}d\Prob_t(\omega_t)
          =\int\1_E(gx)\prod_{t\le s}d\Prob_t(\omega_t).
\]

In general, we construct the chain \eqref{transition} as follows.
Since $M$ is a standard Borel space,
each $Q_i$ may be written in the form
\[
 Q_i(x,E)=\int_0^1\1_E(\Phi_i(x,t))\dd t
 \quad\text{for every }x\in M\text{ and every Borel set }E\subset M,
\]
where $\Phi_i:M\times[0,1]\to M$ is measurable (see~\cite[Lemma~2.22]{K}).

Denote by $\mathrm{Leb}$ the Lebesgue measure on $[0,1]$. For $k\ge1$ let
\[
 \big((\omega_t)_{t>s}, X_0,(\theta_i,t_i)_{i=1}^k\big)
 \in\widetilde\Omega_s\times M\times(\Omega_s\times[0,1])^k
\]
be a random variable with distribution $\widetilde{\Prob}_s\times\mu\times(\Prob_s\times\mathrm{Leb})^k$. We define
\[
 X_i=\Phi_i\big(h_s(\theta_i)B_s X_{i-1},t_i\big),
 \qquad 1\le i\le k .
\]
Here $B_s$ is the same for all $i$ and depends only on $(\omega_t)_{t>s}$.
Thus, we may take the conditional distribution of
$(X_0,(\theta_i,t_i)_{i=1}^k)$ given $B_s$ to be $\mu\times(\Prob_s\times\mathrm{Leb})^k$.

We extend the definition of $\tau_v$ in Section~\ref{resample} to all
$s\in\cS$. For a path $X=(X_i)_{i\ge0}$
in $M$, the time of the first close return at scale $s$ is
\begin{equation}\label{firstreturn}
 \tau_s=\tau_s(X)=\inf\{j\ge1:\min_{0\le i<j}\dist(X_i,X_j)\le Ds\},
\end{equation}
where $D>0$ is sufficiently large. Since $M$ is compact, $\tau_s(X)$ is finite.
For $X=(X_0,\ldots,X_k)$ the infimum is taken over $1\le j\le k$,
with the convention $\inf\varnothing=\infty$.

Consider first $X_i=g^i X_0$ on $\Omega\times M$ with probability
$\Prob\times\mu$. Fix the parameters at scales larger than $s$
and take $W_0=X_0$ in Section~\ref{resample}.
By \eqref{size}, $\dist(B_t X_i,B_s X_i)\le C\sum_{t<u\le s}\delta_u u
\le C's$ for every $t\in\cS$ with $t\le s$. Take $C>C'+C_0$ and $D>2\Lambda C$.
For every $i\ge0$ let
\[
 I_i=
 \begin{cases}
 \{(t,p):t\in\cS,t\le s,\ p\in\mathcal C_t\cap B(B_sX_i,Cs)\}
       &\text{if }i<\tau_s,\\
 \varnothing&\text{if }i\ge\tau_s .
 \end{cases}
\]
By \eqref{centers}, for $i<\tau_s$ the point $X_{i+1}$ depends
only on $X_i$ and $(\omega_{t,p})_{(t,p)\in I_i}$.
For $i<j<\tau_s$,
\[
 \dist(B_s X_i,B_s X_j)>\Lambda^{-1}Ds>2Cs .
\]
Thus the $I_i$ are pairwise disjoint. If $\tau_s<\infty$,
$X_{\tau_s}$ is a measurable function of $X_0$ and
$\big(I_i,(\omega_{t,p})_{(t,p)\in I_i}\big)_{i<\tau_s}$.
By \eqref{copies}, for every $N\ge1$ the distribution of the path
stopped at $\min\{N,\tau_s\}$ is unchanged if we choose independent
copies of all the $h_t$, $t\le s$, at each step.

Next let $(X_i)$ be the chain \eqref{transition} and take
$u\in\cS$, $u\ge s$. Fix $B_u$. All the steps use the same $h_t$
for $s<t\le u$. For $N\ge1$ we apply \eqref{copies} with
$W_0=(X_0,(\theta_i,t_i)_{i=1}^N)$. For $i<\tau_u(X)$,
$X_{i+1}$ is a function of $W_0$, $X_i$ and the coordinates
\[
 \omega_{t,p},\qquad s<t\le u,\quad p\in\mathcal C_t\cap B(B_uX_i,Cu) .
\]
The sets of indices are pairwise disjoint since, by \eqref{firstreturn},
$\dist(B_uX_i,B_uX_j)>\Lambda^{-1}Du>2Cu$ for~$i<j<\tau_u(X)$.

If we choose the $h_t$, $s<t\le u$, independently at each step,
the transitions become
\begin{align*}
 P_{u,i}(x,E)&=\E_u Q_{u,i}(h_uB_u x,E),\\
 Q_{u,i}(z,E)&=\int Q_i(H_{s,u}z,E)\prod_{s\le t<u}d\Prob_t(\omega_t).
\end{align*}
In particular, $\mu Q_{u,i}=\mu$ and $P_{s,i}=P_i$.

Let $Y=(Y_i)$ be the chain with initial distribution $\mu$ and
transitions $P_{u,i}$. By \eqref{copies}, \mbox{for every $N\ge1$},
\begin{equation}\label{stopped}
 \Prob\big\{(X_i)_{i=0}^{\min\{N,\tau_u(X)\}}\in E\mid B_u\big\}
 =\Prob\big\{(Y_i)_{i=0}^{\min\{N,\tau_u(Y)\}}\in E\mid B_u\big\}
\end{equation}
for every choice of $B_u$ and every Borel subset $E$ of
$\bigsqcup_{j=1}^N M^{j+1}$.

Fix $i\ge1$. In the transition from $X_{i-1}$ to $X_i$ we may
replace any of the $h_t$, $s\le t<u$, by independent copies,
possibly with $\delta_t$ multiplied by a fixed constant. Include
these copies in $W_0$ and apply the same argument to the remaining
perturbations. For $D$ sufficiently large the sets of indices are
still disjoint. Thus \eqref{stopped} holds for the modified process
$X$ and the chain $Y$ with the corresponding change in $Q_{u,i}$.

\subsection{An estimate for short orbits}
For $s\in\cS$ let
\[
 c_s=\begin{cases}
  1&\text{if }s\ge R,\\
  (R/r)^d&\text{if }s\le r.
 \end{cases}
\]
Since $r^+=R$, $(r^+)^d c_{r^+}=R^d=r^d c_r$. For
$s\in\cS\setminus\{r,s_0\}$ we have $s^+=2s$ and $c_{s^+}=c_s$.
Thus, for every $s\in\cS$ with $s<s_0$,
\begin{equation}\label{gap}
 (s^+)^d c_{s^+}\le 2^d s^d c_s .
\end{equation}

\begin{lemma}\label{short}
For every sufficiently large $D$ there exists $C=C(D)>0$ such that,
for all $s\in\cS$ and $1\le N\le10m^8$,
both the chain~\eqref{transition} and the orbit $X_i=g^iX_0$ satisfy
\begin{equation}\label{shortbound}
 \Prob\{\tau_s(X)\le N\}\le Ls^d c_s,\qquad L=\exp(C\log^2(m+2)).
\end{equation}
For the chain, $\Prob=\widetilde{\Prob}_s\times\mu\times(\Prob_s\times\mathrm{Leb})^N$.
If $s'\in\cS$ and $s'\le s$, then \eqref{shortbound} also holds for
the process obtained from the orbit by choosing independent copies of
the $h_t$, $t\le s'$, at each step.
\end{lemma}

\begin{proof}
We begin with returns to the initial point. Let
\[
 a_s(k)=\sup_{Q_1,\ldots,Q_k}\Prob\{\dist(X_0,X_k)\le Ds\},
 \qquad a(N)=\max_{\substack{s\in\cS\\1\le k\le N}}
                  \frac{a_s(k)}{s^d c_s},
\]
where the supremum is over the kernels in \eqref{transition}.
By Lemma~\ref{density}(1) and $\mu Q_i=\mu$,
\[
 P_i(x,E)\le C(\delta_s s)^{-d}\int Q_i(y,E)\dd\mu(y)
           \le Cm^{2d}s^{-d}\mu(E)\qquad\text{for every }B_s.
\]
For any bistochastic kernel $Q$, we also have
\[
 (P_iQ)(x,E)\le Cm^{2d}s^{-d}\int Q(y,E)\dd\mu(y)
 =Cm^{2d}s^{-d}\mu(E).
\]
In particular, $(P_i\cdots P_j)(x,E)\le Cm^{2d}s^{-d}\mu(E)$
for every $1\le i\le j\le k$. Clearly $a_{s_0}(k)\le1$. Moreover, $\tau_{s_0}\ge1$, so that
\eqref{stopped} with $u=s_0$ applies to $(X_0,X_1)$ and
$a_s(1)\le Cm^{2d}s_0^{-d}s^d$.

For $k\ge2$ and $s<s_0$, let
$\Delta=\min_{0\le i<j<k}\dist(X_i,X_j)$. Thus
$\{\Delta>Du\}=\{\tau_u\ge k\}$, since $X_k$ does not occur
in $\Delta$. By \eqref{stopped} with $u=s_0$ and
$(P_{s_0,1}\cdots P_{s_0,k})(x,E)\le Cm^{2d}s_0^{-d}\mu(E)$,
\[
 \Prob\{\Delta>Ds_0,\dist(X_0,X_k)\le Ds\}\le Cm^{2d}s_0^{-d}s^d .
\]
Observe that
\[
 \{\Delta\le Ds_0\}=\{\Delta\le Ds\}\sqcup
 \bigsqcup_{\substack{u\in\cS\\s\le u<s_0}}\{Du<\Delta\le Du^+\}.
\]
If $Du<\Delta\le Du^+$, then $\tau_u\ge k$. Thus we may use
\eqref{stopped} up to time $k$ and then omit the condition $\Delta>Du$.
For $u=s$ no change of scale is needed and we include
$\{\Delta\le Ds\}$ as well. Thus, for each $s\le u<s_0$, it
remains to estimate
\[
 \Prob\{\Delta\le Du^+,\dist(X_0,X_k)\le Ds\},
\]
where $X$ now denotes the chain with transitions $P_{u,i}$ and
$\Delta=\min_{0\le i<j<k}\dist(X_i,X_j)$.
We shall use a bistochastic kernel to close the path. Any two
vertices then divide the cycle into two arcs, one of length
at most $\lfloor k/2\rfloor$.

For each $z\in\mathcal C_s$ take a smooth function
$\psi_z:M\to[0,1]$ equal to one on $B(z,(D+1)s)$ and supported
in $B(z,(D+2)s)$. Let $\chi_z=\psi_z/\sum_{w\in\mathcal C_s}\psi_w$
and define
\[
 J_s(x,y)=\sum_{z\in\mathcal C_s}\frac{\chi_z(x)\chi_z(y)}{\int\chi_z\dd\mu},
 \qquad J_s(x,dy)=J_s(x,y)\dd\mu(y).
\]
Since $J_s(x,y)=J_s(y,x)$ and
$\int J_s(x,y)\dd\mu(y)=\sum_z\chi_z(x)=1$, the kernel $J_s$ is bistochastic.
If \mbox{$\dist(x,y)\le Ds$}, take $z\in\mathcal C_s\cap B(x,s)$.
Then $\psi_z(x)=\psi_z(y)=1$ and $\chi_z(x)\chi_z(y)\ge C_{D+2}^{-2}$,
since \mbox{$\sum_w\psi_w\le C_{D+2}$}. Moreover,
$\int\chi_z\dd\mu\le Cs^d$. Hence
\[
 J_s(x,y)\ge c s^{-d}\1_{\{\dist(x,y)\le Ds\}} .
\]

Denote by $p_i(x,\cdot)$ the density of $P_{u,i}(x,\cdot)$,
$1\le i\le k$, and let
\[
 \tilde p_k(x,y)=\int p_k(x,z)J_s(z,y)\dd\mu(z).
\]
Recall that $\Delta$ does not depend on $x_k$. Using
$\1_{\{\dist(x_0,x_k)\le Ds\}}\le Cs^dJ_s(x_k,x_0)$ and
integrating with respect to $x_k$, we get
\begin{align*}
 &\Prob\{\Delta\le Du^+,\dist(X_0,X_k)\le Ds\mid B_u\}\\
 &\qquad\le Cs^d\int_{M^k}\1_{\{\Delta\le Du^+\}}
 \tilde p_k(x_{k-1},x_0)\prod_{i=1}^{k-1}p_i(x_{i-1},x_i)
 \dd\mu^k.
\end{align*}
Now
\[
 \1_{\{\Delta\le Du^+\}}\le
 \sum_{0\le i<j<k}\1_{\{\dist(x_i,x_j)\le Du^+\}}.
\]
Fix $0\le i<j<k$ and let
\[
 \ell=\min\{j-i,k-j+i\},\qquad
 (x,y,i_0)=
 \begin{cases}
  (x_i,x_j,i)&\text{if } j-i\le k/2,\\
  (x_j,x_i,j)&\text{if } j-i>k/2 .
 \end{cases}
\]
Write $K_t=P_{u,t}$ for $1\le t<k$, $K_k=P_{u,k}J_s$ and
$K_{t+k}=K_t$ for $t\ge1$. Denote by $p'$ and $p''$ the densities
of $K_{i_0+1}\cdots K_{i_0+\ell}$ and $K_{i_0+\ell+1}\cdots K_{i_0+k}$,
respectively. By Fubini's theorem, for $(\mu\times\mu)$-almost
every $(x,y)$,
\[
 \int_{M^{k-2}}\tilde p_k(x_{k-1},x_0)
 \prod_{t=1}^{k-1}p_t(x_{t-1},x_t)
 \prod_{\substack{0\le t<k\\t\ne i,j}}d\mu(x_t)
 =p'(x,y)p''(y,x).
\]
As $\mu J_s=\mu$, we have $K_t(x,E)\le Cm^{2d}u^{-d}\mu(E)$
for every $t$. Hence $\|p''\|_\infty\le Cm^{2d}u^{-d}$ and
\begin{align*}
 &\int_{\dist(x,y)\le Du^+}p'(x,y)p''(y,x)\dd\mu(x)\dd\mu(y)\\
 &\qquad\le Cm^{2d}u^{-d}\int_{\dist(x,y)\le Du^+}p'(x,y)\dd\mu(x)\dd\mu(y).
\end{align*}
Let $Y=(Y_0,\ldots,Y_\ell)$ be the chain with initial distribution
$\mu$ and transitions $K_{i_0+1},\ldots,K_{i_0+\ell}$.
The conditional distribution of $(Y_0,Y_\ell)$ given $B_u$ is
absolutely continuous with respect to $\mu\times\mu$, with density $p'$.
The transitions have the form \eqref{transition} at scale $u$, since
\[
 K_k(x,E)=\E_u (Q_{u,k}J_s)(h_u B_u x,E)
\]
and $Q_{u,k}J_s$ is bistochastic and does not depend on $B_u$.
Let $Z=(Z_0,\ldots,Z_\ell)$ be the chain obtained from $Y$ by
choosing an independent copy of $h_{u^+}$ at each step.
The transitions of $Z$ have the form \eqref{transition} at scale
$u^+$ and preserve $\mu$ for every $B_{u^+}$. In particular,
\mbox{$\Prob\{Z_a\in E\mid B_{u^+}\}=\mu(E)$} for every Borel set
$E\subset M$ and $0\le a\le\ell$. For $0\le a<b\le\ell$ we have
$b-a\le\lfloor k/2\rfloor$ and
\[
 \Prob\{\dist(Z_a,Z_b)\le Du^+\}
 =\E\big[\Prob\{\dist(Z_a,Z_b)\le Du^+\mid B_{u^+}\}\big]
 \le a_{u^+}(b-a).
\]
Applying \eqref{stopped} to $Y$ and $Z$ at scale $u^+$ and
integrating with respect to $\widetilde{\Prob}_{u^+}$, we obtain
\begin{align*}
 \E\int_{\dist(x,y)\le Du^+}p'(x,y)\dd\mu(x)\dd\mu(y)
 &=\Prob\{\dist(Y_0,Y_\ell)\le Du^+\}\\
 &\le\Prob\{\tau_{u^+}(Y)\le\ell\}=\Prob\{\tau_{u^+}(Z)\le\ell\}\\
 &\le\sum_{0\le a<b\le \ell}a_{u^+}(b-a)\\
 &\le k^2(u^+)^d c_{u^+} a(\lfloor k/2\rfloor).
\end{align*}
Summing over $0\le i<j<k$ and using \eqref{gap} and $c_u\le c_s$,
we find
\begin{align*}
 \Prob\{\Delta\le Du^+,\dist(X_0,X_k)\le Ds\}
 &\le Cm^{2d}k^4s^d u^{-d}(u^+)^dc_{u^+}a(\lfloor k/2\rfloor)\\
 &\le Cm^{2d}k^4s^dc_s a(\lfloor k/2\rfloor).
\end{align*}
We sum over the possible values of $u$ and include the case
$\Delta>Ds_0$. As there are at most $5m+1$ such values,
\[
 a(N)\le C m^{2d+1}\big(1+N^4 a(\lfloor N/2\rfloor)\big)
 \quad\text{for every }N\ge2 .
\]
Since $a(1)\le Cm^{2d}$, by induction on $\lfloor\log_2 N\rfloor$
we have, for $1\le N\le10m^8$,
\[
 1+a(N)\le (Cm^{2d+33})^{1+\log_2 N}
 \le \exp(C'\log^2(m+2)).
\]
By Section~\ref{comparison}, for every process in the statement
we may compute $\Prob\{\tau_s\le N\}$ using a chain of the form
\eqref{transition} at scale $s$. For this chain,
\[
 \Prob\{\tau_s\le N\}\le\sum_{0\le i<j\le N} a_s(j-i)
 \le N^2s^dc_s a(N)\le Ls^dc_s .
\qedhere
\]
\end{proof}

\section{From a single map to a Markov chain}\label{twopoints}

For $\omega=(\omega_t)_{t>v}\in\widetilde\Omega_v$, consider the
Markov chain~\eqref{transition} with $s=v$ and $Q_i(z,E)=\1_E(z)$
for all $i$. At each step we apply the same map $B_v=AHF$ followed by
an independent copy of $h_v$.
The transition operator $P=P_\omega$ and its adjoint $P^*$ on $L^2(\mu)$
are given by
\[
 Pu(x)=\E_v u(h_v A H F x),\qquad
 P^*u(y)=\E_v u(F^{-1}H^{-1}A^{-1}h_v^{-1}y).
\]
The formula for $P^*$ follows by a change of variables, since
$h_v A H F$ preserves $\mu$.

\subsection{An estimate for two nearby points}
Let $\|\cdot\|_{\HS}$ denote the Hilbert--Schmidt norm.
In Proposition~\ref{hs} we estimate
$\int\|P_\omega^k\|_{\HS}^2\dd\widetilde{\Prob}_v(\omega)$
for $T\le k\le4T$.
For this we consider pairs of points whose distance is at most $Cv$
both before and after we apply the same sequence of $k-2$~intermediate maps $h_v B_v$.

Suppose that $K$ is a kernel of the form $K(x,dy)=p_K(x,y)\dd\mu(y)$
with $p_K\in L^2(\mu\times\mu)$.
Then $\|Ku\|_2\le\|p_K\|_2\|u\|_2$ for every $u\in L^2(\mu)$.
Let $(e_i)_i$ be an orthonormal basis of $L^2(\mu)$.
By Parseval's identity \cite[Theorem~1.3(iii)]{T} applied to
$p_K(x,\cdot)$ for almost every $x$,
\[
 \sum_i\|Ke_i\|_2^2
 =\int\sum_i|\langle p_K(x,\cdot),e_i\rangle|^2\dd\mu(x)
 =\int |p_K(x,y)|^2\dd\mu(x)\dd\mu(y).
\]
By \cite[Lemma~6.11]{T}, $K$ is Hilbert--Schmidt and
$\|K\|_{\HS}=\|p_K\|_2$. For two such operators $A,B$ with kernels
$a,b$, respectively, $\|A\pm B\|_{\HS}^2=\|a\pm b\|_2^2$. Hence
\begin{equation}\label{hsinner}
 \langle A,B\rangle_{\HS}=\sum_i\langle Ae_i,Be_i\rangle
 =\int a(x,y)b(x,y)\dd\mu(x)\dd\mu(y).
\end{equation}
Since $K^*$ has kernel $p_K(y,x)$, $\|K^*\|_{\HS}=\|K\|_{\HS}$.

Given $x\in M$, $\tau=\pm1$ and $k\ge1$, consider the Markov chain
$X=(X_0,\ldots,X_k)$ defined by
\[
 X_0=x,\qquad X_{i+1}=(h_v(\zeta_i)B_v)^\tau X_i,\quad 0\le i<k,
\]
where $\boldsymbol\zeta=(\zeta_0,\ldots,\zeta_{k-1})\in\Omega_v^k$
is chosen according to the product measure $\Prob_v^k$.
The transition probabilities of $X$ are
$P_\tau(x,E)=\Prob_v\{(h_vB_v)^\tau x\in E\}$, so that
$P_+=P$ and $P_-=P^*$ on $L^2(\mu)$.

We call a path $x_0,\ldots,x_k$ \emph{separated} if
\begin{equation}\label{separated}
 \min_{0\le i<j\le k}\dist(x_i,x_j)>DR.
\end{equation}
For the chain $X$ this is equivalent to $\tau_R(X)>k$, by \eqref{firstreturn}.
We also consider the kernel
\[
 K_{\tau,k}(x,E)=\Prob_v^k\{\tau_R(X)>k,X_k\in E\}
 \le\Prob_v^k\{X_k\in E\}=P_\tau^k(x,E).
\]
The path $x_0,\ldots,x_k$ is separated if and only if
$x_k,\ldots,x_0$ is separated. Thus $K_{-,k}=K_{+,k}^*$, since
$\mu(dx)P(x,dy)=\mu(dy)P^*(y,dx)$.

For every $x\in M$ and every Borel set $E\subset M$,
\[
 P_\tau(x,E)\le C(\delta_v v)^{-d}\mu(E).
\]
For $\tau=1$ this follows from Lemma~\ref{density}(1).
For $\tau=-1$ choose the center $p$ for $x$ as in the proof of
Lemma~\ref{density}. Fixing the parameters at the other centers,
we have
\[
 B_v^{-1}h_v^{-1}x=B_v^{-1}\phi_1^{-1}Z_-,\qquad
 \int f_-(J,z)\dd\nu(J)\le\frac{1}{\kappa_d(\delta_v v)^d}.
\]
The map $B_v^{-1}\phi_1^{-1}$ preserves volume and the bound
is independent of the parameters at the other centers.
Integrating with respect to these parameters, we get
\[
 P_-(x,E)=\E_v\1_E(B_v^{-1}h_v^{-1}x)
 \le\frac{\mu(E)}{\kappa_d(\delta_v v)^d}.
\]

Let $p_\tau$ be the density of $P_\tau$ chosen as in
Section~\ref{comparison}. Taking $E=B(y,1/\ell)$ and letting
$\ell\to\infty$, we obtain
\[
 \sup_{x,y\in M}p_\tau(x,y)\le C(\delta_v v)^{-d}.
\]
For $k\ge1$ a density of $K_{\tau,k}$ is
\[
 \int_{M^{k-1}}\1_{\{\tau_R>k\}}
 \prod_{i=0}^{k-1}p_\tau(x_i,x_{i+1})\prod_{i=1}^{k-1}d\mu(x_i).
\]
If we omit $\1_{\{\tau_R>k\}}$, the integral is a density of
$P_\tau^k$, namely
\[
 \int p_\tau(z,x_k)P_\tau^{k-1}(x_0,dz)
 \le C(\delta_v v)^{-d}P_\tau^{k-1}(x_0,M)=C(\delta_v v)^{-d}.
\]
Thus $K_{\tau,k}$ and $P_\tau^k$ are Hilbert--Schmidt for every $\omega$.

\begin{proposition}\label{hs}
If $D$ is sufficiently large, then for $\tau=\pm1$ and every
$T\le k\le4T$,
\begin{equation}\label{hsbound}
 \E\|P_\tau^k\|_{\HS}^2\le L(R/r)^d,\qquad
 \E\|K_{\tau,k}\|_{\HS}^2\le L,
\end{equation}
where $\E\Phi=\int_{\widetilde\Omega_v}\Phi(\omega)\dd\widetilde{\Prob}_v(\omega)$.
\end{proposition}

\begin{proof}
Since $P_-=P_+^*$ and $K_{-,k}=K_{+,k}^*$, it suffices to consider
$\tau=1$. Write $p=p_+$ and $q=k-2$. For the $q$ intermediate steps
we use
$(\omega,\boldsymbol\zeta)\in\widetilde\Omega_v\times\Omega_v^q$ with
distribution $\widetilde{\Prob}_v\times\Prob_v^q$.

For $G_i=h_v(\zeta_i)B_v$, $0\le i<q$, let
\[
 x_0=x,\quad x_{i+1}=G_i x_i,\quad Sx=x_q,\qquad
 \Delta_q(x)=\min_{0\le i<j<q}\dist(x_i,x_j).
\]
Let
\[
 (I(x),C_*)=
 \begin{cases}
 (1,(R/r)^d)&\text{if }K=P^k,\\
 (\1_{\{\Delta_q(x)>DR\}},1)&\text{if }K=K_{+,k}.
 \end{cases}
\]
If the path $(z,x_0,\ldots,x_q,w)$ satisfies \eqref{separated},
then $\Delta_q(x)>DR$. Thus, in either case, for almost every $(z,w)$,
\[
 p_K(z,w)\le\E\left(\int p(z,x)I(x)p(Sx,w)\dd\mu(x)
                  \,\middle|\,\omega\right).
\]
By Jensen's inequality,
\[
 \E\|K\|_{\HS}^2\le
 \E\int\left(\int p(z,x)I(x)p(Sx,w)\dd\mu(x)\right)^2
        \dd\mu(z)\dd\mu(w).
\]
For $y\in M$ let $y_0=y$ and $y_{i+1}=G_i y_i$, with the same
$G_i$ as in $x_{i+1}=G_i x_i$.
By Lemma~\ref{density}(1), $\|p\|_\infty\le Cm^{2d}v^{-d}$ and
$p(z,x)=0$ unless $\dist(AHFz,x)\le Cv$. Let $b=C_1v$ with $C_1$
large. Since $(AHF)^{-1}$ is $\Lambda$-Lipschitz and
$\int p(z,x)\dd\mu(z)=\int p(x,w)\dd\mu(w)=1$ for almost every $x$,
we have
\begin{align*}
 \int p(z,x)p(z,y)\dd\mu(z)
 &\le Cm^{2d}v^{-d}\1_{\{\dist(x,y)\le b\}},\\
 \int p(Sx,w)p(Sy,w)\dd\mu(w)
 &\le Cm^{2d}v^{-d}\1_{\{\dist(Sx,Sy)\le b\}} .
\end{align*}
Let $\nu_b$ be the measure defined by
\[
d\nu_b(x,y)=b^{-d}\1_{\{\dist(x,y)\le b\}}\dd\mu(x)\dd\mu(y).
\]
By Fubini's theorem,
\[
 \E\|K\|_{\HS}^2\le Cm^{4d}b^{-d}\mathcal P,\qquad
 \mathcal P=\E\int I(x)I(y)\1_{\{\dist(x_q,y_q)\le b\}}\dd\nu_b(x,y).
\]
Thus, it suffices to prove that
\begin{equation}\label{pair}
 \mathcal P\le L b^d C_* .
\end{equation}

\medskip\noindent\emph{Choice of the scale.}
Take $K_0,D_0$ large and $D>2D_0$. Let
\[
 \Delta=\min\{\Delta_q(x),\Delta_q(y)\},\qquad
 t_0=\min\{t\in\cS:t\ge K_0b\}.
\]
For large $m$ we have $t_0<2K_0b$ and $D_0t_0<DR$.
Suppose first that $\Delta\le D_0t_0$. Then $I(x)I(y)=0$ for
$K=K_{+,k}$. For $K=P^k$ we apply Lemma~\ref{short} with $s=t_0$
and $s'=v$ to each of the two paths. Since the densities of the two marginals of $\nu_b$
are bounded by a constant independent of $b$,
\[
 \E\int\1_{\{\Delta\le D_0t_0\}}\dd\nu_b(x,y)
 \le Lt_0^d(R/r)^d\le Lb^d(R/r)^d .
\]
If $\Delta>D_0t_0$, let
\[
 s_*=\max\{t\in\cS:D_0t<\Delta\}.
\]
If $K=K_{+,k}$ and $I(x)I(y)=1$, then $\Delta>DR$ and so $s_*\ge R$.
For $s\in\cS$, $s<s_0$, let
\begin{equation}\label{coincidence}
 \mathcal A_s=\left\{(z_0,\ldots,z_{q-1})\in M^q:
 \min_{0\le i<j<q}\dist(z_i,z_j)\le D_0s^+\right\},
\end{equation}
and let $\mathcal A_{s_0}=M^q$. Write $\mathbf x=(x_0,\ldots,x_{q-1})$
and $\mathbf y=(y_0,\ldots,y_{q-1})$. By maximality of $s_*$, for every $s\in\cS$ with $s\ge t_0$,
\[
 \{s_*=s\}=\{\Delta>D_0s\}\cap
 \big(\{\mathbf x\in\mathcal A_s\}\cup\{\mathbf y\in\mathcal A_s\}\big).
\]
For each pair of paths write
\[
 \Gamma_s=\{\Delta>D_0s,\mathbf x\in\mathcal A_s,\dist(x_q,y_q)\le b\}.
\]
Since $\nu_b$ and $\Delta$ are symmetric in $x,y$ and $0\le I(x)I(y)\le1$,
\[
 \E\int_{\{s_*=s\}}I(x)I(y)\1_{\{\dist(x_q,y_q)\le b\}}\dd\nu_b(x,y)
 \le 2\E\int\1_{\Gamma_s}\dd\nu_b(x,y).
\]

Fix $s\in\cS$ with $s\ge t_0$, taking $s\ge R$ if $K=K_{+,k}$.
Fix also $x,y$ with $\dist(x,y)\le b$, $\boldsymbol\zeta$ and
$(\omega_t)_{t>v,\,t\ne s}$. Then
\[
 G_i=A_{s,i}h_s(\theta)B_s,\qquad
 A_{s,i}=h_v(\zeta_i)H_{v^+,s},\quad \theta=\omega_s,
\]
where $H_{v^+,s}$ is as in Section~\ref{comparison}.
For $0\le i<q$ let
\[
 U_i=B_s x_i,\quad V_i=B_s y_i,\qquad
 \mathcal L_i=\mathcal I_s^+(x_i)\cup\mathcal I_s^+(y_i).
\]
Since $B_s$ is fixed, $x_i,y_i$ determine $\mathcal L_i$.
By \eqref{indices}, $x_{i+1},y_{i+1}$ are measurable functions of
$x_i,y_i$ and $\theta|_{\mathcal L_i}$. In particular,
$(x_i,y_i)_{i=0}^q$ is measurable with respect to
$\sigma((\mathcal L_i,\theta|_{\mathcal L_i})_{0\le i<q})$.

Choose $\Lambda/K_0<\gamma<a/\Lambda^3$ and let
\[
 i_*=i_*(\mathbf x,\mathbf y)=\min\big(\{0\le j<q:\dist(U_j,V_j)\ge\gamma s\}\cup\{q\}\big).
\]
Since $\dist(U_0,V_0)\le\Lambda b<\gamma s$, we have $1\le i_*\le q$.
If $i=i_*<q$, then $B_sG_{i-1}B_s^{-1}$ is $\Lambda^3$-Lipschitz and
\begin{equation}\label{apart}
 \gamma s\le\dist(U_i,V_i)
 \le\Lambda^3\dist(U_{i-1},V_{i-1})<a s .
\end{equation}

\medskip\noindent\emph{The two orbits remain close.}
Suppose that $i_*=q$ and $\Delta>D_0s$. For $0\le i<j<q$,
\[
 \min_{\substack{z\in\{U_i,V_i\}\\z'\in\{U_j,V_j\}}}\dist(z,z')
 \ge\dist(U_i,U_j)-2\gamma s>(D_0/\Lambda-2\gamma)s .
\]
Thus the sets $\mathcal L_i$ are pairwise disjoint if
$D_0/\Lambda>2C_0+2\gamma$. For $\boldsymbol\theta=(\theta_0,\ldots,\theta_{q-1})$
with distribution $\Prob_s^q$ let
\[
 G_i=A_{s,i}h_s(\theta_i)B_s,\qquad
 (x_{i+1},y_{i+1})=(G_ix_i,G_iy_i),
\]
and let $E_i=\{\boldsymbol\theta\in\Omega_s^q:i_*\ge i\}$ for
$0\le i\le q$. Thus, by \eqref{copies},
\[
 \Prob_s(\Gamma_s\cap\{i_*=q\})=\Prob_s^q(\Gamma_s\cap E_q)
 \le\Prob_s^q(E_q\cap\{\dist(x_q,y_q)\le b\}).
\]

As in Section~\ref{conditioning}, take $W_0=x$ and apply $h_s(\theta_i)$
to $U_i$ at time $i$. For the first orbit we have
$\mathcal G=\sigma(x,R_0,\ldots,R_{q-1})$. In particular, $x_0,\ldots,x_q$
and the set $\mathcal J$ of good times are $\mathcal G$-measurable.
For every bounded Borel function $u$ let
\[
 \mathcal T_i u(y')=\1_{\{\dist(B_s y',U_i)<\gamma s\}}
              \E[u(G_i y')\mid\mathcal G].
\]
Suppose that $i\in\mathcal J$ and $\dist(B_s y',U_i)<\gamma s$.
Write $h_s(\theta_i)=\phi_2\circ h_{s,p}\circ\phi_1$ as in
Section~\ref{charts}, with $p$ chosen for $U_i$. In local coordinates
near $p$,
\[
 \begin{gathered}
 u_i=\phi_1(U_i),\qquad z_i=J_iu_i+\xi_i,\\
 w=\phi_1(B_s y')-u_i,\qquad G_i y'=A_{s,i}\phi_2(z_i+J_iw).
 \end{gathered}
\]
The maps $\phi_1,\phi_2$ and the points $u_i,z_i$ are
$\mathcal G$-measurable. As in the proof of Lemma~\ref{density},
\[
 |z_i-Ju_i|\le |z_i-u_i|+|(I-J)u_i|
 <(1/2+1/8)\delta_s s<\delta_s s
\]
for every $J$ in the support of $\nu$. With $\xi=z_i-Ju_i$ in
\eqref{affine}, the image of $u_i+w\in D_p$ is $z_i+Jw\in 2D_p$.
By \eqref{factor},
\[
 \mathcal T_i u(y')=\int u\big(A_{s,i}\phi_2(z_i+Jw)\big)\dd\nu(J).
\]
In particular, $\mathcal T_i u(y')$ is a measurable function of
$x,R_0,\ldots,R_{q-1}$ and $y'$. Let
\[
 \widetilde u(w')=
 \begin{cases}
 u(A_{s,i}\phi_2(z_i+w'))&\text{if }z_i+w'\in 2D_p,\\
 0&\text{otherwise}.
 \end{cases}
\]
Since $w'\mapsto A_{s,i}\phi_2(z_i+w')$ preserves volume,
$\|\widetilde u\|_2\le\|u\|_2$. The change of variables
$y'\mapsto w$ also preserves volume. Thus, by Lemma~\ref{contraction},
\[
 \|\mathcal T_i u\|_2\le\|(\E U_J)\widetilde u\|_2
 \le(1-c\delta_s^2)\|u\|_2 .
\]
If $i\notin\mathcal J$, then $G_i$ is $\mathcal G$-measurable
and preserves $\mu$, so that $\|\mathcal T_i\|\le1$.

For $0\le i\le q$ let
\[
 \mathcal H_i=\sigma\big(\mathcal G,(\1_{A_j}J_j)_{0\le j<i}\big),
 \qquad A_j=\{j\in\mathcal J\}\in\mathcal G .
\]
For every $0\le i<q$ and every Borel set $E$ of matrices,
\[
 \Prob\{J_i\in E\mid\mathcal H_i\}
 =\1_{A_i}\nu(E)+\1_{A_i^c}\1_E(J_i).
\]
Indeed, $R_i$ determines $\theta_i$ and hence $J_i$ and $G_i$
on $A_i^c$. Moreover,
\[
 A_i=\bigsqcup_{\mathcal J_0\ni i}\{\mathcal J=\mathcal J_0\}.
\]
Fix $\mathcal J_0$ containing $i$. Restricted to
$\{\mathcal J=\mathcal J_0\}$, the $\sigma$-algebra $\mathcal H_i$
is generated by $\mathcal G$ and the matrices
$J_j$, $j\in\mathcal J_0\cap[0,i)$. By \eqref{factor}, the conditional
distribution of $(J_j)_{j\in\mathcal J_0}$ given $\mathcal G$ is
$\prod_{j\in\mathcal J_0}\nu$ on this set. In particular,
\[
 \Prob\{J_i\in E\mid\mathcal H_i\}
 =\Prob\{J_i\in E\mid\mathcal G\}=\nu(E)
 \quad\text{on }\{\mathcal J=\mathcal J_0\}.
\]

Let $\widetilde y_i=y_i$ on $E_i$ and $\widetilde y_i=y$ on $E_i^c$.
Then $E_0=\Omega_s^q$ and $\widetilde y_0=y$.
Suppose that $E_i\in\mathcal H_i$ and $\widetilde y_i$ is
$\mathcal H_i$-measurable, with $i<q$. Then
\[
 E_{i+1}=E_i\cap\{\dist(U_i,B_s\widetilde y_i)<\gamma s\}\in\mathcal H_i .
\]
For $\boldsymbol\theta\in E_{i+1}\cap A_i$ let
$w_i=\phi_1(B_s\widetilde y_i)-u_i$. We have
\[
 \widetilde y_{i+1}(\boldsymbol\theta)=
 \begin{cases}
 A_{s,i}\phi_2(z_i+J_iw_i)&\text{if }\boldsymbol\theta\in E_{i+1}\cap A_i,\\
 G_i\widetilde y_i&\text{if }\boldsymbol\theta\in E_{i+1}\setminus A_i,\\
 y&\text{if }\boldsymbol\theta\in E_{i+1}^c .
 \end{cases}
\]
Since $\1_{A_i}J_i$ is $\mathcal H_{i+1}$-measurable and $R_i$
determines $G_i$ on $A_i^c$, $\widetilde y_{i+1}$ is
$\mathcal H_{i+1}$-measurable.

Define
\[
 f_q=\1_{\overline B(x_q,b)},\qquad
 f_i=\mathcal T_i f_{i+1}\quad\text{for }i=q-1,\ldots,0 .
\]
Then $0\le f_i\le1$ and $f_i(y')$ is a measurable function of
$x,R_0,\ldots,R_{q-1}$ and $y'$. It follows from~\cite[Theorem~5.4]{K} that, on $E_{i+1}$,
\begin{align*}
 \E\big(f_{i+1}(y_{i+1})\mid\mathcal H_i\big)
 &=\begin{cases}
 \displaystyle\int f_{i+1}\big(A_{s,i}\phi_2(z_i+Jw_i)\big)\dd\nu(J)
      &\text{if }i\in\mathcal J,\\
 f_{i+1}(G_i\widetilde y_i)&\text{otherwise}
 \end{cases}\\
 &=(\mathcal T_i f_{i+1})(y_i).
\end{align*}
Since $(\mathcal T_i f_{i+1})(y_i)=0$ on $E_i\setminus E_{i+1}$,
\[
 \E\big(\1_{E_{i+1}}f_{i+1}(y_{i+1})\mid\mathcal H_i\big)
 =\1_{E_i}(\mathcal T_i f_{i+1})(y_i)=\1_{E_i}f_i(y_i).
\]
By induction, using $\mathcal H_i\subseteq\mathcal H_{i+1}$,
\[
 \E\big(\1_{E_q}f_q(y_q)\mid\mathcal H_i\big)
 =\1_{E_i}f_i(y_i)\quad\text{for }i=q-1,\ldots,0.
\]
For $i=0$ we have $\mathcal H_0=\mathcal G$ and $y_0=y$.
Let $\ell=\#\mathcal J$. By the Cauchy--Schwarz inequality,
\begin{align*}
 b^{-d}\int_{\overline B(x,b)}
 \E\big(\1_{E_q}f_q(y_q)\mid\mathcal G\big)\dd\mu(y)
 &=b^{-d}\langle\1_{\overline B(x,b)},f_0\rangle\\
 &\le b^{-d}\|\1_{\overline B(x,b)}\|_2\,
        \|\mathcal T_0\cdots\mathcal T_{q-1}\|\,\|f_q\|_2\\
 &\le C(1-c\delta_s^2)^\ell .
\end{align*}
For every $x$, by \eqref{count} with $z=1-c\delta_s^2$,
$\int z^\ell\dd\Prob_s^q\le(1-cp_0\delta_s^2)^q$. Since $\delta_s\ge cm^{-2}$ and
$q\ge m^7-2$, it follows that
\begin{equation}\label{closepart}
 \E\int\1_{\Gamma_s\cap\{i_*=q\}}\dd\nu_b(x,y)
 \le C(1-cp_0\delta_s^2)^q\le Ce^{-c'm^3}.
\end{equation}

\medskip\noindent\emph{The two orbits separate.}
Fix $1\le i<q$. If $i_*=i$ and $\Delta>D_0s$, then by \eqref{apart},
for every $0\le j<q$ with $j\ne i$,
\[
 \min\{\dist(U_i,U_j),\dist(V_i,V_j)\}>D_0s/\Lambda,\qquad
 \dist(U_i,V_i)\le as .
\]
If $D_0/\Lambda>2C_0+a$, then
$\mathcal L_i\cap\bigcup_{j\ne i}\mathcal L_j=\varnothing$.
Take $(\theta,\theta')$ with distribution $\Prob_s\times\Prob_s$
and let
\[
 G_j=\begin{cases}
 A_{s,i}h_s(\theta')B_s &\text{if }j=i,\\
 A_{s,j}h_s(\theta)B_s &\text{if }j\ne i .
 \end{cases}
\]
The points $U_j,V_j$ for $j\le i$ and the map
$S_i=G_{q-1}\cdots G_{i+1}A_{s,i}$ do not depend on $\theta'$.
Thus $\theta$ determines whether $i_*=i$ and, by \eqref{onecopy},
\[
 \Prob_s(\Gamma_s\cap\{i_*=i\})=
 \int_{\{i_*=i\}}\Prob_s\{\theta'\in\Omega_s:(\theta,\theta')\in\Gamma_s\}
                       \dd\Prob_s(\theta).
\]
Fix $\theta$ with $i_*=i$ and write
\[
 z=h_s(\theta')U_i,\quad z'=h_s(\theta')V_i,\qquad
 x_q=S_i z,\quad y_q=S_i z'.
\]
By \eqref{apart} and Lemma~\ref{density}(2), the density of $(z,z')$
with respect to $\mu\times\mu$ is bounded above by
\[
 C_\gamma(\delta_s s)^{-2d}\1_{B(U_i,C\delta_s s)}(z).
\]
Let $\bar h_s$ be the perturbation obtained by replacing
$\delta_s$ by $A_0\delta_s$ in Section~\ref{charts}, with $A_0$
as in Section~\ref{scales}. Denote the corresponding probability
space by $(\bar\Omega_s,\bar{\Prob}_s)$ and let
\[
 \bar Q_s(x,E)=\bar{\Prob}_s\{\theta\in\bar\Omega_s:\bar h_s(\theta)x\in E\}.
\]
By Lemma~\ref{density}(1), the density of $\bar Q_s(U_i,\cdot)$
is at least $c(A_0\delta_s s)^{-d}$ on $B(U_i,C\delta_s s)$.
Consequently, the distribution of $(z,z')$ is bounded above by
\[
 C(\delta_s s)^{-d}\bar Q_s(U_i,dz)\dd\mu(z').
\]

Taking $x_{i+1}=A_{s,i}z$ and $y_{i+1}=A_{s,i}z'$, we have
$\mathbf x=\mathbf x(z)$ and $\Delta=\Delta(z,z')$.
Since $S_i$ preserves $\mu$,
\begin{align*}
 &\int_{\{\Delta(z,z')>D_0s\}}\1_{\mathcal A_s}(\mathbf x(z))
        \1_{\{\dist(S_i z,S_i z')\le b\}}\dd\mu(z')\\
 &\qquad\le\1_{\mathcal A_s}(\mathbf x(z))\mu(\overline B(S_i z,b))
 \le Cb^d\1_{\mathcal A_s}(\mathbf x(z)).
\end{align*}
Thus, for every $\theta$ with $i_*=i$,
\[
 \Prob_s\{\theta'\in\Omega_s:(\theta,\theta')\in\Gamma_s\}
 \le C\left(\frac b{\delta_s s}\right)^d
 \int\1_{\mathcal A_s}(\mathbf x(z))\bar Q_s(U_i,dz).
\]
Denote by $\rho_{s,i}$ the distribution of
$\mathbf x(\bar h_s(\bar\theta)U_i)$ on $M^q$ for the product measure
$\mu\times\widetilde{\Prob}_v\times\Prob_v^q\times\bar{\Prob}_s$
on $(x,\omega,\boldsymbol\zeta,\bar\theta)$.
For each fixed $(x,\omega,\boldsymbol\zeta)$, $U_i$ and
$\mathbf x(z)$ do not depend on $y$. Moreover,
\[
 b^{-d}\int_{\overline B(x,b)}\1_{\{i_*=i\}}\dd\mu(y)
 \le b^{-d}\mu(\overline B(x,b))\le C.
\]
By Fubini's theorem and the definition of $\bar Q_s$,
\begin{align*}
 &\E\int\1_{\Gamma_s\cap\{i_*=i\}}\dd\nu_b(x,y)\\
 &\quad\le C\left(\frac b{\delta_s s}\right)^d
 \int\1_{\mathcal A_s}(\mathbf x(z))\bar Q_s(U_i,dz)
      \dd\mu(x)\dd\widetilde{\Prob}_v(\omega)\dd\Prob_v^q(\boldsymbol\zeta)\\
 &\quad= C\left(\frac b{\delta_s s}\right)^d\rho_{s,i}(\mathcal A_s).
\end{align*}

Suppose that $s<s_0$. By \eqref{coincidence},
$\mathcal A_s\subset\{\tau_{s^+}\le q-1\}$, since $D_0<D$.
Let $Y=(Y_0,\ldots,Y_{q-1})$ be the chain in \eqref{stopped} with
initial scale $v$ and $u=s^+$. If $i=q-1$, then
$\mathbf x(z)=(x_0,\ldots,x_{q-1})$ for every $z\in M$, and
$\rho_{s,q-1}$ is the distribution of $\mathbf x$ for the product
measure $\mu\times\widetilde{\Prob}_v\times\Prob_v^q$.
If~$i<q-1$, we replace $h_s$ by
$\bar h_s$ in the transition from $Y_i$ to $Y_{i+1}$, that is,
\[
 Y_i\longmapsto (H_{v,s}\circ\bar h_s)(h_{s^+}B_{s^+}Y_i).
\]
The kernel associated with $H_{v,s}\circ\bar h_s$ is bistochastic,
since both maps preserve $\mu$. In either case, \eqref{stopped}
with $N=q-1$ and Lemma~\ref{short} imply that
\[
 \rho_{s,i}(\mathcal A_s)
 \le\rho_{s,i}\{\tau_{s^+}\le q-1\}
 =\Prob\{\tau_{s^+}(Y)\le q-1\}\le L(s^+)^d c_{s^+}.
\]
For $K=K_{+,k}$ only scales $s\ge R$ occur. Hence $c_s\le C_*$
in both cases. By \eqref{gap} and $\delta_s^{-d}\le Cm^{2d}$,
\begin{equation}\label{separatepart}
 \E\int\1_{\Gamma_s\cap\{i_*=i\}}\dd\nu_b(x,y)
 \le C\left(\frac b{\delta_s s}\right)^d L(s^+)^d c_{s^+}
 \le L b^d c_s\le L b^d C_* .
\end{equation}
For $s=s_0$ the bound is $Cb^d$, as $\rho_{s_0,i}(\mathcal A_{s_0})=1$
and $\delta_{s_0}=\epsilon/4$. There are at most $5m+1$ choices of
$s$ and at most $q$ choices of $i$. By \eqref{closepart} and
\eqref{separatepart},
\[
 \mathcal P\le Lb^d C_*+2(5m+1)\big(Ce^{-c'm^3}+qLb^d C_*\big).
\]
Since $q\le4m^7$ and $\lim_{m\to\infty}b^{-d}e^{-c'm^3}=0$,
we obtain \eqref{pair} with a larger constant $C$ in the definition of $L$.
\end{proof}

\subsection{The Abel averages}
For $N\ge1$ consider $(\omega,X_0,\boldsymbol\zeta)$ with distribution
$\widetilde{\Prob}_v\times\mu\times\Prob_v^N$ and
define $X=(X_0,\ldots,X_N)$ by $X_{i+1}=h_v(\zeta_i)B_v X_i$ for $0\le i<N$.
For each fixed $\omega$, $X$ is a Markov chain with transition operator $P=P_\omega$.

By Lemma~\ref{short}, $\Prob\{\tau_v(X)\le N\}\le Lv^d(R/r)^d$
for every $N\le10m^8$. However, for $\lambda=1-r^3$ the total weight
of the terms with $k\le10m^8$ in the Abel average is
\[
 (1-\lambda)\sum_{k=0}^{10m^8}\lambda^k
 =1-\lambda^{10m^8+1}\le(10m^8+1)r^3,
\]
which converges to zero as $m\to\infty$, since $r=s_0 2^{-m}$.
We are going to estimate $\Prob\{\tau_v\le N\}$ for $N>10m^8$
with the aid of Proposition~\ref{hs}.

Let $J'_v$ be the integral operator on $L^2(\mu)$ with kernel
$j_v(x,y)=\1_{\{\dist(x,y)\le Dv\}}$.
We need the following particular case of the Schur test
\cite[Lemma~0.36]{T}. Let $j:M\times M\to[0,\infty)$ be a symmetric
measurable function. If $m_j=\sup_{x\in M}\int j(x,y)\dd\mu(y)<\infty$,
then the integral operator $J$ with kernel $j$ is bounded on $L^2(\mu)$ and
\begin{equation}\label{schur}
 \|J\|\le m_j .
\end{equation}
Indeed, by the Cauchy--Schwarz inequality and the symmetry of $j$,
\begin{align*}
 |\langle u_1,Ju_2\rangle|
 &\le\left(\int |u_1(x)|^2 j(x,y)\dd\mu(x)\dd\mu(y)\right)^{1/2}
     \left(\int |u_2(y)|^2 j(x,y)\dd\mu(x)\dd\mu(y)\right)^{1/2}\\
 &\le m_j\|u_1\|_2\|u_2\|_2
\end{align*}
for every $u_1,u_2\in L^2(\mu)$.

Since $j_v$ is bounded,
$J'_v$ is Hilbert--Schmidt and, by \eqref{schur},
\[
 \|J'_v\|\le\sup_{x\in M}\mu(\overline B(x,Dv))\le Cv^d .
\]

Let $A,B$ be Hilbert--Schmidt operators with kernels $a,b$,
respectively. The product $AB$ is of trace class
\cite[Lemma~6.14]{T}. By \cite[Lemma~6.15]{T} and \eqref{hsinner},
\begin{align*}
 \tr(AB)&=\sum_i\langle e_i,ABe_i\rangle
 =\sum_i\langle A^*e_i,Be_i\rangle\\
 &=\langle A^*,B\rangle_{\HS}
 =\int a(x,y)b(y,x)\dd\mu(x)\dd\mu(y).
\end{align*}
Fix $\omega$ and let $p_k$ be the density of $P^k$, $k\ge1$.
Since $X_0$ has distribution $\mu$ and $j_v(x,y)=j_v(y,x)$,
\[
 \Prob\{\dist(X_0,X_k)\le Dv\mid\omega\}
 =\int p_k(x,y)j_v(x,y)\dd\mu(x)\dd\mu(y)=\tr(P^kJ'_v).
\]
For $k\ge2T$ we have $\|P^{k-2T}\|\le1$ by Section~\ref{comparison}.
By \cite[Corollary~6.13]{T} with $p=2$,
\[
 \|P^{k-2T}P^T J'_v\|_{\HS}
 \le\|P^{k-2T}\|\|P^T\|_{\HS}\|J'_v\|
 \le\|P^T\|_{\HS}\|J'_v\| .
\]
By the Cauchy--Schwarz inequality and \eqref{hsbound},
\begin{align*}
 \Prob\{\dist(X_0,X_k)\le Dv\}
 &=\E\tr(P^T P^{k-2T}P^T J'_v)\\
 &\le\E\big[\|P^T\|_{\HS}\|P^{k-2T}P^T J'_v\|_{\HS}\big]\\
 &\le \|J'_v\|\E\|P^T\|_{\HS}^2\le L v^d(R/r)^d .
\end{align*}
For $1\le k<2T$ we use \eqref{shortbound} with $s=v$ to get
\[
 \Prob\{\dist(X_0,X_k)\le Dv\}\le\Prob\{\tau_v\le k\}
 \le Lv^d(R/r)^d .
\]
Since $\mu P=\mu$ for every $\omega$, for $0\le i<j$ we have
\[
 \Prob\{\dist(X_i,X_j)\le Dv\mid\omega\}
 =\int P^{j-i}(x,\overline B(x,Dv))\dd\mu(x)
 =\Prob\{\dist(X_0,X_{j-i})\le Dv\mid\omega\}.
\]
Integrating with respect to $\widetilde{\Prob}_v$ and summing
over $0\le i<j\le N$, we find
\begin{equation}\label{long}
 \Prob\{\tau_v\le N\}\le L N^2 v^d(R/r)^d\quad\text{for every }N\ge1.
\end{equation}

Recall that the function $\varphi$ in \eqref{obstacle} is continuous and satisfies
$\int\varphi\dd\mu=0$ and $\|\varphi\|_\infty=1$.
In the proof of Lemma~\ref{positive} we use \eqref{long} to compare
the Abel averages of
\[
 \int_{\Omega}\langle U_g^k\varphi,\varphi\rangle\dd\Prob
 \quad\text{and}\quad
 \int_{\widetilde\Omega_v}\langle P_\omega^k\varphi,\varphi\rangle
 \dd\widetilde{\Prob}_v(\omega).
\]
For each $\omega\in\widetilde\Omega_v$ let
\begin{equation}\label{abel}
 \lambda=1-r^3,\qquad
 w=w(\omega,\cdot)=(1-\lambda)\sum_{k=0}^{\infty}\lambda^k P_\omega^k\varphi .
\end{equation}
As $|P^k\varphi|\le1$, the series converges uniformly in $(\omega,x)$.
Thus $w$ is measurable, $|w|\le1$, $\int w\dd\mu=0$ and
$w-Pw=(1-\lambda)(\varphi-Pw)$. Consequently,
\begin{equation}\label{error}
 \int |w(x)-w(y)|^2 P(x,dy)\dd\mu(x)
 =2\langle w,w-Pw\rangle\le4r^3 .
\end{equation}
Since $\mu(dx)P(x,dy)=\mu(dy)P^*(y,dx)$, \eqref{error} holds
also for $P^*$.

\begin{lemma}\label{positive}
If \eqref{obstacle} holds, then $\E\langle w,\varphi\rangle\ge a_0/2$
for every sufficiently large $m$.
\end{lemma}

\begin{proof}
For $g$ as in \eqref{maps} let
$w_g=(1-\lambda)\sum_{k\ge0}\lambda^k U_g^k\varphi$.
Then $\Pi_g w_g=\Pi_g\varphi$, as $\Pi_g U_g=\Pi_g$. Since
$(1-\lambda)\varphi=w_g-\lambda U_gw_g$ and $U_g$ is an isometry,
\[
 \langle w_g,\varphi\rangle
 =\|w_g\|_2^2+\frac{\lambda}{2(1-\lambda)}\|w_g-U_gw_g\|_2^2
 \ge\|\Pi_g\varphi\|_2^2 .
\]
Let $Y_i=g^i X_0$. By Section~\ref{comparison}, the orbit $Y$
stopped at $\tau_v(Y)$ and the chain $X$ stopped at $\tau_v(X)$
have the same conditional distribution given $\omega$. In particular,
\[
 \E\big(\1_{\{\tau_v(Y)>k\}}\varphi(Y_0)\varphi(Y_k)\mid\omega\big)
 =\E\big(\1_{\{\tau_v(X)>k\}}\varphi(X_0)\varphi(X_k)\mid\omega\big).
\]
Integrating with respect to $\widetilde{\Prob}_v$ and using
$|\varphi|\le1$ and \eqref{long}, we obtain
\[
 |\E\langle U_g^k\varphi,\varphi\rangle-\E\langle P^k\varphi,\varphi\rangle|
 \le2\Prob\{\tau_v(X)\le k\}\le L k^2v^d(R/r)^d .
\]
Summing over $k\ge0$ with weights $(1-\lambda)\lambda^k$ and
using \eqref{obstacle}, we conclude that
\begin{align*}
 \E\langle w,\varphi\rangle
 &\ge a_0-Lv^d(R/r)^d(1-\lambda)\sum_{k=0}^{\infty}k^2\lambda^k\\
 &\ge a_0-L(1-\lambda)^{-2}v^d(R/r)^d
 \ge a_0-Lr^{19d/4-6},
\end{align*}
where $(1-\lambda)\sum_{k=0}^{\infty}k^2\lambda^k
=\lambda(1+\lambda)/(1-\lambda)^2$ and $v^d(R/r)^d=C r^{19d/4}$.
As $\log L=\mathcal O(\log^2(m+2))$ and $r=s_0 2^{-m}$,
$Lr^{19d/4-6}\to0$ for $d\ge2$. Thus
$\E\langle w,\varphi\rangle\ge a_0/2$ for all large $m$.
\end{proof}

\subsection{An extension of the path}\label{extended}
For $\omega\in\widetilde\Omega_v$, $\tau=\pm1$ and $x\in M$, consider the
chain $X=(X_0,\ldots,X_k)$ with transition probabilities $P_\tau$ and $X_0=x$.
Let $G=F^\tau$, $h=n+6$ and
\begin{equation}\label{extension}
 \widehat X=(X_0,\ldots,X_k,\quad GX_k,\ldots,G^hX_k).
\end{equation}
In Sections~\ref{surface} and~\ref{test} we shall integrate functions of $X_k$
over the set of paths for which $\widehat X$ is separated in the sense of \eqref{separated}.
The corresponding kernel is given by
\[
 \widehat K_{\tau,k}(x,E)=\Prob_v^k
 \{\tau_R(\widehat X)>k+h,X_k\in E\}\le K_{\tau,k}(x,E).
\]
For $1\le k\le4T$ we have
\begin{equation}\label{lost}
 \E\int (1-\widehat K_{\tau,k}(x,M))\dd\mu(x)\le LR^d.
\end{equation}
To prove \eqref{lost}, take $X_0$ with distribution $\mu$ and
continue the chain for $h$ more steps with transition $P_\tau$.
By \eqref{coarse}, $\dist(X_{k+i+1},GX_{k+i})\le Cr$ for $0\le i<h$.
Consequently,
\[
 \max_{1\le i\le h}\dist(X_{k+i},G^iX_k)
 \le Cr\sum_{i=0}^{h-1}\Lambda^i\le re^{Cn}<DR/2.
\]
Thus
\begin{align*}
 \E\int(1-\widehat K_{\tau,k}(x,M))\dd\mu(x)
 &=\Prob\{\tau_R(\widehat X)\le k+h\}\\
 &\le\Prob\left\{\min_{0\le i<j\le k+h}\dist(X_i,X_j)\le2DR\right\}.
\end{align*}
For $\tau=1$, \eqref{lost} follows from Lemma~\ref{short} with
$s=R$, $s'=v$ and $D$ replaced by $2D$, since $k+h\le10m^8$ and $c_R=1$.
For $\tau=-1$ we use $\mu(dx)P^*(x,dy)=\mu(dy)P(y,dx)$ and the
invariance of the minimum under reversal of the path.

\section{Contracting directions on surfaces}\label{surface}

In this section we assume that $d=2$.
For $\alpha>0$ and $b\ge1$, the set $\cB_b$ in \eqref{good} is defined in terms of
$\|D_xF^{\pm n}\|$ and the angle between the directions most contracted by $F^n$ and $F^{-n}$.

Since $0\le\widehat K_{\tau,k}\le K_{\tau,k}$,
it follows from \eqref{hsinner} and \eqref{hsbound} that
$\E\|\widehat K_{\tau,k}\|_{\HS}^2\le L$ for $T\le k\le4T$.
If we restrict to paths with $X_k\in\bigcup_{|\ell|\le2}F^\ell\cB_b$,
we may replace $L$ by $Le^{-\beta n}$ for $2T\le k\le4T$.
This holds for suitable choices of $\alpha,\beta>0$ and every fixed
$b\ge1$ (see \eqref{weightedbound}).

\subsection{The exceptional set}
For $x\in M$ let $A_\pm=D_xF^{\pm n}$ and consider orthonormal
bases of $T_xM$ and $T_{F^{\pm n}x}M$. Since $F$ preserves volume,
\[
 \det(A_\pm^*A_\pm)=(\det A_\pm)^2=1 .
\]
The largest eigenvalue of $A_\pm^*A_\pm$ is $\|A_\pm\|^2$. Thus the
singular values of $A_\pm$ are
\[
 \max_{|v|=1}|A_\pm v|=\|A_\pm\|,\qquad
 \min_{|v|=1}|A_\pm v|=\|A_\pm\|^{-1}.
\]
If $\|A_\pm\|>1$, let $E_\pm(x)$ be the direction most contracted
by $A_\pm$, that is,
\[
 E_\pm(x)=\{v\in T_x M:|A_\pm v|=\|A_\pm\|^{-1}|v|\}.
\]

Given $\alpha>0$ and $b\ge1$, let
\begin{equation}\label{good}
 \begin{aligned}
 M_b&=\left\{x\in M:\min_{\tau=\pm1}\|D_xF^{\tau n}\|\ge b e^{\alpha n}\right\},\\
 \cB_b&=M\setminus\{x\in M_b:|\sin\angle(E_+(x),E_-(x))|\ge b e^{-\alpha n/8}\}.
 \end{aligned}
\end{equation}
If $x\in M_b$ then $\|A_\pm\|\ge b e^{\alpha n}>1$ and so both
$E_+(x)$ and $E_-(x)$ are well defined.
We write $\cB=\cB_1$. With $\alpha$ as in Lemma~\ref{angular}, this is
the set mentioned in the introduction.

For $\|A_\pm\|>1$ the eigenspaces of $A_\pm^*A_\pm$ corresponding to
$\|A_\pm\|^{-2}$ and $\|A_\pm\|^2$ are $E_\pm(x)$ and $E_\pm(x)^\perp$,
respectively. Hence the orthogonal projection onto $E_\pm(x)$ is
\begin{equation}\label{projection}
 \pi_\pm(x)=\frac{\|A_\pm\|^2 I-A_\pm^*A_\pm}{\|A_\pm\|^2-\|A_\pm\|^{-2}} .
\end{equation}
Suppose that $\min\{\|A_+\|,\|A_-\|\}>1$ and let
$\vartheta=\angle(E_+(x),E_-(x))$. In an orthonormal basis in which
$E_+(x)$ and $E_-(x)$ are spanned by $(1,0)$ and
$(\cos\vartheta,\sin\vartheta)$, respectively,
\[
 \pi_+=\begin{pmatrix}1&0\\0&0\end{pmatrix},\qquad
 \pi_-=\begin{pmatrix}
 \cos^2\vartheta&\cos\vartheta\sin\vartheta\\
 \cos\vartheta\sin\vartheta&\sin^2\vartheta
 \end{pmatrix}.
\]
In particular,
\begin{equation}\label{angleid}
 (\pi_+-\pi_-)^2=\sin^2\vartheta\,I,\qquad
 \det(\pi_++\pi_-)=1-\tr(\pi_+\pi_-)=\sin^2\vartheta .
\end{equation}

For $G=F^{\pm1}$ and $j\ge1$ we have $\|DG^j\|_\infty\le\Lambda^j$.
By the chain rule and \eqref{coarse},
\[
 \|D^2G^{j+1}\|_\infty
 \le (C/R)\Lambda^{2j}+\Lambda\|D^2G^j\|_\infty .
\]
It follows by induction that
\begin{equation}\label{iterates}
 \|DF^\ell\|_\infty\le e^{Cn},\quad \|D^2F^\ell\|_\infty\le e^{Cn}/R \qquad\text{for }|\ell|\le3n .
\end{equation}

For each $C_2>0$ there exists $m_0=m_0(\alpha,b,C_2)$ such that
for every $m\ge m_0$,
{\postdisplaypenalty=10000
\begin{equation}\label{enlarge}
 x\in\cB_b,\quad \dist(x,y)\le r e^{C_2n}
 \quad\Longrightarrow\quad y\in\cB_{2b}.
\end{equation}}%
Indeed, suppose that $y\notin\cB_{2b}$ and
$\dist(x,y)\le re^{C_2n}$. Choose a smooth orthonormal frame
near $x,y$ and another near $F^{\pm n}x,F^{\pm n}y$. In these
coordinates, by \eqref{iterates},
\[
 \|D_xF^{\pm n}-D_yF^{\pm n}\|
 \le (e^{Cn}/R)\dist(x,y)\le re^{C'n}/R .
\]
By \eqref{limits}, $\|D_xF^{\pm n}\|\ge 2b e^{\alpha n}-re^{C'n}/R
\ge b e^{\alpha n}$, so that $x\in M_b$. Increasing $C'$ if necessary,
we deduce from \eqref{projection} that $\|\pi_\pm(x)-\pi_\pm(y)\|\le re^{C'n}/R$.
Since $\|\pi_+-\pi_-\|=|\sin\angle(E_+,E_-)|$ by \eqref{angleid},
\[
 \|\pi_+(x)-\pi_-(x)\|
 \ge 2b e^{-\alpha n/8}-2re^{C'n}/R\ge b e^{-\alpha n/8}.
\]
Thus $x\notin\cB_b$, which proves \eqref{enlarge}.

\subsection{Orbit segments of length \texorpdfstring{$2h$}{2h}}
Consider the path $\widehat X$ in \eqref{extension} for $k\ge h$.
Here $h=n+6$ and $G=F^\tau$, where $\tau=\pm1$.
In the proof of Proposition~\ref{weighted} we compare
$\widehat X_{k-h+i}$ with $G^i X_{k-h}$ for $0\le i\le 2h$ and, in
particular, $X_k$ with $G^h X_{k-h}$.

For $b\ge1$ let
\[
 \cD_b=\bigcup_{|\ell|\le2}F^\ell\cB_b .
\]
By Section~\ref{charts} and \eqref{maps}, $F^j x$ and $D_xF^j$
depend measurably on $(\omega_t)_{t\ge R}$ and $x$ for all $j\in\mathbb Z$.
For $x\in M_b$ we may use \eqref{projection} and \eqref{angleid} to express
$\sin^2\angle(E_+(x),E_-(x))$ in terms of $D_xF^{\pm n}$.
It follows from \eqref{good} that $\1_{\cB_b}(x)$ and
$\1_{\cD_b}(x)=\max_{|\ell|\le2}\1_{\cB_b}(F^{-\ell}x)$
are also measurable.

Now fix $B_R$ and write
\[
 \theta=\omega_R=(\theta_p)_{p\in\mathcal C_R},\qquad
 G=G_\theta=(h_R(\theta)B_R)^\tau,\qquad
 \cD_b=\cD_b(\theta).
\]
By \eqref{centers} and \eqref{indices}, $G_\theta x$ and $D_xG_\theta$
depend only on $x$ and $\theta|_{\mathcal I_R^\tau(x)}$.
For each fixed $y\in M$, let
\[
 \mathcal E_b(y)=\left\{\theta\in\Omega_R:
 \min_{0\le i<j\le2h}\dist(G_\theta^iy,G_\theta^jy)>DR/2,
 \ G_\theta^hy\in\cD_b(\theta)\right\}.
\]

\begin{lemma}\label{angular}
There exist $\alpha,\beta>0$ and for each $b\ge1$ there exist
$C_b>0$ and $m_b\ge1$ such that
\[
 \sup_{y\in M}\Prob_R(\mathcal E_b(y))\le C_b e^{-\beta n}
\]
for $\tau=\pm1$, every $m\ge m_b$ and every choice of $B_R$.
\end{lemma}

\begin{proof}
Since $G=F^\tau$ and $\tau=\pm1$,
\[
 \{G^hy\in\cD_b\}=\bigcup_{|j-h|\le2}\{G^jy\in\cB_b\}.
\]
Fix $B_R$ and $j$ with $|j-h|\le2$, so that $0\le j-n<j+n\le2h$.
By \eqref{indices}, $G^{i+1}y$ and $D_{G^iy}G$ depend only on
$G^iy$ and $\theta|_{\mathcal I_R^\tau(G^iy)}$ for $0\le i<2h$.
In particular, these coordinates determine the derivatives
\[
 D_{G^jy}F^{\tau n}=D_{G^jy}G^n,\qquad
 D_{G^jy}F^{-\tau n}=(D_{G^{j-n}y}G^n)^{-1}.
\]

If $\dist(G^iy,G^ky)>DR/2$ for every $0\le i<k\le2h$, the sets
$\mathcal I_R^\tau(G^iy)$, $0\le i<2h$, are pairwise disjoint.
Consider
$\boldsymbol\theta=(\theta_0,\ldots,\theta_{2h-1})\in\Omega_R^{2h}$
with measure $\Prob=\Prob_R^{2h}$ and let
\[
 G_i=G_{\theta_i},\qquad
 y_0=y,\quad y_{i+1}=G_iy_i,\qquad D_i=D_{y_i}G_i .
\]
Write
\[
 D^+=D_{j+n-1}\cdots D_j,\qquad
 D^-=(D_{j-1}\cdots D_{j-n})^{-1}.
\]
Since \eqref{good} is symmetric in $F^n$ and $F^{-n}$, we may
use $D^+,D^-$ for either sign of $\tau$. Let
\[
 \mathcal N=\left\{\boldsymbol\theta\in\Omega_R^{2h}:
       \min\{\|D^+\|,\|D^-\|\}<b e^{\alpha n}\right\}.
\]
For $\boldsymbol\theta\notin\mathcal N$, let $\vartheta$ be the
angle between the most contracted directions of $D^+$ and $D^-$.
Define
\[
 \mathcal V=\{\boldsymbol\theta\in\Omega_R^{2h}\setminus\mathcal N:
                      |\sin\vartheta|<b e^{-\alpha n/8}\}.
\]
By \eqref{copies},
\begin{align*}
 &\Prob_R\left\{\min_{0\le i<k\le2h}\dist(G^iy,G^ky)>DR/2,
                    \ G^jy\in\cB_b\right\}\\
 &\qquad=\Prob_R^{2h}\left((\mathcal N\cup\mathcal V)\cap
       \left\{\min_{0\le i<k\le2h}\dist(y_i,y_k)>DR/2\right\}\right)
 \le\Prob(\mathcal N)+\Prob(\mathcal V).
\end{align*}

As in Section~\ref{conditioning}, take $W_0=y$ and apply
$h_R(\theta_i)^\tau$ to $B_R y_i$ if $\tau=1$ and to $y_i$ if
$\tau=-1$. Let $\mathcal G=\sigma(y,R_0,\ldots,R_{2h-1})$.
Denote by $V_1,\ldots,V_\ell$ the domains of the charts of
Section~\ref{charts}. For $x\in V_k\setminus\bigcup_{a<k}V_a$ we
apply Gram--Schmidt to the basis $\partial_1,\partial_2$ of $T_xM$
in the coordinates of $V_k$. In this way we obtain an orthonormal
basis depending measurably on $x$.

Fix $\mathcal J_0\subseteq\{0,\ldots,2h-1\}$ and suppose that
$\mathcal J=\mathcal J_0$.
For $i\notin\mathcal J_0$, $R_i$ determines $\theta_i$ and
$y,R_0,\ldots,R_{i-1}$ determine $y_i$. Thus $D_i=D_{y_i}G_{\theta_i}$
is $\mathcal G$-measurable.

For $i\in\mathcal J_0$ write $h_R(\theta_i)=\phi_2\circ h_{R,p}\circ\phi_1$
as in Section~\ref{charts} and let
\[
 (\Phi_i,\Psi_i)=
 \begin{cases}
 (\phi_1 B_R,\phi_2)&\text{if }\tau=1,\\
 (\phi_2^{-1},B_R^{-1}\phi_1^{-1})&\text{if }\tau=-1 .
 \end{cases}
\]
Then $G_i=\Psi_i\circ h_{R,p}^\tau\circ\Phi_i$. In the coordinates
at $p$, $u_i=\Phi_i(y_i)$ and $z_i=h_{R,p}^\tau u_i$. Consequently,
\[
 D_i=L_i J_i^\tau M_i,\qquad L_i=D_{z_i}\Psi_i,\quad M_i=D_{y_i}\Phi_i .
\]
The matrices $L_i,M_i$ are $\mathcal G$-measurable, since
$\phi_1,\phi_2,y_i,z_i$ and $y_{i+1}$ are $\mathcal G$-measurable.
Moreover, $B_R^{\pm1},\phi_1^{\pm1},\phi_2^{\pm1}$ and the changes
of coordinates preserve volume and have uniformly bounded derivatives.
Hence
\[
 |\det L_i|=|\det M_i|=1,\qquad
 \|L_i^{\pm1}\|+\|M_i^{\pm1}\|\le C .
\]
By \eqref{factor} with $\delta=\delta_R$, the conditional distribution
of $(J_i)_{i\in\mathcal J_0}$ given $\mathcal G$ is
$\prod_{i\in\mathcal J_0}\nu$ on $\{\mathcal J=\mathcal J_0\}$.

\medskip\noindent\emph{The norms of the two products.}
We adapt an argument of Goldsheid \cite{G} for products of
independent matrices to the conditional distribution given $\mathcal G$.
Let
\[
 \ell_+=\#(\mathcal J\cap[j,j+n)),\qquad
 \ell_-=\#(\mathcal J\cap[j-n,j)).
\]
Recall that $V_{D_1D_2}=V_{D_2}V_{D_1}$. For $u,v\in L^2(\mathbb S^1,\sigma)$,
we apply Fubini's theorem to $\langle V_{D^\pm}u,v\rangle$ with
respect to $\prod_{i\in\mathcal J_0}\nu$ on each set
$\{\mathcal J=\mathcal J_0\}$. It follows that
\begin{align*}
 \E(V_{D^+}\mid\mathcal G)
 &=\E(V_{D_j}\mid\mathcal G)\cdots
   \E(V_{D_{j+n-1}}\mid\mathcal G),\\
 \E(V_{D^-}\mid\mathcal G)
 &=\E(V_{D_{j-1}^{-1}}\mid\mathcal G)\cdots
   \E(V_{D_{j-n}^{-1}}\mid\mathcal G).
\end{align*}
For $i\in\mathcal J$ we have $V_{D_i}=V_{M_i}V_{J_i^\tau}V_{L_i}$
and $V_{D_i^{-1}}=V_{D_i}^*$. The operators $V_{M_i}$,
$V_{L_i}$ and their inverses are isometries. Since $\delta_R\ge\epsilon$,
\eqref{factor} and Lemma~\ref{contraction} imply that
\[
 \|\E(V_{D_i^{-1}}\mid\mathcal G)\|
 =\|\E(V_{D_i}\mid\mathcal G)\|
 =\Big\|\int V_{J^\tau}\dd\nu(J)\Big\|
 \le 1-c\epsilon^2=\rho_*<1 .
\]
For $i\notin\mathcal J$ the factors are isometries. Since $d=2$,
\[
 \E(\|D^\pm\|^{-1}\mid\mathcal G)
 \le \E\left(\int_{\mathbb S^1}|D^\pm e|^{-1}\dd\sigma(e)
            \,\middle|\,\mathcal G\right)
 =\E(\langle V_{D^\pm}1,1\rangle\mid\mathcal G)\le\rho_*^{\ell_\pm}.
\]
By \eqref{count} with $z=\rho_*$ in the intervals $[j,j+n)$ and
$[j-n,j)$,
\[
 \E\|D^\pm\|^{-1}\le \E\rho_*^{\ell_\pm}
 \le (1-p_0(1-\rho_*))^n .
\]
Choose $\alpha>0$ small enough so that $1-p_0(1-\rho_*)\le e^{-2\alpha}$.
By Markov's inequality,
\begin{equation}\label{smallnorm}
 \Prob\{\|D^\pm\|<b e^{\alpha n}\}
 \le b e^{\alpha n}\E\|D^\pm\|^{-1}\le b e^{-\alpha n}.
\end{equation}

\medskip\noindent\emph{The angle between the two directions.}
Fix $0<\gamma<1$ such that $2\gamma\log\Lambda<\alpha/16$ and let
\[
 I_j=[j,j+\lfloor\gamma n\rfloor),\qquad
 \mathcal J'=\mathcal J\cap I_j .
\]
By \eqref{count},
\begin{equation}\label{nogood}
 \Prob\{\mathcal J'=\varnothing\}
 =\lim_{z\downarrow0}\E z^{\#\mathcal J'}\le(1-p_0)^{\lfloor\gamma n\rfloor}.
\end{equation}
Fix $\mathcal J_0\subseteq\{0,\ldots,2h-1\}$ with
$\mathcal J_0\cap I_j\ne\varnothing$ and let
\[
 i=\min(\mathcal J_0\cap I_j),\quad J=J_i,\qquad
 \mathcal G_i=\sigma(\mathcal G,J_k:k\in\mathcal J_0\setminus\{i\}).
\]
For $\boldsymbol\theta\in\{\mathcal J=\mathcal J_0\}$ we have
$i=\min\mathcal J'$ and
\[
 D^+=U J^\tau V,\qquad
 U=D_{j+n-1}\cdots D_{i+1}L_i,\quad V=M_iD_{i-1}\cdots D_j .
\]
Then $\|V^{\pm1}\|\le C\Lambda^{i-j}\le C\Lambda^{\gamma n}$.
The set $\{\mathcal J=\mathcal J_0\}$ belongs to $\mathcal G$.
On this set $L_i,M_i$ and all the $D_k$ with $k\ne i$ are
$\mathcal G_i$-measurable. Thus $U,V$ are $\mathcal G_i$-measurable,
as is $D^-$, since $i\ge j$. By~\eqref{factor}, the conditional
distribution of $J$ given $\mathcal G_i$ is $\nu$ on
$\{\mathcal J=\mathcal J_0\}$.

Choose unit vectors $e,u$ such that
\[
 (D^-)^*D^-e=\|D^-\|^{-2}e,\qquad U^*Uu=\|U\|^2u .
\]
Let $\pi_e,\pi_u$ be the orthogonal projections onto the corresponding
eigenspaces. For a $2\times2$ matrix $A$ with $|\det A|=1$ and
$\|A\|>1$, denote by $\pi(A)$ the projection in \eqref{projection}
with $A_\pm=A$. Then
\[
 \pi_e=
 \begin{cases}
 I&\text{if }\|D^-\|=1,\\
 \pi(D^-)&\text{if }\|D^-\|>1,
 \end{cases}
 \qquad
 \pi_u=
 \begin{cases}
 I&\text{if }\|U\|=1,\\
 I-\pi(U)&\text{if }\|U\|>1 .
 \end{cases}
\]
Let $e_1,e_2$ be the canonical basis of $\R^2$. For
$\pi\in\{\pi_e,\pi_u\}$ let
\[
 a(\pi)=\min\{k\in\{1,2\}:\pi e_k\ne0\},\qquad
 v(\pi)=\frac{\pi e_{a(\pi)}}{|\pi e_{a(\pi)}|} .
\]
Then $e=v(\pi_e)$, $u=v(\pi_u)$ and $w=Ve/|Ve|$ are
$\mathcal G_i$-measurable on $\{\mathcal J=\mathcal J_0\}$.

For $\boldsymbol\theta\in\{\mathcal J=\mathcal J_0\}\setminus\mathcal N$,
in an orthonormal basis of right singular vectors of $D^+$ we have
\[
 |D^+e|^2=\|D^+\|^{-2}\cos^2\vartheta+\|D^+\|^2\sin^2\vartheta .
\]
For every $v$, $|Uv|\ge\|U\|\,|\langle v,u\rangle|$. Thus, for
$\boldsymbol\theta\in\mathcal V\cap\{\mathcal J=\mathcal J_0\}$,
\[
 \|U\|\,|\langle J^\tau Ve,u\rangle|
 \le |D^+e|\le\|D^+\|^{-1}+b e^{-\alpha n/8}\|D^+\| .
\]
Dividing by $\|U\|\,|Ve|$ and using $|Ve|\ge C^{-1}\Lambda^{-\gamma n}$
and $\|D^+\|\le C\|U\|\Lambda^{\gamma n}$, we find
\[
 |\langle J^\tau w,u\rangle|
 \le C\Lambda^{2\gamma n}\big(\|D^+\|^{-2}+b e^{-\alpha n/8}\big)
 \le C_b e^{-\alpha n/16}.
\]
Recall that $\nu$ is the distribution of $\exp(B)D_O$, where
$D_O=O\operatorname{diag}(e^t,e^{-t})O^{-1}$, $t=c_0\delta_R$,
and $O,B$ are independent, as in \eqref{affine}. Thus
\[
 Jw=\exp(B)D_Ow,\qquad J^{-1}w=D_O^{-1}\exp(-B)w .
\]
Let $\Prob_B$ be the distribution of $B$ in \eqref{affine} with
$\delta=\delta_R$. The proof of \eqref{expbound} applies also to $-B$, as
$-B/t$ has a smooth density supported in $\{\|Z\|\le1/10\}$.
For each $O\in\mathrm O(2)$ and every Borel set $E\subset\R^2$
we have
\begin{align*}
 \Prob_B\{\exp(B)D_Ow\in E\}&\le Ct^{-2}|D_Ow|^{-2}|E|,\\
 \Prob_B\{\exp(-B)w\in D_O E\}&\le Ct^{-2}|D_O E|=Ct^{-2}|E|.
\end{align*}
We have $c_0\epsilon\le t\le 2c_0\epsilon$ and $|D_Ow|\ge e^{-t}$.
Since $\|J^{\pm1}\|\le C$, we may replace $E$ by $E\cap B(0,C)$.
Integrating with respect to normalized Haar measure on $\mathrm O(2)$,
we get
\[
 \nu\{J:J^\tau w\in E\}\le C|E\cap B(0,C)|.
\]
In particular,
\begin{align*}
 \Prob(\mathcal V\mid\mathcal G_i)
 &\le \nu\{J:|\langle J^\tau w,u\rangle|\le C_b e^{-\alpha n/16}\}\\
 &\le C\int_{B(0,C)}\1_{\{|\langle v,u\rangle|\le C_b e^{-\alpha n/16}\}}\dd v
 \le C'_b e^{-\alpha n/16}
 \qquad\text{on }\{\mathcal J=\mathcal J_0\}.
\end{align*}
Since $\{\mathcal J=\mathcal J_0\}\in\mathcal G_i$,
\[
 \Prob(\mathcal V\cap\{\mathcal J=\mathcal J_0\})
 \le C'_b e^{-\alpha n/16}\Prob\{\mathcal J=\mathcal J_0\}.
\]
We have
\[
 \{\mathcal J'\ne\varnothing\}=
 \bigsqcup_{\mathcal J_0\cap I_j\ne\varnothing}
 \{\mathcal J=\mathcal J_0\}.
\]
Thus, summing over $\mathcal J_0$, we get
\[
 \Prob(\mathcal V\cap\{\mathcal J'\ne\varnothing\})
 \le C'_b e^{-\alpha n/16}\Prob\{\mathcal J'\ne\varnothing\}.
\]
Together with \eqref{smallnorm} and \eqref{nogood}, this implies
\[
 \Prob(\mathcal N)+\Prob(\mathcal V)
 \le 2b e^{-\alpha n}+C'_b e^{-\alpha n/16}
      +(1-p_0)^{\lfloor\gamma n\rfloor}.
\]
Since there are only five terms in the sum over $|j-h|\le2$,
this proves the lemma for every
\mbox{$0<\beta<\min\{\alpha/16,-\gamma\log(1-p_0)\}$}.
\end{proof}

\subsection{Paths with \texorpdfstring{$X_k\in\cD_b$}{X\_k in D\_b}}
Fix $\alpha$ and $\beta$ as in Lemma~\ref{angular}.
For $\omega=(\omega_t)_{t>v}\in\widetilde\Omega_v$, $x\in M$ and
Borel sets $E,U\subset M$ we write
\[
 \widehat K_{\tau,k}^E(x,U)
 =\widehat K_{\tau,k}(x,E\cap U)
 =\Prob_v^k\{\tau_R(\widehat X)>k+h,X_k\in E\cap U\},
\]
where $\widehat X$ is given by \eqref{extension}.
When $E=\cD_b$, both $E$ and $\widehat K_{\tau,k}$ depend on
$\theta=\omega_R$.
For $k>h$ and a given $x$, $X_{k-h}$ may also depend on $\theta$,
whereas Lemma~\ref{angular} applies to each fixed $y$.

\begin{proposition}\label{weighted}
For every $b\ge1$ there exists $C=C(b)>0$ such that
\begin{equation}\label{weightedbound}
 \E\|\widehat K_{\tau,k}^{\cD_b}\|_{\HS}^2
 \le L e^{-\beta n}\qquad\text{for }\tau=\pm1\text{ and }2T\le k\le4T,
\end{equation}
where $L=\exp(C\log^2(m+2))$ and $\E$ is as in Proposition~\ref{hs}.
\end{proposition}
\begin{proof}
Let $q=k-h$. We compare the last $h$ steps and the extension
of the path with the orbit of $y=x_q$ under $G$. Write
$\Prob_v^k=\Prob_v^q\times\Prob_v^h$ and denote by
$\boldsymbol\zeta=(\zeta_0,\ldots,\zeta_{h-1})$ the coordinates
on the second factor. Let $S_0=\mathrm{id}$,
$S_{i+1}=(h_v(\zeta_i)B_v)^\tau S_i$ for $0\le i<h$ and $S=S_h$.
In \eqref{extension} we have
\[
 (x_{q+1},\ldots,x_{k+h})=(S_1y,\ldots,S_hy,\quad GSy,\ldots,G^hSy).
\]
For $x_0=x$ and $x_q=y$ let
\[
 \Gamma=\{(x_1,\ldots,x_{q-1})\in M^{q-1}:
          \tau_R(x_0,\ldots,x_{k+h})>k+h,\ Sy\in\cD_b\}.
\]
Thus $\1_\Gamma$ is a measurable function of $\omega,\boldsymbol\zeta$
and $x_0,\ldots,x_q$. Let
\[
 a(x,y)=\int_{\Gamma}
      \prod_{i=0}^{q-1}p_\tau(x_i,x_{i+1})
      \prod_{i=1}^{q-1}d\mu(x_i).
\]
Changing variables $z=Sy$ and using the invariance of $\mu$
under $S$, we obtain
\[
 \widehat K_{\tau,k}^{\cD_b}(x,dz)
 =\E\big(a(x,S^{-1}z)\mid\omega\big)\dd\mu(z).
\]
By Jensen's inequality and $\int a(x,S^{-1}z)^2\dd\mu(z)
=\int a(x,y)^2\dd\mu(y)$,
\begin{equation}\label{tailjensen}
 \E\|\widehat K_{\tau,k}^{\cD_b}\|_{\HS}^2
 \le \E\int a(x,y)^2\dd\mu(x)\dd\mu(y).
\end{equation}

By \eqref{coarse},
\[
 \max_{0\le i\le2h}\dist(x_{q+i},G^iy)\le Cr\sum_{i=0}^{2h}\Lambda^i
 \le re^{Cn}.
\]
If $\Gamma\ne\varnothing$, it follows from \eqref{separated} and
\eqref{limits} that
\[
 \min_{0\le i<j\le2h}\dist(G^iy,G^jy)\ge DR-2re^{Cn}>DR/2 .
\]
Moreover, $Sy\in\cD_b$, that is,
$F^{-j}Sy\in\cB_b$ for some $|j|\le2$. For this $j$,
\[
 \dist(F^{-j}Sy,F^{-j}G^h y)\le\Lambda^2\dist(Sy,G^h y)\le re^{C'n}.
\]
By \eqref{enlarge}, $F^{-j}G^hy\in\cB_{2b}$, so that
$G^hy\in\cD_{2b}$.

Fix $\boldsymbol\zeta$ and all the coordinates of $\omega$ except
$\theta=\omega_R$. We have just seen that
$\Gamma\ne\varnothing$ implies $\theta\in\mathcal E_{2b}(y)$.
For each $I\subseteq\mathcal C_R$ let
\begin{equation}\label{exact}
 E_I(y)=\left\{\theta\in\mathcal E_{2b}(y):
                \bigcup_{i=0}^{2h-1}\mathcal I_R^\tau(G_\theta^iy)=I\right\}.
\end{equation}
Let $\mathcal F(I)=\sigma(\theta_p:p\in I)$. We claim that
$E_I(y)\in\mathcal F(I)$. Indeed, suppose that $\theta\in E_I(y)$
and $\theta'|_I=\theta|_I$. Since
$\mathcal I_R^\tau(G_\theta^i y)\subseteq I$ for $0\le i<2h$,
we may use \eqref{indices} inductively to obtain
\[
 G_{\theta'}^{i+1}y=G_\theta^{i+1}y,\quad
 D_{G_{\theta'}^iy}G_{\theta'}=D_{G_\theta^iy}G_\theta
 \qquad\text{for }0\le i<2h .
\]
Thus $\theta'\in\mathcal E_{2b}(y)$, as in the proof of
Lemma~\ref{angular}, and the union in \eqref{exact} is still $I$.
Hence $\theta'\in E_I(y)$. This proves the claim, since we may
fix the coordinates outside $I$ at arbitrary values in \eqref{exact}.

Write $g_\theta,P_{\tau,\theta},p_{\tau,\theta}$ to indicate the
dependence on $\theta$. If
$\theta|_{\mathcal I_R^\tau(x)}=\theta'|_{\mathcal I_R^\tau(x)}$,
then by~\eqref{indices}
$g_\theta^\tau x=g_{\theta'}^\tau x$ for every $\omega_v$, so that
$P_{\tau,\theta}(x,\cdot)=P_{\tau,\theta'}(x,\cdot)$. By
\eqref{samekernel},
\[
 p_{\tau,\theta}(x,z)=p_{\tau,\theta'}(x,z)
 \quad\text{for every }z\in M .
\]
As before, $x_0=x$ and $x_q=y$. For each $I\subseteq\mathcal C_R$
write $I^c=\mathcal C_R\setminus I$ and let
\[
 \Gamma_I=\left\{(x_1,\ldots,x_{q-1})\in M^{q-1}:
 \tau_R(x_0,\ldots,x_q)>q,\quad
 \bigcup_{i=0}^{q-1}\mathcal I_R^\tau(x_i)\subseteq I^c\right\}.
\]
Define
\[
 p_I(x,y)=\int_{\Gamma_I}\prod_{i=0}^{q-1}p_\tau(x_i,x_{i+1})
                          \prod_{i=1}^{q-1}d\mu(x_i).
\]
Since $B_R$ is fixed, the Borel set $\Gamma_I$ does not depend on
$\theta$. For every $(x_1,\ldots,x_{q-1})\in\Gamma_I$ the factors
$p_\tau(x_i,x_{i+1})$ depend on $\theta$ only through $\theta|_{I^c}$.
Thus we may fix the coordinates in $I$ at arbitrary values without
changing the integrand. Hence the integrand is measurable with
respect to the product of $\mathcal F(I^c)$ and the Borel
$\sigma$-algebra of $\Gamma_I$. It follows that $p_I(x,y)$ is
$\mathcal F(I^c)$-measurable. Moreover, $\Gamma_I\subseteq\Gamma_\varnothing$
and so $0\le p_I(x,y)\le p_\varnothing(x,y)$.

For every $(x_1,\ldots,x_{q-1})\in\Gamma$,
\[
 \min_{\substack{0\le i<q\\0\le j<2h}}\dist(x_i,G_\theta^j y)
 \ge\min_{0\le i<j\le k+h}\dist(x_i,x_j)-re^{Cn}>DR/2 .
\]
For $D$ sufficiently large, by \eqref{centers} and \eqref{indices},
\[
 \left(\bigcup_{i=0}^{q-1}\mathcal I_R^\tau(x_i)\right)\cap
 \left(\bigcup_{j=0}^{2h-1}\mathcal I_R^\tau(G_\theta^jy)\right)
 =\varnothing .
\]
For $\theta\in E_I(y)$, \eqref{exact} implies $\Gamma\subseteq\Gamma_I$
and so $a(x,y)\le p_I(x,y)$. Since
$\mathcal E_{2b}(y)=\bigsqcup_{I\subseteq\mathcal C_R}E_I(y)$ and $a(x,y)=0$
outside $\mathcal E_{2b}(y)$,
\[
 a(x,y)^2\le\sum_{I\subseteq\mathcal C_R}\1_{E_I(y)}p_I(x,y)^2 .
\]
Since $\Prob_R$ is a product measure, $\mathcal F(I)$ and
$\mathcal F(I^c)$ are independent for each fixed $I$. Consequently,
\[
 \E_R a(x,y)^2
 \le\sum_I\Prob_R(E_I(y))\,\E_R p_I(x,y)^2
 \le \Prob_R(\mathcal E_{2b}(y))\,\E_R p_\varnothing(x,y)^2 .
\]
By Lemma~\ref{angular}, $\Prob_R(\mathcal E_{2b}(y))\le C_{2b}e^{-\beta n}$.
Since $p_\varnothing$ is the density of $K_{\tau,q}$ and
$T\le q\le4T$, by~\eqref{tailjensen}~and~\eqref{hsbound},
\[
 \E\|\widehat K_{\tau,k}^{\cD_b}\|_{\HS}^2
 \le C_{2b}e^{-\beta n}\E\|K_{\tau,q}\|_{\HS}^2
 \le L e^{-\beta n}.
\qedhere
\]
\end{proof}

\section{Averaging at scale \texorpdfstring{$r$}{r}}\label{test}

Let $d\ge2$ be arbitrary.
Recall from \eqref{maps} and Section~\ref{twopoints} that $P_\omega(x,E)=\E_v\1_E(h_v B_v x)$,
where $B_v=A h_r F$.
By \eqref{size}, $P_\omega(x,\cdot)$ is supported in $B(B_v x,Cv)$.
The support of the average $\E_r P_\omega(x,\cdot)$ contains
$B(AF x,c\delta_r r)$ (see \eqref{lower}).

We write $\widetilde\Omega_v=\Omega'\times\Omega_r$ and
$\widetilde{\Prob}_v=\Prob'\times\Prob_r$, where
\[
 (\Omega',\Prob')=\prod_{t\in\cS\setminus\{r,v\}}(\Omega_t,\Prob_t).
\]
Here $\omega=(\omega',\theta)$ with $\theta=\omega_r$.
$F$ depends only on $(\omega_t)_{t\ge R}$ and $A$ depends only on
$(\omega_t)_{v<t<r}$.
For $d=2$ we fix $\alpha$ and $\beta$ as in Lemma~\ref{angular}.
Then $F$ determines $\cB_b$ and $\cD_b$ for each $b\ge1$.

Let $w$ be as in \eqref{abel} and, for each $\omega'\in\Omega'$, define
\[
 u(x)=\int_{\Omega_r} w(\omega',\theta,x)\dd\Prob_r(\theta),
 \qquad Q(x,dy)=\int_{\Omega_r} P_{(\omega',\theta)}(x,dy)\dd\Prob_r(\theta).
\]
The map $B_v=A h_r(\theta)F$ determines $P_\omega$ and $w(\omega,\cdot)$.
Thus $u$ and $Q$ depend only on $F$ and $A$.

Changing variables $y=h_v A z$ and using
the fact that $h_v A$ preserves $\mu$, we get
\[
 Q(x,dy)=\E_v\big[q_r(Fx,A^{-1}h_v^{-1}y)\big]\dd\mu(y).
\]
Let $s=c\delta_r r$. For every $y\in B(AF x,s)$ we have
\[
 \dist(A^{-1}h_v^{-1}y,Fx)\le\Lambda(Cv+s).
\]
As $v/(\delta_r r)\to0$, it follows from Lemma~\ref{density}(1)
that, for $c>0$ sufficiently small,
\begin{equation}\label{lower}
 Q(x,dy)\ge c' s^{-d}\1_{B(AF x,s)}(y)\dd\mu(y).
\end{equation}

\subsection{An estimate for functions with zero integral}
Since $B_r=F$, it follows from \eqref{indices} that $\mathcal I_r^+(x)=\mathcal I_r(Fx)$
and $\mathcal I_r^-(x)=\mathcal I_r(x)$.
For fixed $(\omega',x)$ and $\tau=\pm1$, $g^\tau x$ is determined by
$\omega_v$ and $\theta|_{\mathcal I_r^\tau(x)}$, and so
$P_\tau(x,E)=\Prob_v\{g^\tau x\in E\}$ depends only on the coordinates
of $\theta$ in $\mathcal I_r^\tau(x)$.

To estimate $\E\int |u(x)-u(y)|Q(x,dy)\dd\mu(x)$ (Lemma~\ref{difference}), we consider
bounded measurable functions $\psi$ of $\omega'$, $x$ and
$\theta|_{\mathcal I_r^\tau(x)}$ such that $\E_r\psi=0$.
Since $\E_r(u\psi)=u\E_r\psi=0$, we have
\[
 \E\langle w-u,\psi\rangle=\E\langle w,\psi\rangle=\int_{\Omega'}\int_M\int_{\Omega_r}
 w(\omega',\theta,x)\psi(\omega',\theta,x)
 \dd\Prob_r(\theta)\dd\mu(x)\dd\Prob'(\omega').
\]

\begin{lemma}\label{centering}
Fix $\tau=\pm1$ and let $\psi:\widetilde\Omega_v\times M\to[-1,1]$ be
a measurable function such that
\[
 \int_{\Omega_r}\psi(\omega',\theta,x)\dd\Prob_r(\theta)=0
 \qquad\text{for every }(\omega',x)\in\Omega'\times M.
\]
If $\psi(\omega',\theta,x)$ depends only on $\omega'$, $x$ and
$\theta|_{\mathcal I_r^\tau(x)}$, then
\begin{equation}\label{estimatepsi}
 |\E\langle w,\psi\rangle|
 \le L\big(r^{3/2}+R^d+r^{d/2}\eta^{1/4}\big),
\end{equation}
where $\eta=1$. Suppose that $d=2$ and let $b\ge1$ be fixed.
If $\psi(\omega,\cdot)$ vanishes outside $\cD_b$ for every
$\omega\in\widetilde\Omega_v$, we may take $\eta=e^{-\beta n}$.
\end{lemma}

\begin{proof}
By Jensen's inequality and \eqref{error},
$\|w-P_{-\tau}w\|_2\le2r^{3/2}$. Since $\mu P_{-\tau}=\mu$,
we have $\|P_{-\tau}a\|_1\le\|a\|_1$ for every $a\in L^1(\mu)$.
Hence
\[
 \|w-P_{-\tau}^{4T}w\|_1
 \le\sum_{i=0}^{4T-1}\|P_{-\tau}^i(w-P_{-\tau}w)\|_1
 \le4T\|w-P_{-\tau}w\|_1\le8Tr^{3/2}.
\]
Using $P_{-\tau}=P_\tau^*$ and $|\psi|\le1$, we find
\[
 |\E\langle w,\psi\rangle|
 \le 8Tr^{3/2}+|\E\langle w,P_\tau^{4T}\psi\rangle|.
\]
Moreover, $0\le\widehat K_{\tau,4T}\le P_\tau^{4T}$ and $|w|\le1$.
Hence, by \eqref{lost},
\[
 \big|\E\langle w,(P_\tau^{4T}-\widehat K_{\tau,4T})\psi\rangle\big|
 \le \E\int\big(1-\widehat K_{\tau,4T}(x,M)\big)\dd\mu(x)\le LR^d .
\]
By the Cauchy--Schwarz inequality,
\begin{equation}\label{twins}
 |\E\langle w,\psi\rangle|
 \le8Tr^{3/2}+LR^d+\big(\E\|\widehat K_{\tau,4T}\psi\|_2^2\big)^{1/2}.
\end{equation}
Consider the product space
\[
 \widehat\Omega=\widetilde\Omega_v\times M\times\Omega_v^{4T}\times\Omega_v^{4T}
\]
with the product measure
$\widetilde{\Prob}_v\times\mu\times\Prob_v^{4T}\times\Prob_v^{4T}$.
For $\widehat\omega=(\omega,x,\boldsymbol\zeta,\boldsymbol\zeta')$ let
$X_0=Y_0=x$ and
\[
 X_{i+1}=(h_v(\zeta_i)B_v)^\tau X_i,\quad
 Y_{i+1}=(h_v(\zeta'_i)B_v)^\tau Y_i
 \qquad\text{for }0\le i<4T.
\]
For $Z=X,Y$ let $\Psi_Z=\psi(\omega,Z_{4T})$ and extend the path
by $Z_{4T+i}=F^{\tau i}Z_{4T}$ for $1\le i\le h$, as in
\eqref{extension}. Define
\[
 S_Z=\{\widehat\omega\in\widehat\Omega:\tau_R(Z(\widehat\omega))>4T+h\},
 \qquad S=S_X\cap S_Y .
\]
By definition, $\E(\1_{S_Z}\Psi_Z\mid\omega,x)=(\widehat K_{\tau,4T}\psi)(x)$
for $Z=X,Y$. Since $X$ and $Y$ are conditionally independent
given $(\omega,x)$,
\[
 \E\|\widehat K_{\tau,4T}\psi\|_2^2
 =\E\big[\E(\1_{S_X}\Psi_X\mid\omega,x)\,
         \E(\1_{S_Y}\Psi_Y\mid\omega,x)\big]
 =\E(\1_S\Psi_X\Psi_Y).
\]

\medskip\noindent\emph{The parameters at the endpoints.}
In Section~\ref{resample} take $J=\mathcal C_r$,
$\nu_p=\Prob_{r,p}$ and $W_0=(\omega',x,\boldsymbol\zeta,\boldsymbol\zeta')$.
Then $W_0$ is independent of $\theta$. At time $i$, $0\le i<4T$,
the set
\[
 I_i=\mathcal I_r^\tau(X_i)\cup\mathcal I_r^\tau(Y_i)
\]
depends only on $W_0,X_i,Y_i$. By \eqref{indices}, $X_{i+1},Y_{i+1}$
are measurable functions of $W_0,X_i,Y_i$ and~$\theta|_{I_i}$. Let
\[
 I=\bigcup_{i=0}^{4T-1}I_i,\qquad J_Z=\mathcal I_r^\tau(Z_{4T})
 \quad\text{for }Z=X,Y .
\]
Thus all the points up to time $4T$ and the sets $I,J_X,J_Y$
are measurable with respect to
\[
 \mathcal H=\sigma\big(W_0,(I_i,\theta|_{I_i})_{0\le i<4T}\big).
\]
In particular,
\[
 A_X=\{J_X\cap(I\cup J_Y)=\varnothing\}\in\mathcal H .
\]
Since $F$ depends only on $\omega'$, we also have $S\in\mathcal H$.

Fix $\theta^0\in\Omega_r$. For each $K\subseteq\mathcal C_r$ define
\[
 \psi_K(\omega',z,t_K)=\psi(\omega',(t_K,\theta^0|_{K^c}),z).
\]
Then $\psi_K$ is measurable and, by hypothesis,
\[
 \psi(\omega',\theta,z)=\psi_K(\omega',z,\theta|_K)
 \quad\text{if }\mathcal I_r^\tau(z)=K .
\]
Let $\mathcal H_Y=\sigma(\mathcal H,\theta|_{J_Y})$.
As $J_Y$ is $\mathcal H$-measurable, we may take it as the last
set of indices in Section~\ref{resample}. Moreover,
$\Psi_Y$ is $\mathcal H_Y$-measurable.

Fix $K\subseteq\mathcal C_r$. Since
{\postdisplaypenalty=10000
\[
 A_X\cap\{J_X=K\}\subseteq\{K\cap(I\cup J_Y)=\varnothing\},
\]}%
by \eqref{unobserved} with $V=(\omega',X_{4T})$ we have
\begin{align*}
 \E(\Psi_X\mid\mathcal H_Y)
 &=\int\psi_K(\omega',X_{4T},t_K)\dd\nu_K(t_K)\\
 &=\int_{\Omega_r}\psi(\omega',t,X_{4T})\dd\Prob_r(t)=0
 \qquad\text{on } A_X\cap\{J_X=K\}.
\end{align*}
Since $S,A_X\in\mathcal H\subseteq\mathcal H_Y$, it follows that
\[
 \1_{A_X}\E(\1_S\Psi_X\Psi_Y\mid\mathcal H)
 =\E\big(\1_{A_X}\1_S\Psi_Y\,\E(\Psi_X\mid\mathcal H_Y)
                      \mid\mathcal H\big)=0.
\]
The same is true for $A_Y=\{J_Y\cap(I\cup J_X)=\varnothing\}$,
by symmetry. Thus
\[
 \E\|\widehat K_{\tau,4T}\psi\|_2^2
 =\E\big(\1_{S\cap A_X^c\cap A_Y^c}\Psi_X\Psi_Y\big).
\]

Let $C'=2C_0\Lambda$. By \eqref{centers}, \eqref{indices} and
$\operatorname{Lip}(F^{-1})\le\Lambda$, for $\tau=\pm1$,
\[
 \mathcal I_r^\tau(z)\cap \mathcal I_r^\tau(z')\ne\varnothing
 \quad\Longrightarrow\quad\dist(z,z')<C'r<DR .
\]
In particular, on $S$ we have
$J_Z\cap\mathcal I_r^\tau(Z_i)=\varnothing$ for every $0\le i<4T$
and $Z=X,Y$. Thus, on $S\cap A_X^c\cap A_Y^c$ there exist
$0\le i,j\le4T$ such that
\[
 J_X\cap\mathcal I_r^\tau(Y_j)\ne\varnothing,\qquad
 J_Y\cap\mathcal I_r^\tau(X_i)\ne\varnothing .
\]

Let
\[
 E=\begin{cases}
 M&\text{if }\eta=1,\\
 \cD_b&\text{if }\eta=e^{-\beta n},
 \end{cases}
 \qquad S_E=S\cap\{X_{4T}\in E,Y_{4T}\in E\}.
\]
In either case $E$ depends only on $\omega'$. For $Z=X,Y$ let
\[
 U_Z=\bigcup_{0\le j<2T}B(Z_j,C'r),\qquad
 V_Z=\bigcup_{2T\le j\le4T}B(Z_j,C'r).
\]
Since $|\Psi_Z|\le\1_E(Z_{4T})$, we obtain
\begin{equation}\label{visits}
 \begin{aligned}
 \E\|\widehat K_{\tau,4T}\psi\|_2^2
 &\le\Prob\big(S_E\cap(\{X_{4T}\in V_Y\}\cup\{Y_{4T}\in V_X\})\big)\\
 &\quad+\Prob\big(S_E\cap\{X_{4T}\in U_Y\}\cap\{Y_{4T}\in U_X\}\big).
 \end{aligned}
\end{equation}

\medskip\noindent\emph{A visit in the second half of a path.}
Fix $2T\le j\le4T$. Denote by $p_1,p_2$ the densities of
$\widehat K_{\tau,4T}^E$ and $K_{\tau,j}$, respectively. For every
Borel set $B\subseteq M$,
\[
 \begin{aligned}
 \int_B p_1(x,z)\dd\mu(z)
 &=\Prob\big(S_X\cap\{X_{4T}\in E\cap B\}\mid\omega,x\big),\\
 \int_B p_2(x,z)\dd\mu(z)
 &=\Prob\{\tau_R(Y)>j,Y_j\in B\mid\omega,x\}.
 \end{aligned}
\]
By \eqref{hsbound}, $\E\|p_2\|_2^2\le L$. Moreover,
\[
 \E\|p_1\|_2^2=\E\|\widehat K_{\tau,4T}^E\|_{\HS}^2\le L\eta .
\]
For $E=M$ this follows from $0\le\widehat K_{\tau,4T}\le K_{\tau,4T}$
and \eqref{hsbound}. For $E=\cD_b$ it is just \eqref{weightedbound}.
Let $\widetilde J$ be the operator with symmetric kernel
$\1_{\{\dist(z,z')<C'r\}}$. By~\eqref{schur},
\[
 \|\widetilde J\|\le\sup_{z\in M}\mu(B(z,C'r))\le Cr^d .
\]
Since $j\le4T$,
\[
 S_E\subseteq\big(S_X\cap\{X_{4T}\in E\}\big)\cap\{\tau_R(Y)>j\}.
\]
For each $\omega,x$ the paths $X$ and $Y$ depend only on
$\boldsymbol\zeta$ and $\boldsymbol\zeta'$, respectively.
Integrating with respect to $\Prob_v^{4T}\times\Prob_v^{4T}$, we find
\begin{align*}
 &\Prob\big(S_E\cap\{\dist(X_{4T},Y_j)<C'r\}\mid\omega,x\big)\\
 &\qquad\le\int p_1(x,z)\,\1_{\{\dist(z,z')<C'r\}}\,p_2(x,z')
                      \dd\mu(z)\dd\mu(z')\\
 &\qquad=\langle p_1(x,\cdot),\widetilde J p_2(x,\cdot)\rangle
 \le Cr^d\|p_1(x,\cdot)\|_2\|p_2(x,\cdot)\|_2 .
\end{align*}
By the Cauchy--Schwarz inequality in $x,\omega$,
\begin{align*}
 &\Prob\big(S_E\cap\{\dist(X_{4T},Y_j)<C'r\}\big)\\
 &\qquad\le Cr^d\E\int\|p_1(x,\cdot)\|_2\|p_2(x,\cdot)\|_2\dd\mu(x)\\
 &\qquad\le Cr^d(\E\|p_1\|_2^2)^{1/2}(\E\|p_2\|_2^2)^{1/2}
 \le Lr^d\eta^{1/2}.
\end{align*}
Reversing the roles of $X$ and $Y$ and summing over
$2T\le j\le4T$, we obtain
\begin{equation}\label{latevisit}
 \Prob\big(S_E\cap(\{X_{4T}\in V_Y\}\cup\{Y_{4T}\in V_X\})\big)
 \le 2(2T+1)Lr^d\eta^{1/2}\le Lr^d\eta^{1/2}.
\end{equation}

\medskip\noindent\emph{Visits before time $2T$.}
Let $\mathcal A_{2T}=\sigma\big(\omega,x,(\zeta_i,\zeta'_i)_{0\le i<2T}\big)$.
Then
\[
 \sigma(Z_0,\ldots,Z_{2T})\subseteq\mathcal A_{2T}
 \quad\text{for } Z=X,Y,
\]
and $\1_{U_Z}(z)$ is a measurable function of $z,Z_0,\ldots,Z_{2T-1}$.
The conditional distribution of
$((\zeta_i)_{2T\le i<4T},(\zeta'_i)_{2T\le i<4T})$ given $\mathcal A_{2T}$
is $\Prob_v^{2T}\times\Prob_v^{2T}$.

By the definition of $S_E$,
\[
 S_E\subseteq\bigcap_{Z\in\{X,Y\}}
 \left\{\widehat\omega\in\widehat\Omega:Z_{4T}\in E,
 \ \min_{2T\le i<j\le4T+h}\dist(Z_i,Z_j)>DR\right\}.
\]
The paths $(X_i)_{i=2T}^{4T+h}$ and $(Y_i)_{i=2T}^{4T+h}$
are conditionally independent given $\mathcal A_{2T}$.
Denote by $p_3$ the density of $\widehat K_{\tau,2T}^E$. Then
\begin{align*}
 &\Prob\big(S_E\cap\{X_{4T}\in U_Y\}\cap\{Y_{4T}\in U_X\}
                  \mid\mathcal A_{2T}\big)\\
 &\qquad\le\int_{U_Y}p_3(X_{2T},z)\dd\mu(z)\,
           \int_{U_X}p_3(Y_{2T},z')\dd\mu(z')\\
 &\qquad\le CTr^d\|p_3(X_{2T},\cdot)\|_2\|p_3(Y_{2T},\cdot)\|_2,
\end{align*}
since $\mu(U_X),\mu(U_Y)\le CTr^d$.
Recall that $\mu P_\tau=\mu$. For $Z=X,Y$ and every Borel set
$B\subseteq M$,
\[
 \Prob\{Z_{2T}\in B\mid\omega\}=\int P_\tau^{2T}(x,B)\dd\mu(x)=\mu(B).
\]
In particular,
\[
 \E\big(\|p_3(Z_{2T},\cdot)\|_2^2\mid\omega\big)
 =\int\|p_3(x,\cdot)\|_2^2\dd\mu(x)=\|p_3\|_2^2.
\]
Thus, by the Cauchy--Schwarz inequality,
\[
 \E\big[\|p_3(X_{2T},\cdot)\|_2\|p_3(Y_{2T},\cdot)\|_2
        \mid\omega\big]\le\|p_3\|_2^2 .
\]
By \eqref{hsbound} for $E=M$ and \eqref{weightedbound} for $E=\cD_b$,
\[
 \Prob\big(S_E\cap\{X_{4T}\in U_Y\}\cap\{Y_{4T}\in U_X\}\big)
 \le CTr^d\E\|p_3\|_2^2\le Lr^d\eta .
\]
Together with \eqref{visits} and \eqref{latevisit}, this implies
\[
 \big(\E\|\widehat K_{\tau,4T}\psi\|_2^2\big)^{1/2}
 \le \big(Lr^d(\eta^{1/2}+\eta)\big)^{1/2}\le Lr^{d/2}\eta^{1/4}.
\]
Substituting in \eqref{twins}, we obtain \eqref{estimatepsi}.
\end{proof}

\subsection{Variation of \texorpdfstring{$u$}{u}}
Recall that $u=\E_r w$ and $Q=\E_r P_\omega$.
For every $\omega'\in\Omega'$ and $x\in M$,
\[
 \int |u(x)-u(y)|Q(x,dy)
 =\E_r\int |u(x)-u(y)|P_\omega(x,dy)
 =\E_r\E_v|u(x)-u(gx)|,
\]
since $u$ does not depend on $\omega_r$ or $\omega_v$.
\begin{lemma}\label{difference}
For $d\ge2$ we have
\begin{equation}\label{diff}
 \E\int_M\int_M |u(x)-u(y)|Q(x,dy)\dd\mu(x)\le L(r^{3/2}+r^{d/2}),
\end{equation}
where $\E\Phi=\int_{\Omega'}\E_r\Phi\dd\Prob'$ for every integrable function $\Phi$ on $\widetilde\Omega_v$.
For $d=2$ and any fixed $b\ge1$,
\begin{equation}\label{diffbad}
 \E\int_{\cB_b}\int_M |u(x)-u(y)|Q(x,dy)\dd\mu(x)
 \le Lr e^{-\beta n/4}.
\end{equation}
\end{lemma}

\begin{proof}
Let $E=M$ for the proof of \eqref{diff} and $E=\cB_b$ for the
proof of \eqref{diffbad}. Define
\[
 \begin{aligned}
 W(x,y)&=\1_E(x)\operatorname{sgn}(u(x)-u(y)),\\
 a_+(x)&=\int W(x,y)P(x,dy)=\E_v W(x,h_vAHFx),\\
 a_-(y)&=\int W(x,y)P^*(y,dx)=\E_v W(F^{-1}H^{-1}A^{-1}h_v^{-1}y,y).
 \end{aligned}
\]
As $W$ depends only on $F$ and $A$, it follows from \eqref{indices}
that $a_\tau(z)$ depends on $\theta$ only through
$\theta|_{\mathcal I_r^\tau(z)}$ for $\tau=\pm1$.
When $E=\cB_b$, $a_+(x)=0$ for $x\notin\cB_b$. For $a_-$,
\eqref{coarse} and \eqref{enlarge} imply
\[
 a_-(y)\ne0\quad\Longrightarrow\quad
 \dist(F^{-1}y,\cB_b)\le Cr
 \quad\Longrightarrow\quad y\in F\cB_{2b}\subset\cD_{2b}.
\]
Since $\cD_{2b}$ depends only on $F$, it follows that
$a_\pm-\E_r a_\pm=0$ outside $\cD_{2b}$ when $E=\cB_b$.

By $\mu(dx)P(x,dy)=\mu(dy)P^*(y,dx)$, $|W|\le1$ and \eqref{error},
\begin{align*}
 |\langle w,a_+-a_-\rangle|
 &=\left|\int W(x,y)(w(x)-w(y))P(x,dy)\dd\mu(x)\right|\\
 &\le\left(\int |w(x)-w(y)|^2P(x,dy)\dd\mu(x)\right)^{1/2}
 \le2r^{3/2}.
\end{align*}
Since $Q=\E_r P$, we may take $Q^*(y,dx)=\E_r P^*(y,dx)$. Thus
\[
 \E_r a_+(x)=\int W(x,y)Q(x,dy),\qquad
 \E_r a_-(y)=\int W(x,y)Q^*(y,dx).
\]
Recalling that $u=\E_r w$, we have
\begin{align*}
 &\E\int_E\int |u(x)-u(y)|Q(x,dy)\dd\mu(x)\\
 &\quad=\E\langle u,\E_r a_+-\E_r a_-\rangle
       =\E\langle w,\E_r a_+-\E_r a_-\rangle\\
 &\quad=\E\langle w,a_+-a_-\rangle
             -\E\langle w,a_+-\E_r a_+\rangle
             +\E\langle w,a_--\E_r a_-\rangle .
\end{align*}
Now $|a_\tau|\le1$ for $\tau=\pm1$. Applying Lemma~\ref{centering}
to $\psi=(a_\tau-\E_r a_\tau)/2$, with $b$ replaced by $2b$ when
$E=\cB_b$, we conclude that
\[
 \E\int_E\int |u(x)-u(y)|Q(x,dy)\dd\mu(x)
 \le 2r^{3/2}+L(r^{3/2}+R^d+r^{d/2}\eta^{1/4}).
\]
For $\eta=1$ this proves \eqref{diff}, since $R^d\le Cr^{3/2}$.
To obtain \eqref{diffbad}, take $\eta=e^{-\beta n}$ and observe
that $r^{1/2}\le e^{-\beta n/4}$ for large $m$.
\end{proof}

\section{Proof of Theorem~\ref{main}}\label{conclusion}

\subsection{A smooth approximation of \texorpdfstring{$u$}{u}}
Let $\chi_0:[0,\infty)\to[0,1]$ be smooth, equal to one near
zero and supported in $[0,1)$. For $s$ as in \eqref{lower} let
\[
 \kappa_s(p,y)=\chi_0(\dist(p,y)^2/s^2),\qquad
 N_s(p)=\int\kappa_s(p,y)\dd\mu(y),
\]
and define
\[
 j_s(p,y)=\frac{\kappa_s(p,y)}{N_s(p)},\qquad
 z(x)=\int j_s(AF x,y)u(y)\dd\mu(y).
\]
The function $(\omega',x)\mapsto z(x)$ is measurable. Since $M$ is
compact, its injectivity radius is positive \cite[Section~1.2]{H}.
For $s$ smaller than the injectivity radius,
$\dist(p,y)^2=|\exp_p^{-1}y|^2$ is smooth for $\dist(p,y)<s$.
It follows that $\kappa_s$ is smooth and
\[
 |\nabla_p\kappa_s(p,y)|\le Cs^{-1}\1_{B(p,s)}(y),\qquad
 N_s(p)\ge cs^d,\quad |\nabla N_s(p)|\le Cs^{d-1}.
\]
Consequently,
\begin{equation}\label{smoothkernel}
 j_s(p,y)+s|\nabla_p j_s(p,y)|\le Cs^{-d}\1_{B(p,s)}(y).
\end{equation}
Differentiating $\int j_s(p,y)\dd\mu(y)=1$ with respect to $p$,
we see that $\int\nabla_p j_s(p,y)\dd\mu(y)=0$. Thus
\[
 \nabla z(x)=(D_x(AF))^*\int\nabla_p j_s(AF x,y)(u(y)-u(x))\dd\mu(y).
\]
As $\|D_x(AF)\|\le\|D_{Fx}A\|\,\|D_xF\|\le\Lambda^2$, it follows
from \eqref{smoothkernel} and \eqref{lower} that
\begin{equation}\label{point}
 |z(x)-u(x)|+s|\nabla z(x)|
 \le C\int |u(x)-u(y)|Q(x,dy).
\end{equation}
Integrating \eqref{point} with respect to $\Prob'\times\mu$ and
using \eqref{diff}, we obtain
\begin{equation}\label{gradient}
 \E\big(\|z-u\|_1+s\|\nabla z\|_1\big)
 \le L(r^{3/2}+r^{d/2}).
\end{equation}
Suppose first that $d\ge3$. By \eqref{gradient} and $s\ge cm^{-2}r$,
\[
 \E\|\nabla z\|_1\le Lr^{3/2}/s\le Lr^{1/2}.
\]
Let $\bar z=\int z\dd\mu$. Recall that $M$ is compact and connected
and $\mu(M)=1$. By the Poincar\'e inequality
\cite[Theorem~2.10]{H} with $q=1$,
\[
 \|z-\bar z\|_1\le C\|\nabla z\|_1 .
\]
Since $\langle\bar z,\varphi\rangle=0$ and $\|\varphi\|_\infty=1$,
\[
 |\E\langle w,\varphi\rangle|=|\E\langle u,\varphi\rangle|
 \le \E\|u-z\|_1+C\E\|\nabla z\|_1\le Lr^{1/2}.
\]
It follows that $\E\langle w,\varphi\rangle\to0$ as $m\to\infty$,
contrary to Lemma~\ref{positive}.

\subsection{Almost invariance on surfaces}
It remains to consider $d=2$. In this case \eqref{gradient} and
$s\ge cm^{-2}r$ imply
\begin{equation}\label{globalgrad}
 \E\|z-u\|_1\le Lr,\quad \E\|\nabla z\|_1\le L .
\end{equation}
Similarly, for every fixed $b\ge1$, by \eqref{point} and \eqref{diffbad},
\begin{equation}\label{surfacegrad}
 \E\int_{\cB_b}|\nabla z|\dd\mu
 \le \frac{C}{s}\E\int_{\cB_b}\int |u(x)-u(y)|Q(x,dy)\dd\mu(x)
 \le L e^{-\beta n/4} .
\end{equation}
We claim that
{\postdisplaypenalty=10000
\begin{equation}\label{almost}
 \E\|z-z\circ F^{\pm n}\|_1\le Lr .
\end{equation}}%
Indeed, by the definition of $z$,
\[
 z(x)-z(Fx)=\int j_s(AF x,y)
 \big(u(y)-z(y)+z(y)-z(Fx)\big)\dd\mu(y).
\]
For every $y\in M$, by \eqref{smoothkernel} and the invariance of $\mu$ under $AF$,
\[
 \int j_s(AF x,y)\dd\mu(x)=\int j_s(p,y)\dd\mu(p)
 \le Cs^{-d}\mu(B(y,s))\le C .
\]
Moreover, $B(AF x,s)\subset B(Fx,Cr)$ by \eqref{size}.
Taking $p=Fx$ and using the invariance of $\mu$ under $F$, we get
\begin{align*}
 \|z-z\circ F\|_1
 &\le C\|u-z\|_1+
 \int j_s(AF x,y)|z(y)-z(Fx)|\dd\mu(y)\dd\mu(x)\\
 &\le C\|u-z\|_1+
 Cs^{-d}\int\int_{B(p,Cr)}|z(y)-z(p)|\dd\mu(y)\dd\mu(p).
\end{align*}
To estimate the integral over $B(p,Cr)$, let $V$ be the domain of a
chart as in Section~\ref{charts}. In these coordinates $d\mu(p)=dp$ and
$B(p,Cr)\subset B_{\R^d}(p,C'r)$ for every $p\in V$ if $r$ is small
enough. For $|\xi|\le C'r$ the segment from $p$ to $p+\xi$ lies
in the extended chart. Thus
\begin{align*}
 &\int_V\int_{|\xi|\le C'r}|z(p+\xi)-z(p)|\dd\xi\dd p\\
 &\qquad\le C\int_{|\xi|\le C'r}|\xi|\int_0^1\int_V
 |\nabla z(p+t\xi)|\dd p\dd t\dd\xi
 \le Cr^{d+1}\|\nabla z\|_1 .
\end{align*}
Summing over the finitely many charts, we obtain
\[
 \|z-z\circ F\|_1\le C\|u-z\|_1+C(r/s)^d r\|\nabla z\|_1 .
\]
Since $F$ preserves $\mu$,
$\|z\circ F^j-z\circ F^{j+1}\|_1=\|z-z\circ F\|_1$ for every
$j\in\mathbb Z$. By \eqref{globalgrad} and $n(r/s)^d\le Cnm^{2d}$,
\[
 \E\|z-z\circ F^{\pm n}\|_1
 \le n\E\|z-z\circ F\|_1\le Ln(r/s)^d r\le Lr .
\]

\subsection{Integration along the contracting directions}
For every smooth vector field $X$ on~$M$ we shall prove that
\begin{equation}\label{weak}
 \lim_{m\to\infty}\int(\E z)\diver X\dd\mu=0 .
\end{equation}
For $x\notin\cB$ we shall write $X(x)=X_+(x)+X_-(x)$ with
$X_\pm(x)\in E_\pm(x)$.

As in Section~\ref{surface}, let $A_\pm=D_xF^{\pm n}$. For
$x\in U_0=\{x\in M:\min_{\tau=\pm1}\|D_xF^{\tau n}\|>1\}$
the larger eigenvalue $\lambda_\pm=\|A_\pm\|^2$ of $A_\pm^*A_\pm$
is simple. Since $\det(A_\pm^*A_\pm)=1$,
\[
 \lambda_\pm=\frac{t_\pm+\sqrt{t_\pm^2-4}}2,\qquad
 t_\pm=\tr(A_\pm^*A_\pm)=\lambda_\pm+\lambda_\pm^{-1}>2 .
\]
Thus $\lambda_\pm$ and, by \eqref{projection}, $\pi_\pm$ are smooth
on $U_0$. Let $S=\pi_++\pi_-$. By \eqref{angleid},
\[
 \det S=1-\tr(\pi_+\pi_-)=\sin^2\angle(E_+,E_-).
\]
The map $x\mapsto S(x)^{-1}$ is smooth on
$U=\{x\in U_0:\det S(x)>0\}$. Take a smooth function
$\chi_1:[0,\infty)\to[0,1]$ equal to zero on $[0,1/4]$ and to
one on $[1,\infty)$. Let
\[
 \chi(x)=
 \begin{cases}
 \displaystyle\chi_1\big(e^{\alpha n/4}\det S(x)\big)
       \prod_{\tau=\pm1}\chi_1\big(e^{-2\alpha n}\|D_xF^{\tau n}\|^2\big)
       &\text{if }x\in U,\\
 0&\text{otherwise}.
 \end{cases}
\]
By \eqref{good}, $\chi=1$ on $M\setminus\cB$.
For large $m$ we have $\tfrac12 e^{\alpha n}>1$ and so
\[
 \operatorname{supp}\chi\subseteq
 \left\{x\in U_0:\min_{\tau=\pm1}\|D_xF^{\tau n}\|\ge\tfrac12 e^{\alpha n},
 \ |\sin\angle(E_+,E_-)|\ge\tfrac12 e^{-\alpha n/8}\right\}\subseteq U .
\]
Define
\[
 X_\pm(x)=
 \begin{cases}
 \chi(x)\pi_\pm(x)S(x)^{-1}X(x)&\text{if }x\in U,\\
 0&\text{otherwise}.
 \end{cases}
\]
Since $\operatorname{supp}\chi\subseteq U$, the vector fields $X_\pm$
are smooth and $X_++X_-=\chi X$. For $x\in\operatorname{supp}\chi$,
$X_\pm(x)\in E_\pm(x)$. Hence
\begin{align*}
 |X_\pm(x)|\,|\sin\angle(E_+,E_-)|
 &=|(I-\pi_\mp(x))X_\pm(x)|\\
 &=\chi(x)|(I-\pi_\mp(x))X(x)|\le|X(x)|,\\
 |D_xF^{\pm n}X_\pm(x)|&=\frac{|X_\pm(x)|}{\|D_xF^{\pm n}\|}.
\end{align*}
Consequently,
\begin{equation}\label{push}
 \|X_\pm\|_\infty\le C_X e^{\alpha n/8},\qquad
 \sup_{x\in M}|D_x F^{\pm n}X_\pm(x)|\le C_X e^{-7\alpha n/8}.
\end{equation}

To estimate the derivatives of $X_\pm$, write $A_\pm$ in smooth
local orthonormal frames. By \eqref{iterates},
\[
 \|DA_\pm\|\le C\big(\|D^2F^{\pm n}\|+\|DF^{\pm n}\|^2+
                           \|DF^{\pm n}\|\big)\le e^{Cn}/R .
\]
The term $\|DF^{\pm n}\|^2$ comes from differentiating the frame
at $F^{\pm n}x$.
Fix $x\in U_0$ and take $v_\pm\in\mathbb S^1$ such that
\[
 |A_\pm(x)v_\pm|^2=\max_{v\in\mathbb S^1}|A_\pm(x)v|^2=\lambda_\pm(x).
\]
Then $\lambda_\pm(y)-|A_\pm(y)v_\pm|^2\ge0$ for $y$ near $x$,
with equality at $x$. Hence
\begin{align*}
 D_x\lambda_\pm&=\langle D_x(A_\pm^*A_\pm)v_\pm,v_\pm\rangle,\\
 |D_x\lambda_\pm|&\le\|D_x(A_\pm^*A_\pm)\|
 \le 2\|A_\pm\|\,\|D_x A_\pm\|\le e^{Cn}/R .
\end{align*}
Differentiating \eqref{projection}, we get
\[
 (\lambda_\pm-\lambda_\pm^{-1})D\pi_\pm
 =D\lambda_\pm I-D(A_\pm^*A_\pm)
 -(1+\lambda_\pm^{-2})D\lambda_\pm\,\pi_\pm .
\]
For large $m$, $\lambda_\pm-\lambda_\pm^{-1}\ge1$ on the support
of $\chi$. Hence $\|D\pi_\pm\|\le e^{Cn}/R$ on this set.
Since $\det S=1-\tr(\pi_+\pi_-)$,
\[
 |D\chi|\le C\sum_{\tau=\pm1}
 \big(e^{\alpha n/4}\|D\pi_\tau\|+e^{-2\alpha n}|D\lambda_\tau|\big)
 \le e^{Cn}/R .
\]
Moreover, $\|S^{-1}\|\le\|S\|/\det S\le8e^{\alpha n/4}$ on the
support of $\chi$. By the product rule and the identity
$D(S^{-1})=-S^{-1}(DS)S^{-1}$,
\begin{equation}\label{div}
 \|\diver X_\pm\|_\infty\le C_X e^{Cn}/R .
\end{equation}

By \eqref{almost} and \eqref{div},
\[
 \E\left|\int (z-z\circ F^{\pm n})\diver X_\pm\dd\mu\right|
 \le C_X Lr e^{Cn}/R .
\]
On the other hand, using integration by parts on $M$, which has
no boundary, we get
\begin{align*}
 \int (z\circ F^{\pm n})\diver X_\pm\dd\mu
 &=-\int D_x(z\circ F^{\pm n})X_\pm(x)\dd\mu(x)\\
 &=-\int\big\langle\nabla z(F^{\pm n}x),D_xF^{\pm n}X_\pm(x)
 \big\rangle\dd\mu(x).
\end{align*}
As $F$ preserves $\mu$, \eqref{push} and \eqref{globalgrad} imply
\[
 \E\left|\int (z\circ F^{\pm n})\diver X_\pm\dd\mu\right|
 \le C_X e^{-7\alpha n/8}\E\|\nabla z\|_1
 \le C_X L e^{-7\alpha n/8}.
\]
Finally, $1-\chi$ vanishes outside $\cB$. By \eqref{surfacegrad}
with $b=1$,
\begin{align*}
 \E\left|\int z\diver((1-\chi)X)\dd\mu\right|
 &=\E\left|\int_{\cB}(1-\chi)\langle\nabla z,X\rangle\dd\mu\right|\\
 &\le\|X\|_\infty\E\int_{\cB}|\nabla z|\dd\mu
 \le \|X\|_\infty L e^{-\beta n/4}.
\end{align*}
As $X=X_++X_-+(1-\chi)X$, we conclude that
\[
 \left|\int(\E z)\diver X\dd\mu\right|
 \le C_X L\left(\frac{r e^{Cn}}{R}+e^{-7\alpha n/8}+e^{-\beta n/4}\right).
\]
For large $m$, $Lre^{Cn}/R\le re^{(C+1)n}/R$, as $L\le e^n$.
Now \eqref{weak} follows from \eqref{limits}.

Since $|z|\le1$, the functions $\E z$ belong to the weak$^*$
compact unit ball of $L^\infty(\mu)=L^1(\mu)^*$
\cite[Theorems~A.5.7 and~2.3.1]{VO}. Let $z_0$ be any weak$^*$
accumulation point as $m\to\infty$. For every smooth vector field
$X$, $\diver X\in L^1(\mu)$. Thus, by \eqref{weak},
\[
 \int z_0\diver X\dd\mu=0 .
\]
Let $V$ be the domain of a chart of Section~\ref{charts}.
For $\zeta\in C_c^\infty(V)$ take $X=\zeta\partial_i$ on $V$ and
$X=0$ outside $V$. In these coordinates $\mu$ is Lebesgue measure,
so that $\diver X=\partial_i\zeta$ on $V$. Hence
\[
 \int_V z_0(y)\,\partial_i\zeta(y)\dd y=0
 \quad\text{for }i=1,2 .
\]

Fix a ball $B$ with $\overline B\subset V$ and a nonnegative
$\rho\in C_c^\infty(B(0,1))$ with $\int\rho\dd y=1$. Let
$\rho_t(y)=t^{-2}\rho(y/t)$. For every $x\in B$ and
$0<t<\dist_{\R^2}(\overline B,\partial V)$ we have
$\operatorname{supp}\rho_t(x-\cdot)\subset V$. Taking
$\zeta(y)=\rho_t(x-y)$, we get
\[
 \partial_i(z_0*\rho_t)(x)
 =-\int_V z_0(y)\,\partial_{y_i}\rho_t(x-y)\dd y=0 .
\]
Thus $z_0*\rho_t$ is constant on $B$. Moreover,
\[
 |(z_0*\rho_t)(x)-z_0(x)|
 \le \frac C{t^2}\int_{|y-x|<t}|z_0(y)-z_0(x)|\dd y .
\]
By \cite[Theorem~A.2.15]{VO}, $(z_0*\rho_t)(x)\to z_0(x)$ as
$t\to0$ for almost every $x\in B$. It follows that $z_0$ is constant
almost everywhere on $B$. Cover $M$ by finitely many such balls.
Whenever two of them intersect, the intersection has positive measure
and the two constants coincide. By connectedness, $z_0$ is constant
almost everywhere on $M$.

Since $\int\varphi\dd\mu=0$, $\langle z_0,\varphi\rangle=0$ for
every weak$^*$ accumulation point $z_0$. By compactness,
$\langle\E z,\varphi\rangle\to0$. Moreover, by \eqref{globalgrad},
\[
 |\E\langle w,\varphi\rangle|=|\E\langle u,\varphi\rangle|
 \le \E\|u-z\|_1+|\langle\E z,\varphi\rangle|
 \le Lr+|\langle\E z,\varphi\rangle| .
\]
Thus $\E\langle w,\varphi\rangle\to0$ as $m\to\infty$, contradicting
Lemma~\ref{positive}. This proves Theorem~\ref{main}.

\end{document}